\documentclass[onefignum,onetabnum]{siamonline250211}
\usepackage[T1]{fontenc}
\usepackage{latexsym,amssymb,amsmath,amsfonts}
\usepackage{graphics}
\usepackage{graphicx}
\usepackage{mathrsfs}
\usepackage{subfigure}
\usepackage{algorithmic}
\ifpdf
  \DeclareGraphicsExtensions{.pdf,.png,.jpg,.eps}
\else
  \DeclareGraphicsExtensions{.eps}
\fi
\newcommand{\dist}{\operatorname{dist}}
\newcommand{\abs}[1]{\lvert #1\rvert}
\newcommand{\R}{{\mathbb R}}
\newcommand{\Z}{{\mathbb Z}}

\newcommand{\no}{\nonumber}
\newcommand{\be}{\begin{eqnarray}}
\newcommand{\ben}{\begin{eqnarray*}}
\newcommand{\en}{\end{eqnarray}}
\newcommand{\enn}{\end{eqnarray*}}
\newcommand{\ba}{\backslash}
\newcommand{\pa}{\partial}

\newcommand{\ov}{\overline}

\newcommand{\Rt}{{\rm Re}}

\newcommand{\g}{\gamma}
\newcommand{\G}{\Gamma}

\newcommand{\al}{\alpha}

\newsiamremark{remark}{Remark}
\newsiamremark{example}{Example}
\begin{document}

\headers{Near-field imaging of periodic surfaces}{Y. Dong, H. Liu, J. Yang, B. Zhang, and H. Zhang}

\title{Near-field imaging of periodic surfaces with a direct imaging method}
\author{Yue Dong\thanks{Academy of Mathematics and Systems Science, Chinese Academy of Sciences, Beijing 100190, China and 
		School of Mathematical Sciences, University of Chinese Academy of Sciences, Beijing 100049, China (\email{dongyue22@mails.ucas.ac.cn})}
	\and	
		{Haiyang} Liu\thanks{LMAM, School of Mathematical Sciences, Peking University, Beijing 100871,
		China (\email{haiyang.l@pku.edu.cn})}		
	\and	
	{Jiansheng} Yang\thanks{LMAM, School of Mathematical Sciences, Peking University, Beijing 100871,
		China (\email{jsyang@pku.edu.cn})}
	\and
	Bo Zhang\thanks{SKLMS and Academy of Mathematics and Systems Science, Chinese Academy of Sciences, Beijing, 100190, China and School of Mathematical Sciences, University of Chinese Academy of Sciences, 
    Beijing 100049, China (\email{b.zhang@amt.ac.cn})}		
	\and 
    Haiwen Zhang\thanks{Corresponding author. SKLMS and Academy of Mathematics and Systems Science, Chinese Academy of Sciences, Beijing 100190, China (\email{zhanghaiwen@amss.ac.cn})}
}

\maketitle

\begin{abstract}
This paper is concerned with the two-dimensional inverse scattering of time-harmonic acoustic
plane waves by a periodic surface, where the surface is
subject to either a Dirichlet, impedance, or transmission boundary condition.
We propose a direct imaging method for reconstructing the periodic surface
from scattered-field data generated by finitely many incident plane waves and
measured on a finite line segment above the surface.  The theoretical analysis of our method is
based on a Helmholtz--Kirchhoff-type identity for the quasiperiodic Green's
function, reciprocity relations for the associated scattering problems, and the high-frequency asymptotic analysis of the associated imaging function.
Finally, numerical experiments are carried out to illustrate the feasibility and
robustness of our method.
\end{abstract}



\section{Introduction}

This paper investigates the two-dimensional inverse scattering problem of time-harmonic acoustic plane waves 
by a periodic surface. 
Such inverse problems with periodic structures have received particular attention in diffraction gratings 
and photonic crystals owing to their crucial applications in optical device design (see, e.g. 
\cite{BaoCowsarMasters2001,BaoLi2022,LoewenPopov1997}).

Well-posedness results of direct scattering problems by periodic structures have been established 
by both the variational approach and the integral equation method (see, e.g., \cite{BaoLi2022,Kirsch1993LNP,Strycharz1999,YangZhang2012MMAS} and the references quoted there). 
Numerical methods have also been studied for solving direct scattering problems by periodic 
structures such as the finite element methods \cite{BaoLi2022} and the integral equation 
methods \cite{BaoLi2022,Bruno2019}. A comprehensive review can be found in \cite{BaoCowsarMasters2001,BaoLi2022}
and the references quoted there for the mathematical and numerical studies of direct scattering problems 
by periodic structures. 
In addition, fast algorithms for computing quasiperiodic Green's functions, which play an important 
role in the design of fast integral equation solvers for direct scattering problems by periodic structures, 
have also been developed (see, e.g., \cite{Linton1998JEM,ZZ2018} and the references quoted there).

For inverse scattering by periodic structures, uniqueness has been studied in several related settings, 
including periodic surfaces
\cite{Bao1994IP,HettlichKirsch1997IP,Kirsch1994,Strycharz1999,Xu2023SIAMJAPM,YangZhang2012MMAS}, 
recovery with a minimal number of incident plane waves
\cite{ElschnerHu2010IP,Elschner2003JIIPP,Elschner2003IP,ElschnerYamamoto2004IP}, 
and periodic media or structures \cite{BaoFriedman1995,YangZhang2011IP}.  
Reconstruction methods include factorization 
methods \cite{ArensGrinberg2005,ArensKirsch2003IP,HLZ2013,Lechleiter2010BIT,LN2013}, 
linear sampling methods \cite{YangZhangZhang2012IP,YangZhangZhang2013IPI,SunZhang2016},
two-step algorithms \cite{BrucknerElschner2003IP, BrucknerElschner2005MMAS},
and optimization-based methods \cite{Elschner2003SIAMJAP,ElschnerYamamoto2002AA,Hettlich2002IP,ZZ2014}.  
Recently, a two-stage method was proposed in \cite{NiuGuo2026SIAMJIS} to reconstruct a grating profile 
from limited-aperture measurement data, which consists of a data retrieval stage with a deep learning 
network and a shape reconstruction stage with an efficient Newton-type iterative algorithm that does not
require a forward solver at each iteration.
In \cite{DY2026}, the authors proposed a novel reconstruction method to reconstruct multilayered elastic 
periodic media using only one-sided near-field measurements, which combines a Newton-type iterative 
scheme with total variation (TV) regularization for sharp interface recovery and incorporates a 
segmentation-based postprocessing step that performs adaptive clustering to preserve the piecewise 
constant structure.
Some of the techniques from \cite{DY2026} were also employed in \cite{LWY26} for reconstructing multilayered periodic media from one-sided acoustic near-field data.
Recently, a direct imaging method and a reverse time migration method have been proposed for recovering 
a periodic array of penetrable scatterers in \cite{Nguyen2023} and in \cite{CaiChen2024JIIPP}, respectively. 

Direct imaging methods are attractive since they form the image directly from measurement data 
without using forward solvers and thus are fast and easy to implement. 
The direct imaging method was first proposed in \cite{Potthast2010IP} and then extended to many other
settings, such as inverse medium scattering \cite{ItoJinZou2012IP}, inverse scattering by multiple 
multiscale targets \cite{Liu2017IP} and inverse scattering with phaseless 
data \cite{JLZ2019SIAMJIS,LYZZ2024SIAMJIS,XZZ2019SIAMJIS,ZZ2018IP}.
In particular, direct imaging methods have been developed for recovering general unbounded rough 
surfaces (including periodic surfaces) in \cite{LiuZZ2018SIAMJIS} from near-field Cauchy data generated by point sources
and in \cite{Zhang2020AMASES} from scattered-field data generated by incident plane waves.  
Related elastic-wave versions were studied in \cite{HuLiuZZ2019IP,LiuZZ2019SIAMJAM}.
On the other hand, reverse time migration has been applied to reconstruct extended obstacles with 
acoustic waves in \cite{ChenChenHuang2013IP} and with electromagnetic waves in \cite{ChenHuang2013IP}.
Recently, reverse time migration has been developed for inverse acoustic scattering by locally rough 
surfaces in \cite{LWY2026}.  

Motivated by \cite{Zhang2020AMASES}, in this paper we develop a direct imaging method for reconstructing a periodic surface 
from scattered-field data generated by finitely many incident plane waves at a fixed frequency and 
measured on a horizontal line above the surface, based on the imaging function $I_\alpha(z)$ (see \eqref{p2-eq3} below). The imaging function $I_\alpha(z)$ is derived from a
Helmholtz--Kirchhoff-type identity for the quasiperiodic Green's function and reciprocity relations 
for the associated scattering problems (see Subsection \ref{p2-sec-highk-lattice}). 
Our analysis shows that the image of $I_\alpha(z)$ may contain infinitely many artifacts in the unbounded single-period strip (see Subsection \ref{p2-sec-artifacts}).
However, by further high-frequency asymptotic analysis of $I_\alpha(z)$, it is expected that under a certain condition on
the wavenumber and an associated quasiperiodic parameter (see \eqref{eq:3.16}), $I_\alpha(z)$ has the following properties:
for sampling points $z$ 
restricted to a fixed bounded sampling region containing one period of the periodic surface (denoted by \(\Gamma_{\rm per}\) in this paper), if the wavenumber is chosen sufficiently large, then $I_\alpha(z)$ takes large values when $z$ is near $\Gamma_{\rm per}$ and takes small values as $z$ moves away from $\Gamma_{\rm per}$; in particular, if we use measured scattered-field data with a sufficiently large wavenumber, then artifacts in the image of $I_\alpha$ over this bounded sampling region will become much less prominent, thereby enabling us to recover the true periodic surface $\Gamma_{\rm per}$ (rather than artifacts) via this imaging function (see Subsection \ref{sec1}).
It is worth noting that our high-frequency asymptotic analysis of $I_\alpha(z)$ is given by making use of properties of the associated scattering solutions as well as the Kusmin--Landau lemma for exponential sums.
Finally, numerical experiments are carried out to demonstrate the effectiveness and noise robustness of
our direct imaging method for the cases of Dirichlet, impedance, and transmission boundary conditions.
Compared with the direct imaging method proposed for general
unbounded rough surfaces in \cite{Zhang2020AMASES}, our method proposed
herein for periodic surfaces makes essential use of the periodic structure and achieves improved imaging performance with 
less measurement data under the same measurement height. In contrast to
the periodic-scatterer settings considered in \cite{CaiChen2024JIIPP,Nguyen2023}, the present work is 
devoted to periodic surface scattering.

The remainder of the paper is organized as follows. Section \ref{p2-sec2} introduces the mathematical model 
for the direct and inverse scattering problems under consideration. 
In Section \ref{p2-sec3}, we propose the direct imaging method based on the imaging function $I_\alpha$ and analyze the properties of $I_\alpha$.
In Section \ref{p2-sec4}, we describe the numerical implementation of our direct imaging method and present numerical experiments to illustrate its
effectiveness and noise robustness.
Some concluding remarks are given in Section \ref{p2-sec5}.
Several technical
proofs and auxiliary estimates are collected in Appendix \ref{app:technical-proofs}.

\section{The direct and inverse scattering problems}\label{p2-sec2}

We now present the direct and inverse scattering problems by periodic surfaces considered in this paper.
Without loss of generality, we may assume throughout this paper that the period of the periodic surface is $2\pi$. 

We introduce some notations used in this paper.
For any $x,y,z\in\mathbb{R}^2$, let $x=(x_1,x_2)$, $y=(y_1,y_2)$ and $z=(z_1,z_2)$.
Let $\Gamma:=\{(s, f(s)):s\in \mathbb{R}\}$ denote the periodic surface, where $f:\mathbb{R}\to \mathbb{R}$ is a continuous and bounded function with the period $2\pi$.
We assume further that $f$ is twice continuously differentiable. Let $f_{+}:=\sup_{s\in \mathbb{R}}f(s)$ and $f_{-}:=\inf_{s\in \mathbb{R}}f(s)$. 
Let $D^{\pm}:=\{(x_1, x_2):x_1\in \mathbb{R}, x_2\gtrless f(x_1)\}$
denote the half-spaces above and below $\Gamma$, respectively.
For any $h> f_{+}$, define $\Omega_{h}:=\{(x_1, x_2):x_1\in \mathbb{R}, f(x_1)<x_2<h\}$. 
For any $h\in \mathbb{R}$, define $\Gamma_{h}:=\{(x_1, x_2):x_1\in \mathbb{R}, x_2=h\}$ 
and $U_{h}:=\{(x_1, x_2):x_1\in \mathbb{R}, x_2 > h\}$.
Let $\mathbb{R}^2_{{\rm per}} := \{ x=(x_1,x_2)\in \mathbb{R}^2 :  -\pi <  x_1 < \pi \}$ be the single-period strip. 
For any $h_1>f_{+}$ and $h_2\in \mathbb{R}$ define
\begin{align*}
&\Gamma_{{\rm per}}: = \Gamma\cap \mathbb{R}^2_{{\rm per}},
&&D^{\pm}_{{\rm per}}:= D^{\pm}\cap \mathbb{R}^2_{{\rm per}},\\
&\Omega_{{\rm per},h_1}:=\Omega_{h_1}\cap \mathbb{R}^2_{{\rm per}}, 
&&\Gamma_{{\rm per},h_2}:= \Gamma_{h_2}\cap \mathbb{R}^2_{{\rm per}},
&&U_{{\rm per}, h_2}:= U_{h_2}\cap \mathbb{R}^2_{{\rm per}}
\end{align*}
to be the restrictions of $\Gamma$, $D^{\pm}$,  $\Omega_{h_1}$, $\Gamma_{h_2}$ and $U_{h_2}$, respectively, to one period with respect to the $x_{1}$-direction. 
For any set $O\subset\mathbb{R}^2$ and $n \in \mathbb{N}^+$ let $C^n(O)$ denote the space of $n$-times continuously differentiable functions on $O$ and let $C(O)$ denote the space of continuous functions on $O$. Denote by $\|\cdot \|_{\infty,O}$ the usual supremum norm for any function defined on $O\subset \mathbb{R}^2$. For any set $O\subset\mathbb{R}^2$, denote by $BC(O)$ the set of bounded and continuous functions on $O\subset \mathbb{R}^2$, a Banach space under the norm $\|\cdot\|_{\infty,O}$. 
For $0 < \gamma < 1$, denote by $BC^{0,\gamma}(\Gamma)$ the Banach space of functions $\phi \in BC(\Gamma)$, which are uniformly H\"{o}lder continuous with exponent $\gamma$, with the norm $\|\cdot\|_{0,\gamma,\Gamma}$ defined by 
$
\|\phi\|_{0,\gamma,\Gamma} := \|\phi\|_{\infty, \Gamma} + \sup_{{x,y \in \Gamma,  x \neq y}} {|\phi(x) - \phi(y)|} / {|x - y|^\gamma}.
$
For $0<\gamma<1$, let 
$
BC^{1,\gamma}(\Gamma) := \{ \phi \in BC(\Gamma): \mathrm{Grad} \phi \in BC^{0,\gamma}(\Gamma) \}$ under the norm 
$
\|\phi\|_{1,\gamma,\Gamma} := \|\phi\|_{\infty, \Gamma} + \|\mathrm{Grad}\phi\|_{0,\gamma,\Gamma}
$, where $\mathrm{Grad}$ denotes the surface gradient.
Moreover, for any $\lambda \in \mathbb{R}$, a function $g(x_1, x_2)$ with $x_1,x_2\in\mathbb{R}$ is called a $\lambda$-quasiperiodic function if $e^{-i\lambda x_1}g(x_1, x_2)$ is periodic in the $x_1$ direction with the period $2\pi$, that is, 
\[g(x_1+2\pi,x_2)e^{- i \lambda 2 \pi }=g(x_1,x_2).\]

In this paper, we consider two cases of periodic surface scattering problems, that is, the case when $\Gamma$ is a penetrable periodic surface and the case when $\Gamma$ is an impenetrable periodic surface.
Assume that $D^+$ is filled with a homogeneous medium with the wave number $k>0$.
If not stated otherwise, let $\theta\in (0, \pi)$ be a fixed incident angle and define $\alpha := k\cos(\theta)$. For each $m\in \mathbb{Z}$,  let $\alpha_{m}:=\alpha+m$ and let $\beta_{m}^{+}$ be given by 
\begin{align*}
\beta^{+}_{m}:=\begin{cases}\sqrt{k^2-\alpha_{m}^2}, \quad |\alpha_{m}|\leq k, \\
i\sqrt{\alpha_{m}^2-k^2}, \quad |\alpha_{m}|> k.
\end{cases}
\end{align*}
Throughout the paper, we assume that $|\alpha_n| \neq k$ for all $n\in \mathbb{Z}$
(that is, Wood's anomalies are avoided \cite{Bruno2019}) and thus $\beta^{+}_{n}\neq 0$ for all $n\in \mathbb{Z}$.

First, we describe the case when $\Gamma$ is a penetrable periodic surface. Assume that $D^{-}$ is filled with a homogeneous medium with the wave number $k'=k\sqrt{n'}>0$, where $n'>0$ denotes the refractive index in $D^{-}$ and $n'\neq 1$. 
Let $u^{i}$ be an $\alpha$-quasiperiodic incident wave propagating in the medium $D^+$; the explicit expression of $u^{i}$ will be described later.
Then the total field $u^{tot}$ is the sum of the incident wave $u^{i}$ and the scattered wave $u^{s}$ in $D^{+}$ and is given by the transmitted wave $u^{t}$ in $D^{-}$, that is,
\begin{align*}
u^{tot}=\left\{
\begin{aligned}
&u^{i}+u^{s}&& \text{in }D^{+}, \\
&u^{t}&& \text{in }D^{-}.
\end{aligned}\right. 
\end{align*}
Moreover, the total field $u^{tot}$ satisfies the following Helmholtz equations together with the transmission boundary condition on $\Gamma$:
\be\label{eq11-bc}
\Delta u^{tot}+k^2 u^{tot}=0&& \text{ in } D^{+},\label{eq5} \\
 \Delta u^{tot}+(k')^2 u^{tot}=0&& \text{ in } D^{-},\label{eq11} \\
u^{tot}\big|_{+}=u^{tot}\big|_{-},\quad
\frac{\partial u^{tot}}{\partial \nu}\big|_{+}=\frac{\partial u^{tot}}{\partial \nu}\big|_{-}&& \text{ on }\Gamma,
\en
where $\nu$ denotes the unit normal on $\Gamma$ pointing into $D^{+}$ and $+/-$
denote the limits from $D^+$ and $D^-$, respectively.
Here, $u^{tot}$, $u^{s}$ and $u^{t}$ are assumed to be $\alpha$-quasiperiodic functions due to the $\alpha$-quasiperiodic property of the incident wave $u^{i}$. 
Furthermore, to ensure the uniqueness of the scattering problem, $u^s$ and $u^t$ are required to satisfy the Rayleigh expansion conditions above and below $\Gamma$, respectively (see, e.g.,  \cite{BaoLi2022}). That is, $u^s$ and $u^{t}$ can be expressed by
\begin{align}
&u^{s}(x) = \sum_{j\in \mathbb{Z}}u_{j}^{+}e^{i\alpha_{j}x_1+i\beta^{+}_{j}x_2},\quad x\in U_{h_1}, \label{p2-eq1}\\
&u^{t}(x)=\sum_{j\in \mathbb{Z}}u_{j}^{-}e^{i\alpha_{j}x_1-i\beta^{-}_{j}x_2},\quad x\in \mathbb{R}^2 \backslash \overline{U_{h_2}},\label{p2-eq8}
\end{align}
with $h_1=f_+$, $h_2=f_-$, where $u^{+}_{j},u^{-}_{j}\in\mathbb{C}$
denote the Rayleigh coefficients and $\beta^{-}_{j}$ is given by
\begin{equation}\label{betaj-}
\beta^{-}_{j}:=\begin{cases}\sqrt{(k')^2-\alpha_{j}^2},\quad|\alpha_{j}|\le k',\\
i\sqrt{\alpha_{j}^2-(k')^2}, \quad |\alpha_{j}|> k'.
\end{cases}
\end{equation}
To avoid Wood's anomalies, we assume that $|\alpha_{j}|\neq k'$ for all $j\in \mathbb{Z}$ and thus $\beta_{j}^{-}\neq 0$ for all $j\in \mathbb{Z}$.
In the rest of the paper, we also call the conditions \eqref{p2-eq1} and \eqref{p2-eq8} as the 
$(\alpha, k)$-Rayleigh expansion condition in $U_{f_+}$ and the $(\alpha, k')$-Rayleigh expansion condition in $\mathbb{R}^2 \backslash \overline{U_{f_-}}$, respectively, in order to indicate their dependencies on the quasiperiodic parameter $\alpha$ and the wave numbers $k,k'$.
Note that for later use, for any $\tau \in \mathbb{R}$ and $\kappa >0$ and for any $h_1,h_2\in\mathbb{R}$, the condition \eqref{p2-eq1}
with $(\alpha,k)$ replaced by $(\tau,\kappa)$ and
the condition \eqref{p2-eq8} with $(\alpha,k')$ replaced by $(\tau,\kappa)$
are called the $(\tau,\kappa)$-Rayleigh expansion conditions in $U_{h_1}$ and $\mathbb{R}^2\backslash \overline{U_{h_2}}$, respectively.

Second, we describe the case when $\Gamma$ is an impenetrable periodic surface.
Let $u^{i}$ be an $\alpha$-quasiperiodic incident wave as in the transmission case.
Then the total field $u^{tot}$ is the sum of the incident wave $u^{i}$ and the scattered wave $u^{s}$ in $D^+$, that is, $u^{tot}=u^i+u^s$.
The total field $u^{tot}$ satisfies the following Helmholtz equation
\ben
\Delta u^{tot}+k^2 u^{tot}=0  \quad \text{in } D^{+}
\enn
as well as the following boundary condition
\ben
\mathscr{B}(u^{tot})=0  \quad \text{on } \Gamma, 
\enn
where $\mathscr{B}$ depends on the physical property of the periodic surface $\Gamma$. If the surface $\Gamma$ is a sound-soft boundary, then $\mathscr{B}(u^{tot}):=u^{tot}$. If the surface $\Gamma$ is an impedance boundary, then $\mathscr{B}(u^{tot}):={\partial u^{tot}}/{\partial \nu}+ik\rho u^{tot}$, where the constant $\rho\in \mathbb{C}$ with $\mathrm{Re}(\rho)>0$ denotes the impedance coefficient on $\Gamma$ and $\nu$ also denotes the unit normal on $\Gamma$ pointing into $D^{+}$.
Moreover, the scattered wave $u^{s}$ is required to satisfy the $(\alpha, k)$-Rayleigh expansion \eqref{p2-eq1} in $U_{f_+}$.
Here, $u^{tot}$ and $u^{s}$ are also assumed to be $\alpha$-quasiperiodic functions.

In this paper, we take the incident field $u^i$ to be
the $\alpha$-quasiperiodic incident wave given by
\begin{align}\label{p2-eq11}
u^i(x)=u^{i}(x, m):=e^{i\alpha_{m}x_1-i\beta^{+}_{m}x_2}\quad\textrm{with}~m\in\mathbb{Z}.
\end{align}
Note that for any $m\in \mathbb{Z}$, 
$u^{i}(x, m)$ satisfies the Helmholtz equation \eqref{eq5} in $D^+$.
Accordingly, the total field, the scattered wave and the transmitted wave are denoted as
$u^{tot}(x,m) $, $ u^s(x,m) $ and $ u^t(x,m) $, respectively.

For later use, we formulate the three scattering problems introduced in this subsection as the following boundary value problems.

\textbf{\em Transmission Boundary Value Problem (TBVP)}. Given $\alpha$-quasiperiodic functions $g_1\in BC^{1,\gamma}(\Gamma)$ and
$g_2\in BC^{0,\gamma}(\Gamma)$ with $\gamma \in (0,1)$, determine a pair of $\alpha$-quasiperiodic functions $(u^s,u^t)$ with $u^s\in C^{2}(D^{+})\cap C^{1}(\overline{D^{+}})$ and $u^t\in C^{2}(D^{-}) \cap C^{1}(\overline{D^{-}})$ such that the following conditions hold:

(i) $u^s$ is a solution of the Helmholtz equation
\eqref{eq5} in $D^+$;

(ii) $u^t$ is a solution of the Helmholtz equation \eqref{eq11} in $D^{-}$;

(iii) $u^{s}-u^{t}=g_1$ and
${\partial u^{s}}/{\partial \nu}-{\partial u^{t}}/{\partial\nu}=g_2$ on $\Gamma$;

(iv) $u^s$ and $u^t$ satisfy the $(\alpha, k)$-Rayleigh expansion \eqref{p2-eq1} in $U_{f_+}$ and the $(\alpha,k')$-Rayleigh expansion \eqref{p2-eq8} in $\mathbb{R}^2 \backslash \overline{U_{f_-}}$, respectively.

\textbf{\em Dirichlet Boundary Value Problem (DBVP)}. Given an $\alpha$-quasiperiodic function $g\in C(\Gamma)$, determine an $\alpha$-quasiperiodic function $u^s\in C^{2}(D^{+})\cap C(\overline{D^{+}})$ such that the following conditions hold:

(i) $u^s$ is a solution of the Helmholtz equation
\eqref{eq5} in $D^+$;

(ii) $u^{s}=g$ on $\Gamma$;

(iii) $u^s$ satisfies the $(\alpha, k)$-Rayleigh expansion \eqref{p2-eq1} in $U_{f_+}$.

\textbf{\em Impedance Boundary Value Problem (IBVP)}. Given an $\alpha$-quasiperiodic function $g\in BC^{0,\gamma}(\Gamma)$ with $\gamma \in (0,1)$ and the impedance coefficient $\rho\in \mathbb{C}$ with $\mathrm{Re}(\rho)>0$, determine an $\alpha$-quasiperiodic solution $u^s\in C^{2}(D^{+})\cap C^{1}(\overline{D^{+}})$ such that the following conditions hold:

(i) $u^s$ is a solution of the Helmholtz equation \eqref{eq5} in $D^+$;

(ii) $\partial u^{s} / \partial \nu +ik\rho u^{s}=g$ on $\Gamma$;

(iii) $u^s$ satisfies the $(\alpha, k)$-Rayleigh expansion \eqref{p2-eq1} in $U_{f_+}$.

For the well-posedness of the problems (TBVP), (DBVP) and (IBVP), we refer to \cite{Kirsch1993LNP,BaoLi2022,Strycharz1999,YangZhang2012MMAS}.

\begin{remark}\label{re2.1}
Let $u^i$ be given as in \eqref{p2-eq11}.
Note that if $u^s$ and $u^t$ are the scattered and transmitted fields of the scattering problem 
for the case when $\Gamma$ is the penetrable surface, then the pair of functions $(u^{s}, u^{t})$ satisfies the problem (TBVP) with the boundary data $(g_1, g_2)=(-u^{i}|_\Gamma, -\partial u^{i}/\partial \nu|_{\Gamma})$.
Moreover, if $u^s$ is the scattered field of the scattering problem for the case when $\Gamma$ is the sound-soft boundary (resp. the  impedance boundary), then $u^s$ satisfies the problem (DBVP) with the boundary data $g=-u^{i}|_{\Gamma}$ (resp. the problem (IBVP) with the boundary data $g=-(\partial u^{i}/\partial{\nu}+ik\rho u^{i})|_{\Gamma}$).
\end{remark}

We now describe the inverse problem considered in this paper. Define the finite set $B_{\alpha}:=\{m:\beta^{+}_{m}\in \mathbb{R}\}$. We choose $u^i(x, m)$ with $m\in B_{\alpha}$ as the incident waves and choose $\Gamma_{{\rm per},H}$ with some $H>f_{+}$ as the measurement surface. 
Then the inverse problem we consider is given as follows.

\textbf{\em Inverse Problem (IP)}. Let $\theta\in(0,\pi)$ be a fixed incident angle and let $H>f_{+}$. Then given the measured data $u^{s}(x, m)$ with $x\in \Gamma_{{\rm per},H}$ and $m\in B_{\alpha}$, reconstruct the surface $\Gamma_{{\rm per}}$ (or, equivalently, $\Gamma$).

\begin{remark}\label{re2.2}
Note that for each $m\in B_{\alpha}$, $u^{i}(x,m)$ is indeed a plane wave of the form
$e^{ik x \cdot d}$ with the direction $d=(\alpha_{m}/k,-\beta^+_{m}/k)$ in the unit circle.
Thus, for the problem (IP) we only use a finite number of plane waves as incident fields.
It is worth mentioning that the scattering problem associated with the incident field $u^{i}(x,m)$ for $m\in \mathbb{Z}\backslash B_{\alpha}$ will be used
in the analysis of our proposed numerical method for the problem (IP) (see Section \ref{p2-sec3} below).
\end{remark} 

\section{The direct imaging method for the inverse problem} \label{p2-sec3}

In this section, we propose a direct imaging method for numerically solving the inverse problem (IP).
As far as we know, there is no uniqueness result established yet for the problem (IP).
However, numerical experiments carried out later will show that if the wave number $k$ is sufficiently large, our method can indeed provide a satisfactory reconstruction of the periodic surface $\Gamma$.

Specifically, for the inverse problem (IP) and a fixed non-Wood quasiperiodic parameter $\alpha$, we introduce the following imaging function 
\be\label{p2-eq3}
I_{\alpha}(z):=\int_{\Gamma_{{\rm per}, H}}\left|U_{\alpha}(y,z)\right|^{2}ds(y),
\;\;\;\forall z\in\R^2_{{\rm per}}.
\en
Here, for $z=(z_1,z_2)\in\R^2$ and $y=(y_1,y_2)\in D^+$, $U_{\alpha}(y,z)$ is defined as 
\begin{align}\label{p2-eq2}
U_\alpha(y,z)&:=
\sum_{m\in B_{\alpha}}\frac{i}{4\pi\beta^{+}_m}{u^s(y,m)}e^{-i\alpha_{m}z_1+i\beta^{+}_{m}z_2}
-\sum_{m\in B_{\alpha}}\frac{i}{4\pi\beta^{+}_m} e^{-i\alpha_m(z_1-y_1)+i\beta^{+}_m(y_2-z_2)},
\end{align}
where \(u^s(\cdot,m)\) is the measured scattered field generated by the
incident plane wave \(u^i(\cdot,m)\).

In Subsection \ref{p2-sec-highk-lattice}, we will show that $U_\alpha(y,z)$ is the solution of an auxiliary scattering problem with the boundary data relevant to the function $F_\alpha$ defined 
in (\ref{p2-eq4}) below.
In Subsections \ref{p2-sec-artifacts} and \ref{sec1}, we will analyze the properties of 
the imaging function 
$I_{\alpha}(z)$ by studying those of $F_\alpha$.

\subsection{The auxiliary scattering problems}\label{p2-sec-highk-lattice}

In this subsection, we first define the function $F_\alpha$ and then formulate the auxiliary scattering problems which are necessary in the study of
the properties of $U_\alpha(y,z)$ and the imaging function $I_{\alpha}(z)$.

For $k>0$ and $\alpha\in(-k,k)$ let $G_{k,\alpha}(x,y)$ be the $\alpha$-quasiperiodic Green's function satisfying the Helmholtz equation (see, e.g., \cite{Linton1998JEM}):
\begin{align*} 
\Delta_{x}G_{k,\alpha}(x, y)+k^2G_{k,\alpha}(x, y)=-\sum_{n\in \mathbb{Z}}\delta(x-y-2n\pi  e_1)e^{i2n\pi \alpha },\quad x, y\in \mathbb{R}^2, 
\end{align*}
with $e_{1}:=(1, 0)$ and satisfying the $(\alpha, k)$-Rayleigh expansions in $x\in U_{y_{2}}$ and in $x \in \mathbb{R}^2\backslash \overline{U_{y_{2}}}$, where $\delta (\cdot)$ denotes the Dirac delta distribution.
In particular, for $x, y\in \mathbb{R}^2$ with $x-y\neq 2\pi n e_{1}$ ($n\in\mathbb{Z}$), $G_{k,\alpha}(x,y)$ has the following explicit expression (see \cite{BaoLi2022,Linton1998JEM}):
\begin{align}\label{p2-eq7} 
G_{k,\alpha}(x, y)=\frac{i}{4\pi}\sum_{j\in \mathbb{Z}}\frac{1}{\beta^{+}_{j}}e^{i\alpha_{j}(x_1-y_1)+i\beta^{+}_{j}|x_2-y_2|}.
\end{align}
It is also known from \cite{BaoLi2022,Linton1998JEM} that for $x, y\in \mathbb{R}^2$ with $x-y\neq 2\pi n e_{1}$ ($n\in\mathbb{Z}$),
\begin{align}\label{3.2}  
G_{k,\alpha}(x, y)=\frac{i}{4}\sum_{n\in \mathbb{Z}}H_{0}^{(1)}(k|x-y^{(n)}|)e^{i2n\pi \alpha },
\end{align}  
where $y^{(n)}:=y+(2n\pi,0)$ and $H_{0}^{(1)}$ denotes the Hankel function of the first kind of order zero.
This implies that
\begin{align}\label{p2-eq6}   
R(x,y):=G_{k,\alpha}(x, y)-\frac{i}{4}H_{0}^{(1)}(k|x-y|)\in C^{\infty}((\mathbb{R}^2 \times \mathbb{R}^2)\backslash W),
\end{align}  
where 
$W:=\{(x,y)\in\R^2\times\R^2:x=y+(2n\pi,0)~\textrm{for some}~n\in\Z\backslash\{0\}\}$ (see also \cite{Kirsch1993LNP}).
Let $\hat{\alpha}:=-\alpha$. Similarly,
the $\hat{\alpha}$-quasiperiodic Green's function 
$G_{k,\hat{\alpha}}(x,y)$ has the following expression 
\begin{align}\label{p2-eq21}
G_{k,\hat{\alpha}}(x,y)= \frac{i}{4\pi}\sum_{j\in\mathbb{Z}}\frac{1}{\hat{\beta}^{+}_j}e^{i\hat{\alpha}_j(x_1-y_1)+i\hat{\beta}^{+}_j|x_2-y_2|}
\end{align}
for $x, y\in \mathbb{R}^2$ with $x-y\neq 2\pi n e_{1}$ ($n\in\mathbb{Z}$). 
Here, for $m\in \mathbb{Z}$, $\hat{\alpha}_{m}:=-\alpha+m$ and $\hat{\beta}^{+}_{m}$ is given by 
\begin{align*}
\hat{\beta}^{+}_{m}:=\begin{cases}\sqrt{k^2-\hat{\alpha}_{m}^2},& |\hat{\alpha}_{m}| \leq k, \\ 
i\sqrt{\hat{\alpha}_{m}^2 - k^2},& |\hat{\alpha}_{m}| > k.
\end{cases}
\end{align*} 
Note that $\hat{\beta}_{m}^{+}\neq 0$ for all $m\in \mathbb{Z}$ since $\hat{\beta}^{+}_{m}=\beta^{+}_{-m}$.

The following lemma gives the Helmholtz-Kirchhoff-type identity for the quasiperiodic Green's function, whose proof can be found in \cite[Theorem 2.1]{CaiChen2024JIIPP} and \cite{Nguyen2023}.

\begin{lemma}\label{p2-thm9}
Let $H_{1},H_{2}\in\mathbb{R}$ with $H_{1}>H_{2}$. For $y,z\in U_{{\rm per},H_{2}}\backslash \overline{U_{{\rm per},H_{1}}}$ with $y\neq z$, the following identity holds:
\be\label{p2-eq22}
&&\left(\int_{\Gamma_{{\rm per},H_{1}}}
-\int_{\Gamma_{{\rm per},H_{2}}}\right)
\bigg[\frac{\partial G_{k,\hat{\alpha}}(x, y)}{\partial\nu(x)}\overline{G_{k,\hat{\alpha}}(x,z)}-G_{k,\hat{\alpha}}(x, y)
\frac{\partial\overline{G_{k,\hat{\alpha}}(x,z)}}{\partial\nu(x)}\bigg]ds(x)\\ \no
&&\qquad\qquad=G_{k, \hat{\alpha}}(z,y)-\overline{G_{k,\hat{\alpha}}(y,z)}.
\en
Here, $\nu(x)$ denotes the unit normal on $\Gamma_{{\rm per},H_1}$ (resp. $\Gamma_{{\rm per},H_2}$) pointing into $U_{{\rm per},H_1}$ (resp. $U_{{\rm per},H_2}$).
\end{lemma}

Define the right-hand side of \eqref{p2-eq22} to be $F_\alpha(y,z)$, that is, 
\begin{align}\label{p2-eq4}  
F_{\alpha}(y,z):= G_{k,\hat{\alpha}}(z,y)-\overline{G_{k,\hat{\alpha}}(y,z)}.
\end{align}
Then it is easy to see from the definition of $G_{k,\hat{\alpha}}$ (see \eqref{p2-eq21}) that $F_\alpha(y,z)$
can be extended as an analytic function in $(y,z)\in\mathbb{R}^2\times\mathbb{R}^2$, which is given by
\begin{align}
F_{\alpha}(y,z)=\frac{i}{2\pi} \sum_{j \in B_{\hat{\alpha}}} \frac{1}{\hat{\beta}^{+}_{j}} e^{i\hat{\alpha}_{j}(z_1 - y_1)} \cos(\hat{\beta}^{+}_{j}(z_2 - y_2)),\label{p2-eq24}
\end{align}
where $B_{\hat{\alpha}}$ is defined by $B_{\hat{\alpha}}:=\{n:\hat{\beta}^{+}_{n}\in \mathbb{R}\}$ (note that $B_{\alpha}=\{-n:n\in B_{\hat{\alpha}}\}$).
Thus $F_{\alpha}(y,z)$  is a finite sum of propagating modes that do not decay as $|z_2-y_2|\rightarrow+\infty$.

First, we present the results for the case with penetrable periodic surfaces. To this end, we introduce some wave fields associated with the quasiperiodic Green's function.
For a fixed $y\in D^{+}$, let $v^{tot}(x,y)$, $v^{s}(x,y)$ and $v^{t}(x,y)$ denote the total, 
scattered and transmitted fields, respectively, generated by the incident wave 
$G_{k,\alpha}(x,y)$ in $D^{+}$. Precisely, $v^{tot}(x,y)$ for $y\in D^{+}$ is given by
\begin{align*}
v^{tot}(x,y)&=\begin{cases}G_{k,\alpha}(x,y)+v^{s}(x,y), & x\in D^{+}, \\
v^{t}(x,y), & x\in D^{-}, \end{cases}
\end{align*}
where the pair of functions $(v^{s}(x,y), v^{t}(x,y))$ satisfies the problem (TBVP) with the boundary data $(g_{1}(x), g_2(x) ) =(-G_{k,\alpha}(x,y), -\partial G_{k,\alpha}(x,y)/\partial\nu(x))$ on $\Gamma$.
Moreover, for a fixed $y\in D^{-}$, let $v^{tot}(x,y)$, $v^{s}(x,y)$ and $v^{t}(x,y)$ denote the total, scattered and transmitted waves, respectively,  generated by the incident wave $G_{k',\alpha}(x,y)$ in $D^{-}$. Precisely, 
\begin{align*}
v^{tot}(x,y) = \begin{cases}v^{t}(x,y),\quad x\in D^{+},\\
G_{k',\alpha}(x,y)+v^{s}(x,y), \quad x\in D^{-}.
\end{cases}
\end{align*}
Here, $(v^{t}(x,y), v^{s}(x,y))$ satisfies the problem (TBVP) with the boundary data $(g_{1}(x), g_2(x)) = (G_{k',\alpha}(x,y), \partial G_{k',\alpha}(x,y)/\partial\nu(x))$ on $\Gamma$.

Analogously, define $\hat{v}^{tot}(x,y)$, $\hat{v}^{s}(x,y)$, and $\hat{v}^{t}(x,y)$ as the 
total, scattered and transmitted fields, respectively, with the quasiperiodic parameter 
$\alpha$ replaced by $\hat{\alpha}$. These are generated by the incident wave 
$G_{k,\hat{\alpha}}(x,y)$ in $D^{+}$ (for $y\in D^{+}$) or the incident wave
$G_{k',\hat{\alpha}}(x,y)$ in $D^{-}$ (for $y\in D^{-}$).  

The following lemma establishes the mixed reciprocity relationship between the scattered waves corresponding to quasiperiodic incident point source waves and the scattered waves corresponding to quasiperiodic incident waves \eqref{p2-eq11}, the proof of which can be found in \cite[Lemma 4.1]{YangZhang2012MMAS}. 
Such results hold also for the problems (DBVP) and (IBVP) (see \cite[Lemma 3.1]{YangZhang2012MMAS}).

\begin{lemma}\label{p2-thm7}
Let $u^{s}(x, m)$ be the scattered wave with respect to the incident wave $u^{i}(x,m)$ for the penetrable periodic surface $\Gamma$ as defined in Section \ref{p2-sec2}.  Let $\hat{v}^{s}(x,y)$ be the scattered wave of the problem (TBVP) with respect to the quasiperiodic parameter $\hat{\alpha}$, corresponding to the incident wave $G_{k, \hat{\alpha}}(x, y)$ for $y\in D^{+}$, as defined above. Note that $\hat{v}^{s}(x,y)$ has the $(\hat{\alpha}, k)$-Rayleigh expansion
\begin{align*}
\hat{v}^s(x, y) = \sum_{n\in \mathbb{Z}}\hat{v}^{s}_{n}(y)e^{i\hat{\alpha}_{n}x_1+i\hat{\beta}^{+}_{n}x_2},\quad x\in U_{f_{+}}.
\end{align*}
Then the following relationship holds
\begin{align*}
\hat{v}^{s}_{m}(y) = \frac{i}{4\pi \hat{\beta}^{+}_{m}}u^{s}(y, -m), 
\quad y\in D^{+}_{{\rm per}}, m\in \mathbb{Z}.
\end{align*}
\end{lemma}

We also need the reciprocity relation for the periodic surface scattering problem. 
Such a relation has been established for obstacle scattering problems (see \cite[Chapter 3.4]{CK2019}) and rough surface scattering problems (see \cite[Lemma 3.5 and the discussions 
before Lemma 3.5]{LiuZZ2018SIAMJIS}). The following result gives the reciprocity relation 
for penetrable periodic surfaces; its proof will be given in Appendix~\ref{app:proof-p2thm8}.
Note that such a relation holds also for the cases of impenetrable surfaces 
(see \cite[Lemma 3.3]{NiuLvGao2024IP}).

\begin{lemma}\label{p2-thm8}
The relation 
\begin{align}
v^{tot}(x,y)=\hat{v}^{tot}(y,x)\quad 
\label{p2-eq18}
\end{align}
holds for $x,y\in\mathbb{R}^2 \backslash\Gamma$  with  $x-y\notin\{(2n\pi,0):n\in\mathbb{Z}\}$.
\end{lemma}

Recall that the imaging function $I_\al(z)$ is defined in terms of $U_\alpha(y,z)$ 
(see \eqref{p2-eq3}) which is then given in terms of the measured scattering data
$u^{s}(y,m)$ (see \eqref{p2-eq2}). Thus, to give a justification of the imaging method based 
on the imaging function $I_\al(z)$ we need to analyze the property of $U_\alpha(y,z)$,
which relies on the following result on the relationship between $U_\alpha(y,z)$
and the function $F_\alpha(y,z)$ defined in \eqref{p2-eq4}.
The proof of Theorem \ref{p2-thm3}, which relies on Lemmas \ref{p2-thm9}, \ref{p2-thm7} and \ref{p2-thm8}, will be given in Appendix~\ref{app:proof-p2thm3}.
 
\begin{theorem}\label{p2-thm3}
Choose $H,H'\in\mathbb{R}$ with $H>f_{+}$ and $H'<f_{-}$.
Let $\Gamma_{{\rm per},H}$ be the measurement surface.
For $m\in B_{\alpha}$ let $u^{s}(x, m)$ be the scattered wave with respect to the incident wave $u^{i}(x,m)$ for the penetrable periodic surface $\Gamma$.
For $z\in\R^2$ let $U_\alpha(y,z)$ be defined as in \eqref{p2-eq2} for $y\in D^{+}$
and let $V^{s}(y,z)$ and $V^{t}(y,z)$ be defined by 
\begin{align}
V^{s}(y,z) &:= \int_{\Gamma_{{\rm per},H}} \left( \frac{\partial \hat{v}^s(x, y)}{\partial \nu(x)} \overline{G_{k, \hat{\alpha}}(x, z)} - \hat{v}^{s}(x, y) \frac{\partial \overline{G_{k, \hat{\alpha}}(x, z)}}{\partial \nu(x)} \right) ds(x) \notag \\
&\; \quad + \int_{\Gamma_{{\rm per},H'}} \left( \frac{\partial G_{k, \hat{\alpha}}(x, y)}{\partial \nu(x)} \overline{G_{k, \hat{\alpha}}(x, z)} - G_{k, \hat{\alpha}}(x, y) \frac{\partial \overline{G_{k, \hat{\alpha}}(x, z)}}{\partial \nu(x)} \right) ds(x), \quad y \in D^{+}, \label{p2-eq20} \\
V^{t}(y,z) &:= \int_{\Gamma_{{\rm per},H}} \left(\frac{\partial \hat{v}^{t}(x,y)}{\partial \nu(x)} \overline{G_{k,\hat{\alpha}}(x,z)}-\hat{v}^{t}(x,y)\frac{\partial\overline{G_{k,\hat{\alpha}}(x,z)}}{\partial \nu (x)} \right) ds(x),\quad  y \in D^{-}, \notag
\end{align}
where $\nu(x)$ denotes the unit normal on $\Gamma_{{\rm per},H}$ (resp. $\Gamma_{{\rm per},H'}$) pointing into $U_{{\rm per},H}$ (resp. $U_{{\rm per},H'}$).
Here, $\hat{v}^s(x, y)$ and $\hat{v}^t(x, y)$ denote the scattered and transmitted waves, respectively, of the problem (TBVP) with respect to the quasiperiodic parameter $\hat{\alpha}$, corresponding to the incident wave 
$G_{k,\hat{\alpha}}(x,y)$ for $y\in D^{+}$ or 
$G_{k',\hat{\alpha}}(x,y)$ for $y\in D^{-}$.
Then $U_\alpha(y,z)=V^{s}(y,z)$ for $y\in D^{+}$ and $z\in U_{{\rm per},H'}\ba\ov{U_{{\rm per},H}}$.

Further, $(V^{s}(y,z), V^{t}(y,z))$ satisfies the problem (TBVP) with boundary data 
$(g_1(y),g_2(y))=(-F_\alpha(y,z),-\partial F_\alpha(y,z)/\pa{\nu(y)})$, $y\in\G$, 
where $F_\alpha(y,z)$ is defined by \eqref{p2-eq4}. 
\end{theorem}

Second, we present the results for the cases with impenetrable periodic surfaces similar to 
Theorem \ref{p2-thm3}.
For a fixed $y\in D^{+}$, let $v^{tot}(x,y)$ and $v^{s}(x,y)$ denote the total and 
scattered fields, respectively, generated by the incident wave 
$G_{k,\alpha}(x,y)$ in $D^{+}$. Precisely,
$v^{tot}(x,y)=G_{k,\alpha}(x,y)+v^{s}(x,y)$, $x\in D^{+}$, where $v^{s}(x,y)$
satisfies the problem (DBVP) with boundary data $g(x)=-G_{k,\alpha}(x,y)$ for $x\in\Gamma$ in the case of sound-soft boundaries or the problem (IBVP) with boundary data $g(x)=-[\partial G_{k,\alpha}(x,y)/\partial\nu(x)+ik\rho G_{k,\alpha}(x,y)]$ for $x\in\Gamma$ in the case of impedance boundaries.
Analogously, for $y\in D^{+}$, define $\hat{v}^{tot}(x,y)$ and $\hat{v}^{s}(x,y)$ as the 
total and scattered fields, respectively, with the quasiperiodic parameter 
$\alpha$ replaced by $\hat{\alpha}$; these fields are generated by the incident wave 
$G_{k,\hat{\alpha}}(x,y)$ in $D^{+}$.
Note that the results in Lemmas \ref{p2-thm7} and \ref{p2-thm8} also hold for the cases with 
impenetrable periodic surfaces (see the discussions before Lemmas \ref{p2-thm7} and \ref{p2-thm8}). Therefore, with the help of Lemma \ref{p2-thm9}, 
Theorems \ref{p2-thm1} and \ref{p2-thm2} below can also be proved for the problems (DBVP) 
and (IBVP), respectively, similarly to Theorem \ref{p2-thm3}.

\begin{theorem}\label{p2-thm1}   
Choose $H,H'\in\mathbb{R}$ with $H>f_{+}$ and $H'<f_{-}$.
Let $\Gamma_{{\rm per},H}$ be the measurement surface.
For $m\in B_{\alpha}$ let $u^{s}(x,m)$ be the scattered wave with respect to the incident wave $u^{i}(x,m)$ for the sound-soft periodic surface $\Gamma$.
For $z\in\R^2$ and for $y\in D^{+}$ let $U_\alpha(y,z)$ be defined as in \eqref{p2-eq2}
and let $V^{s}(y,z)$ be defined as in \eqref{p2-eq20}, where $\hat{v}^s(x, y)$ denotes the scattered wave of the problem (DBVP) with respect to the quasiperiodic parameter $\hat{\alpha}$, corresponding to the incident wave 
$G_{k,\hat{\alpha}}(x,y)$ for $y\in D^{+}$.
Then $U_\alpha(y,z)=V^{s}(y,z)$ for $z\in U_{{\rm per},H'}\ba\ov{U_{{\rm per},H}}$ and $y\in D^{+}$. 
Further, $U_\alpha(y,z)$ satisfies the problem (DBVP) with boundary data $g(y)=-F_\alpha(y,z)$, $y\in\Gamma$, where $F_\alpha(y,z)$ is defined by \eqref{p2-eq4}. 
\end{theorem}

\begin{theorem}\label{p2-thm2}
Choose $H,H'\in\mathbb{R}$ with $H>f_{+}$ and $H'<f_{-}$.
Let $\Gamma_{{\rm per},H}$ be the measurement surface.
For $m\in B_{\alpha}$ let $u^{s}(x,m)$ be the scattered wave with respect to the incident wave $u^{i}(x,m)$ for the impedance periodic surface $\Gamma$ 
with the impedance coefficient $\rho$.
For $z\in\R^2$ and for $y\in D^{+}$ let $U_\alpha(y,z)$ be defined as in \eqref{p2-eq2}
and let $V^{s}(y,z)$ be defined as in \eqref{p2-eq20}, where $\hat{v}^s(x, y)$ denotes the scattered wave of the problem (IBVP) with respect to the quasiperiodic parameter $\hat{\alpha}$, corresponding to the incident wave 
$G_{k,\hat{\alpha}}(x,y)$ for $y\in D^{+}$.
Then $U_\alpha(y,z)=V^{s}(y,z)$ for $z\in U_{{\rm per},H'}\ba\ov{U_{{\rm per},H}}$ and $y\in D^{+}$. 
Further, $U_\alpha(y,z)$ satisfies the problem (IBVP) with boundary data 
$g(y)=-(\partial F_\alpha(y,z)/\pa{\nu(y)}+ik\rho F_\alpha(y,z))$, $y\in\Gamma$, and the impedance 
coefficient $\rho$, where $F_\alpha(y,z)$ is defined by \eqref{p2-eq4}.
\end{theorem}

\begin{remark}\label{rem3.7}
We note that Theorems~\ref{p2-thm3}--\ref{p2-thm2} hold for arbitrarily fixed $H,H'$ satisfying $H>f_{+}$ and $H'<f_{-}$. Hence it is easy to see from 
the well-posedness of the considered scattering problems that for every $z\in\mathbb R^2_{{\rm per}}$, $U_\alpha(\cdot,z)$ is the unique upward 
radiating solution in $D^+$ for either the Dirichlet 
problem (DBVP), the impedance problem (IBVP) or the transmission problem (TBVP), with corresponding boundary data
$-F_\alpha(\cdot,z)|_\Gamma$,
$-(\partial_\nu+ik\rho)F_\alpha(\cdot,z)|_\Gamma$ and $(-F_\alpha(\cdot,z),-\partial_\nu F_\alpha(\cdot,z))|_\Gamma$.
\end{remark}

\subsection{Artifacts of the imaging function}\label{p2-sec-artifacts}

In this subsection, we present some property of the imaging function $I_\alpha$, which shows that the image of $I_\alpha$ in the unbounded domain $\mathbb{R}^2_{{\rm per}}$ may have an infinite number
of artifacts.
As seen from \eqref{p2-eq24}, for fixed \(k\) the function $F_{\alpha}(y,z)$ 
is a finite sum of propagating modes with each term containing a cosine function of 
$\hat{\beta}^+_j(z_2-y_2)$, where $z=(z_1,z_2)$ and $y=(y_1,y_2)$, so it does not decay monotonically with $z_2$.
Moreover, we have the following lemma on the function $F_\alpha$.

\begin{lemma}\label{p2-thm10}
Let $k>0$ and $\alpha\in(-k,k)$ be fixed numbers such that $|\alpha+m|\ne k$
for every $m\in\mathbb Z$.
Then there exists a sequence $\{s_n\}$, which depends only on $k$ and $\alpha$, such that $s_n\to+\infty$ and \(\lim_{n\to +\infty} E(s_n)=0\), where
\begin{align*}
E(s)
:=\sup_{y,z\in\mathbb R^2}
\Bigl(
|F_\alpha(y,z+(0,s))-F_\alpha(y,z)|
+k^{-1}\sum^{2}_{l=1}
|\partial_{y_l}F_\alpha(y,z+(0,s))-\partial_{y_l}F_\alpha(y,z)|
\Bigr).
\end{align*}
\end{lemma}

\begin{proof}
Note that a direct calculation using \eqref{p2-eq24} gives that for any $t\in\mathbb{R}$,
\begin{align}
E(t)
\le\frac{3 S}{2\pi}
\max_{j\in B_{\hat\alpha}}
|e^{i\hat\beta_j^+t}-1|=\frac{3\sqrt{2}S}{2\pi}
\max_{j\in B_{\hat\alpha}}
|1-\cos(\hat\beta_j^+t)|
^{1/2}
\end{align}
with \(
S:=\sum_{j\in B_{\hat{\alpha}}}{1}/{|\hat{\beta}^{+}_{j}|}>0
\).
Thus it is sufficient to prove that for any $\epsilon>0$, there exists a sequence $\{t_n\}$ such that $t_n\to+\infty$ and
\begin{align}\label{eq13}
|1-\cos(\hat{\beta}^{+}_{j}t_n)|<\epsilon\quad \textrm{for all}~j\in B_{\hat{\alpha}}.
\end{align}

It remains to construct the required sequence $\{t_n\}$ for a fixed $\epsilon>0$. Let $M$ be the number of elements in $B_{\hat{\alpha}}$. Choose an integer $L$ so large that $|1-\cos s|<\epsilon$ for any $s\in\mathbb{R}$ satisfying ${\rm dist}(s,2\pi\mathbb{Z})\leq 2\pi/L$.
For any $\Delta>1$, consider the $L^{M}+1$ points
\[
P_\ell:=\left(\left\{\frac{\hat{\beta}^{+}_{j}\ell\Delta}{2\pi}\right\}\right)_{j\in B_{\hat{\alpha}}}\in [0,1)^M,\qquad \ell=0,\ldots,L^M,
\]
where $\{\cdot\}$ denotes the fractional part. Partition $[0,1)^M$ into $L^M$ congruent cubes of side length $1/L$. By the pigeonhole principle, there exist $0\le \ell_0<\ell_1\le L^M$ such that $P_{\ell_0}$ and $P_{\ell_1}$ belong to the same cube. Hence, with $t=(\ell_1-\ell_0)\Delta$, for every $j\in B_{\hat{\alpha}}$ the number $\hat{\beta}^{+}_{j}t/(2\pi)$ has distance at most $1/L$ from an integer. Therefore
\(
|1-\cos(\hat{\beta}^{+}_{j}t)|<\epsilon\) for \(j\in B_{\hat{\alpha}}\).

Now choose $\Delta_0>1$. Then for $\Delta=\Delta_0$, we select $t_0$ in the above way. After $t_n$ has been chosen, we repeat the same pigeonhole argument with $\Delta=\Delta_{n+1}:=t_n+1$ to obtain $t_{n+1}$. Note that $t_{n+1}\ge t_n+1$. This gives the required sequence $\{t_n\}$ satisfying $t_n\to+\infty$ and \eqref{eq13}. The proof is thus complete.
\end{proof}

\begin{remark}
It is clear from Lemma~\ref{p2-thm10} that for any $y\in\mathbb{R}^2$, there would be an infinite number 
of $z^{(n)}=(z^{(n)}_1,z^{(n)}_2)\in\mathbb{R}^2$ with $z^{(n)}_1=y_1$ and $z^{(n)}_2$ going to infinity such that $F_{\alpha}(y,z^{(n)})$ is close to the largest peak $F_{\alpha}(y,y)$.
\end{remark}

Applying
Lemma~\ref{p2-thm10}, we now have the following theorem on the imaging function $I_{\alpha}$.

\begin{theorem}\label{thm:single-alpha-indicator-recurrence}
Let $k>0$ and $\alpha\in(-k,k)$ be fixed numbers such that $|\alpha+m|\ne k$ for every
$m\in\mathbb Z$. Then there exists a sequence $\{s_n\}$, which depends only
on $k$ and $\alpha$, such that $s_n\to+\infty$ and
\begin{align}
\lim_{n\rightarrow+\infty}\sup_{z\in\mathbb R^2_{\rm per}}
\left|I_\alpha(z+(0,s_n))-I_\alpha(z)\right|
=0.\label{eq:uniform-indicator-recurrence}
\end{align}
\end{theorem}

\begin{proof}
We only give the proof for the Dirichlet case. The impedance and transmission cases can follow by similar arguments.
Set $\mathcal H=L^2(\Gamma_{{\rm per},H})$ and let $\{s_n\}$ be the sequence given as in Lemma~\ref{p2-thm10}.
Then by the well-posedness of the problem (DBVP) (see, e.g.,
\cite{Kirsch1993LNP}), the formula \eqref{p2-eq24},
Theorem~\ref{p2-thm1}, Remark~\ref{rem3.7} and Lemma~\ref{p2-thm10}, 
there exists a constant $C_D>0$, depending only on $k,\Gamma$ and $H$, such that
\begin{align}
&\sup_{z\in\mathbb R^2_{\rm per}}
\|U_\alpha(\cdot,z+(0,s_n))
-U_\alpha(\cdot,z)\|_{\mathcal H}\nonumber\\
&\quad\le
C_D\sup_{y\in\Gamma_{\rm per},~
z\in\mathbb R^2_{\rm per}}
|F_\alpha(y,z+(0,s_n))-F_\alpha(y,z)|
\le C_DE(s_n),
\label{33.1}\\
&\sup_{z\in\mathbb R^2_{\rm per}}
\|U_\alpha(\cdot,z)\|_{\mathcal H}
\le C_D\sup_{y,z\in\mathbb R^2}|F_\alpha(y,z)|\le \frac{C_D}{2\pi}
\sum_{j\in B_{\hat\alpha}}\frac1{\hat\beta_j^+}.
\label{33.2}
\end{align}
Consequently, we can apply Lemma \ref{p2-thm10}, \eqref{33.1} and \eqref{33.2} to obtain that as $n \to +\infty$,
\begin{align*}
&\sup_{z\in\mathbb R^2_{\rm per}}
|I_\alpha(z+(0,s_n))-I_\alpha(z)|\\&\le \sup_{z\in\mathbb R^2_{\rm per}}
\left\{\left\|U_\alpha(\cdot,z+(0,s_n))
-U_\alpha(\cdot,z)\right\|_{\mathcal H}
\left(\|U_\alpha(\cdot,z+(0,s_n))\|_{\mathcal H}+\|U_\alpha(\cdot,z)\|_{\mathcal H}\right)\right\}\\
&\le  \frac{C_D^2}{\pi}E(s_n)
\sum_{j\in B_{\hat\alpha}}\frac1{\hat\beta_j^+} \rightarrow0.
\end{align*}
\end{proof}

\begin{remark}\label{rem:artifact-curves}
Theorem~\ref{thm:single-alpha-indicator-recurrence} implies that if $I_\alpha$ takes large values on $\Gamma_{\rm per}$, then it also takes large values on $\{x+(0,s_n):x\in\Gamma_{\rm per}\}$ for all sufficiently large $s_n$.
This means that the image of $I_\alpha$ in the unbounded domain $\mathbb{R}^2_{{\rm per}}$ may have an infinite number
of artifacts.
In the next subsection, we will develop a direct imaging method for reconstructing the true periodic surface $\Gamma_{\rm per}$ (rather than artifacts) by studying the high-frequency properties of $I_\alpha$ (see Remark \ref{re3.14}).
\end{remark}

\subsection{Analysis of the imaging function at high frequencies}\label{sec1}
By Theorems~\ref{p2-thm3}--\ref{p2-thm2} it is known that the imaging 
function $I_\al(z)$ defined in \eqref{p2-eq3} is relevant to the solution of either the Dirichlet 
problem (DBVP), the impedance problem (IBVP) or the transmission problem (TBVP), with corresponding boundary data $g_D$, $g_I$ and $g_T$, where for $y\in\Gamma$,
\begin{equation}\label{data-q}
g_\star(y,z):=
\begin{cases}
-F_\alpha(y,z), & \star=D,\\
-\bigl(\partial_{\nu(y)}+ik\rho\bigr)F_\alpha(y,z),
& \star=I,\\
(g_{\star,1}(y,z),g_{\star,2}(y,z))=\bigl(-F_\alpha(y,z),-\partial_{\nu(y)} F_\alpha(y,z)\bigr)
, & \star=T.
\end{cases}
\end{equation}
In this subsection, we give a theoretical analysis of the imaging function $I_{\alpha}$ at high frequencies by studying the high-frequency behaviors of $g_\star$ ($\star=D,I,T$).

For every \(y,z\in \R^2\),
let $a=z_1-y_1$ and $b=z_2-y_2$.
Then it follows from \eqref{p2-eq4}, \eqref{3.2} and the fact $\Rt [H_0^{(1)}(\cdot)]=J_0(\cdot)$ that
\be\label{eq:3.15}
F_{\alpha}(y,z)
&=&\frac{ i}{2} J_0\!\big(k |y-z|\big)+R_{\alpha,k}^{(0)}(y,z),
\en
where
\ben
R_{\alpha,k}^{(0)}(y,z)
&=&\frac{i}{2}\left(\sum_{n\ge1} e^{-2\pi i n\alpha}J_0\left(k r_n^+(a,b)\right)
+\sum_{n\ge1} e^{2\pi i n\alpha}J_0\left(k r_n^-(a,b)\right)\right)
\enn
with
$r_n^+(a,b):=\sqrt{(2\pi n-a)^2+b^2}$ and $r_n^-(a,b):=\sqrt{(2\pi n+a)^2+b^2}$. Hereafter, $J_n$ denotes the Bessel function of order $n$.
Differentiating each term of the series on the right‑hand side of \eqref{eq:3.15} formally gives
\begin{align}
  \partial_{y_1}F_\alpha(y,z)
  &=
  \frac{ i}{2}k\frac{z_1-y_1}{|y-z|}J_1\!\big(k|y-z|\big)
  +R_{\alpha,k}^{(1)}(y,z),
  \label{eq:3.30}
  \\
  \partial_{y_2}F_\alpha(y,z)
  &=
  \frac{ i}{2}k\frac{z_2-y_2}{|y-z|}J_1\!\big(k|y-z|\big)
  +R_{\alpha,k}^{(2)}(y,z),
  \label{eq:3.31}
\end{align}
where use has been made of the fact that $J_0'(\cdot)=-J_1(\cdot)$ and
\begin{align*}
R_{\alpha,k}^{(1)}(y,z)&=\frac{i}{2}\left(\sum_{n\geq 1} e^{-2\pi in\alpha}k\frac{a-2\pi n}{r^+_n(a,b)}J_1(k r^+_n(a,b))+\sum_{n\geq 1}e^{2\pi in\alpha}k\frac{a+2\pi n}{r^-_n(a,b)}J_1(k r^-_n(a,b))\right),\\
R_{\alpha,k}^{(2)}(y,z)&=\frac{i}{2}\left(\sum_{n\geq 1}e^{-2\pi in\alpha}k\frac{b}{r^+_n(a,b)}J_1(k r^+_n(a,b))+\sum_{n\geq 1}e^{2\pi in\alpha}k\frac{b}{r^-_n(a,b)}J_1(k r^-_n(a,b))\right).
\end{align*}

The following theorem presents the high-frequency properties of $F_\alpha$.
The proof of Theorem \ref{thm:3.8} is given in Appendix~\ref{app:proof-thm38}.
    
\begin{theorem}\label{thm:3.8}
Let $k>1$. Assume that for some $\mu\in[0,1)$ and $c_0>0$, $(k,\alpha)$ satisfies 
the quantitative non-Wood condition
\begin{align}\label{eq:3.16}
\Delta_\alpha(k):=
\min\Big\{\dist\!\big(k-\alpha,\Z\big),\ \dist\!\big(k+\alpha,\Z\big)\Big\}
\ge c_0 k^{-\mu}.
\end{align}
Let $H>0$ be fixed. Then for \((y,z)\in \R^2\times \R^2\) with \(z\in K_y  :=y+[-\pi,\pi]\times[-H,H]\), $F_\alpha(y,z)$, $\partial_{y_1}F_\alpha(y,z)$ and $\partial_{y_2}F_\alpha(y,z)$ have the forms \eqref{eq:3.15}, \eqref{eq:3.30} and \eqref{eq:3.31}, respectively,
with the estimates
\begin{align}
\left|R_{\alpha,k}^{(0)}(y,z)\right|
&\le
C_{H,c_0}
k^{-(1-\mu)/4},\label{eq:3.331}\\
\left|R_{\alpha,k}^{(1)}(y,z)\right|
&\le
C_{H,c_0}
 k^{(3+\mu)/4},
\label{eq:3.32}
\\
\left|R_{\alpha,k}^{(2)}(y,z)\right|
&\le
C_{H} k^{1/2}.
\label{eq:3.33}
\end{align}
where $C_{H,c_0}$ is a constant depending only on $H,c_0$ and $C_{H}$ is a constant depending only on $H$.
\end{theorem}

\begin{remark}\label{rem:3.9}
The quantitative condition \eqref{eq:3.16} is a mild condition on avoiding Wood's anomalies. We note that \eqref{eq:3.33} still holds without the condition \eqref{eq:3.16} (see the proof of Theorem \ref{thm:3.8} in Appendix~\ref{app:proof-thm38}).
\end{remark}

\begin{remark}\label{333.12}
Theorem \ref{thm:3.8} implies that, on bounded sampling windows, the leading behavior of \(F_\alpha(y,z)\), \(\partial_{y_1}F_\alpha(y,z)\) 
and \(\partial_{y_2}F_\alpha(y,z)\) for sufficiently large $k$ is governed by the Bessel functions $J_0(k|y-z|)$ and $J_1(k|y-z|)$; it is known that the largest peaks of $J_0(k|y-z|)$ and $J_1(k|y-z|)$ for sufficiently large $k$ concentrate near $z=y$ and these two functions decay as $z$ moves away from $y$ (see, e.g., \cite{CK2019}). We now present Figure~\ref{p2-fig6} to illustrate this local asymptotic property. 
Let $\theta=\pi/5$, so $\alpha= k\cos(\pi/5)$.  
Figure \ref{p2-fig6} shows the plots of $|F_\alpha(y,z)|$, $|\partial_{y_1}F_\alpha(y,z)|$ and $|\partial_{y_2}F_\alpha(y,z)|$ in the first, second, and third rows, respectively, 
where $y=(0,0)$ and $z\in [-\pi,\pi]\times[-100,100]$. 
The plots in each row correspond to $k=3,6,24$, respectively.
It is observed from Figure~\ref{p2-fig6} that, on bounded sampling windows,
with \(k\) increasing, the largest peaks of the images of 
\(F_\alpha(y,z)\), \(\partial_{y_1}F_\alpha(y,z)\) and \(\partial_{y_2}F_\alpha(y,z)\) 
are going to concentrate near \(z=y\), while other peaks of the images of these functions are 
getting much smaller. 
This is in agreement with the Bessel function approximations ($J_0$ and $J_1$) in their local 
asymptotics for $k$ large enough in Theorem~\ref{thm:3.8}.

\begin{figure}[htbp]
  \centering
  \subfigure[$|F_\alpha(y,z)|$, $k=3$]{
  \begin{minipage}[b]{0.32\textwidth}
    \centering
\includegraphics[width=\textwidth]{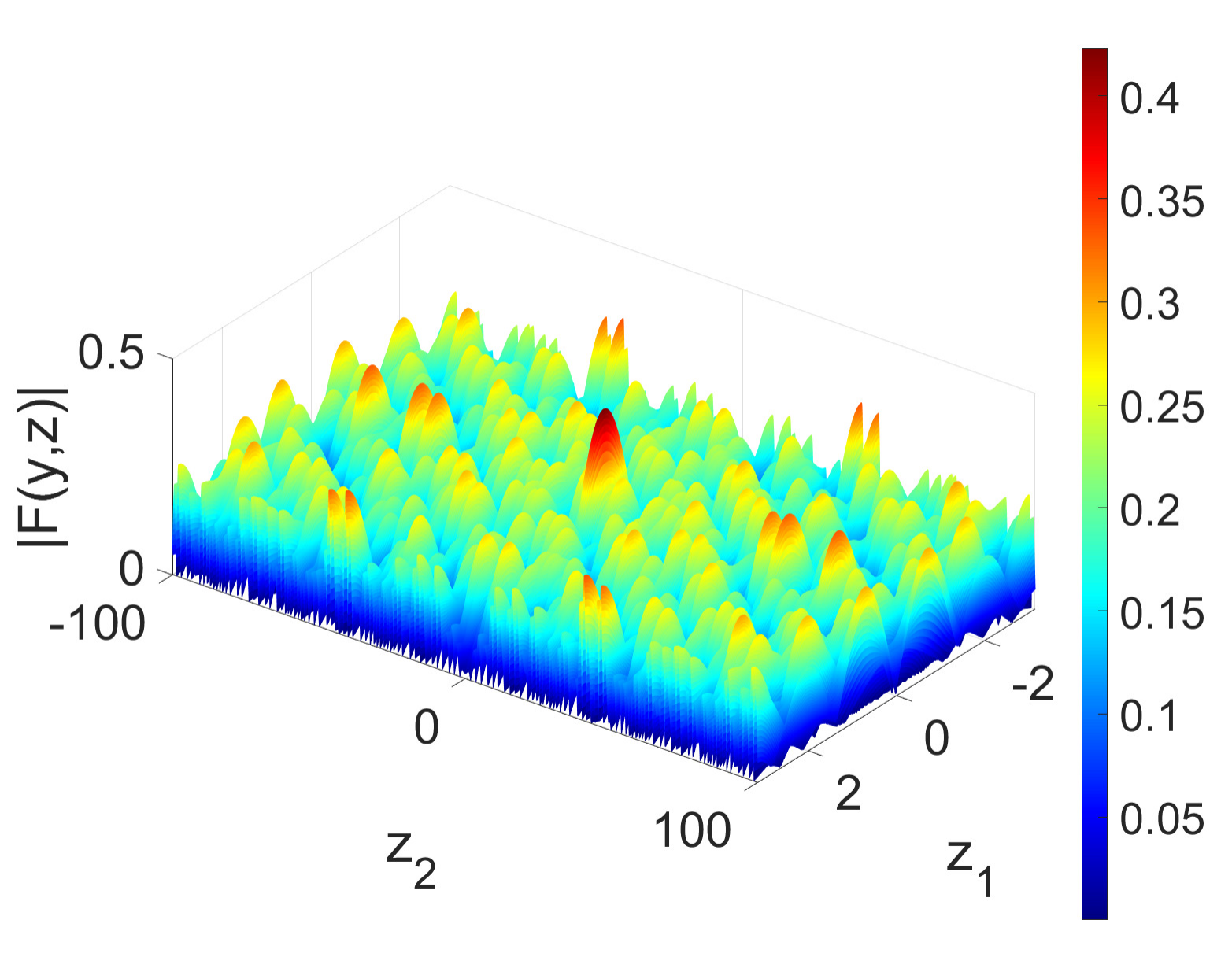}
  \end{minipage}}
  \hfill
  \subfigure[$|F_\alpha(y,z)|$, $k=6$]{
  \begin{minipage}[b]{0.32\textwidth}
    \centering
\includegraphics[width=\textwidth]{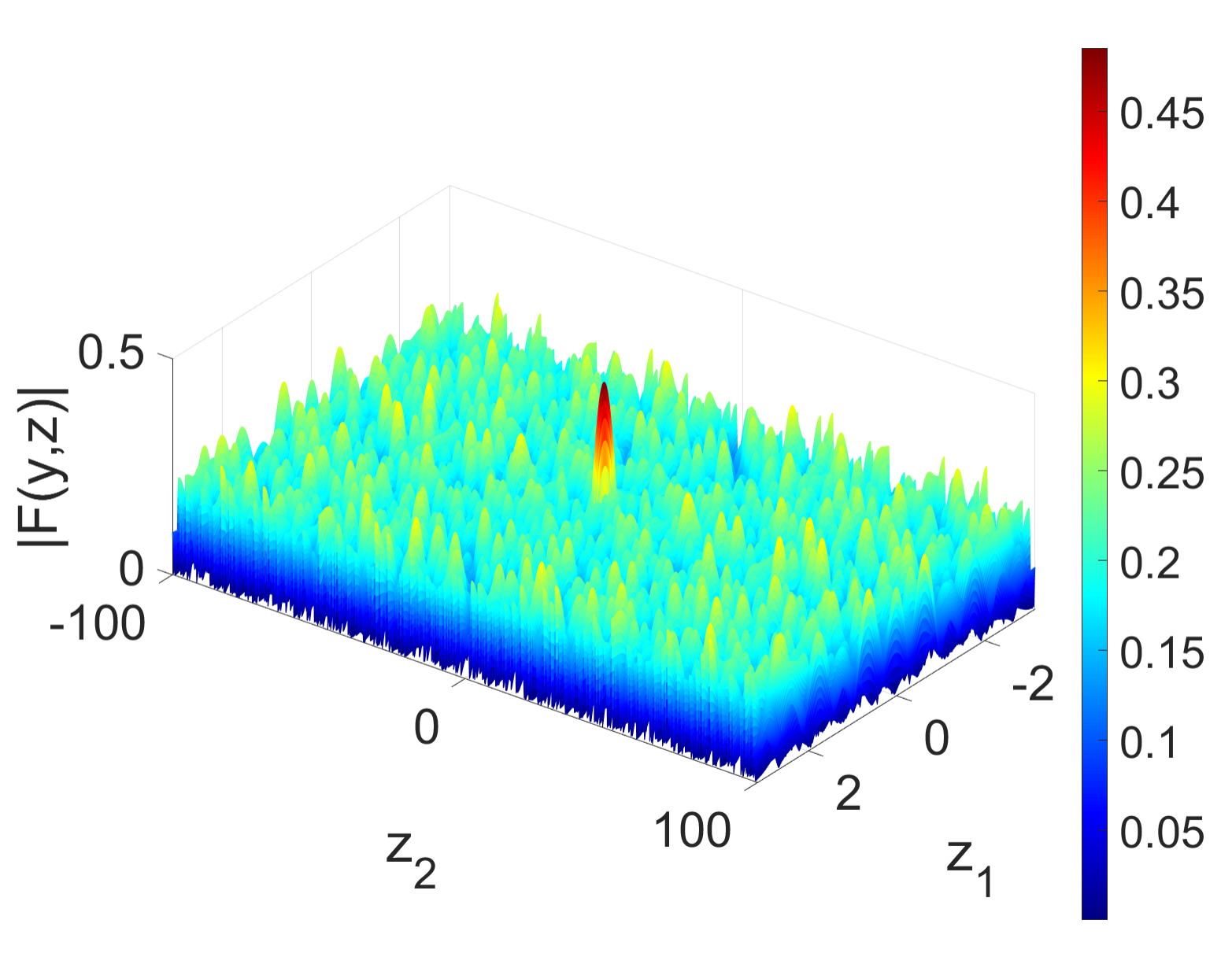}
  \end{minipage}}
  \hfill
  \subfigure[$|F_\alpha(y,z)|$, $k=24$]{
  \begin{minipage}[b]{0.32\textwidth}
    \centering
\includegraphics[width=\textwidth]{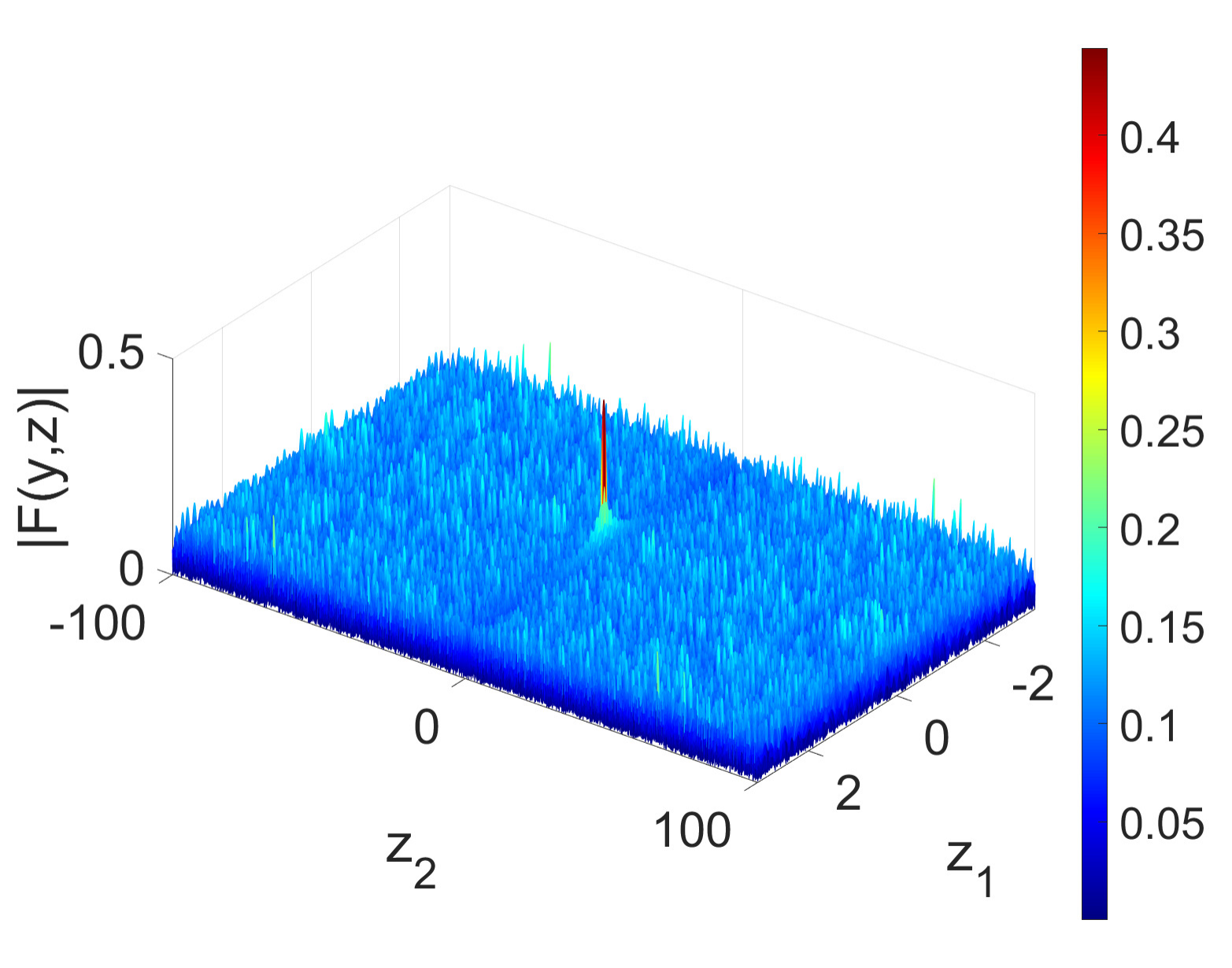}
  \end{minipage}}
\\
\subfigure[$|\partial_{y_1}F_\alpha(y,z)|$, $k=3$]{
  \begin{minipage}[b]{0.32\textwidth}
    \centering
\includegraphics[width=\textwidth]{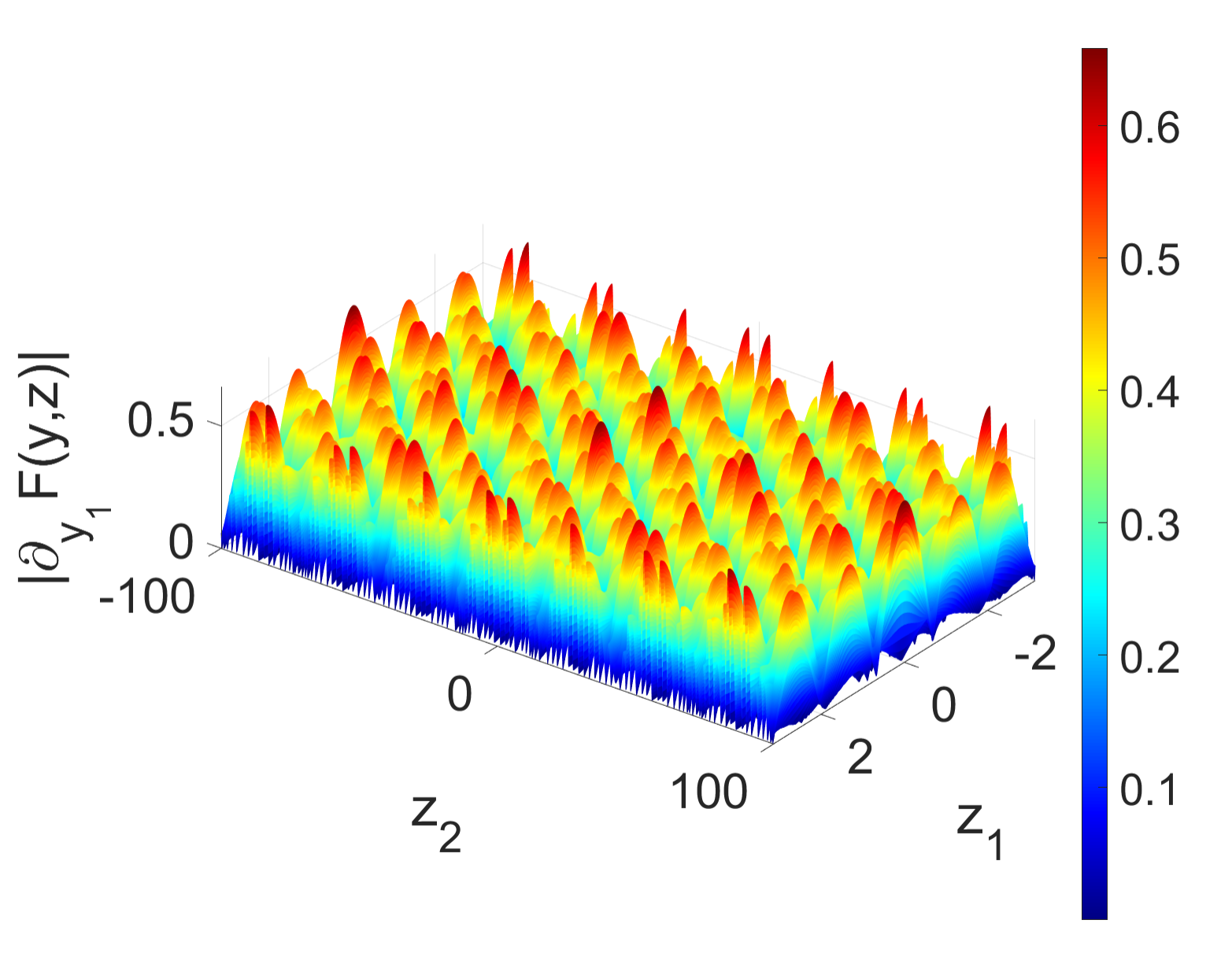}
  \end{minipage}}
  \hfill
  \subfigure[$|\partial_{y_1}F_\alpha(y,z)|$, $k=6$]{
  \begin{minipage}[b]{0.32\textwidth}
    \centering
\includegraphics[width=\textwidth]{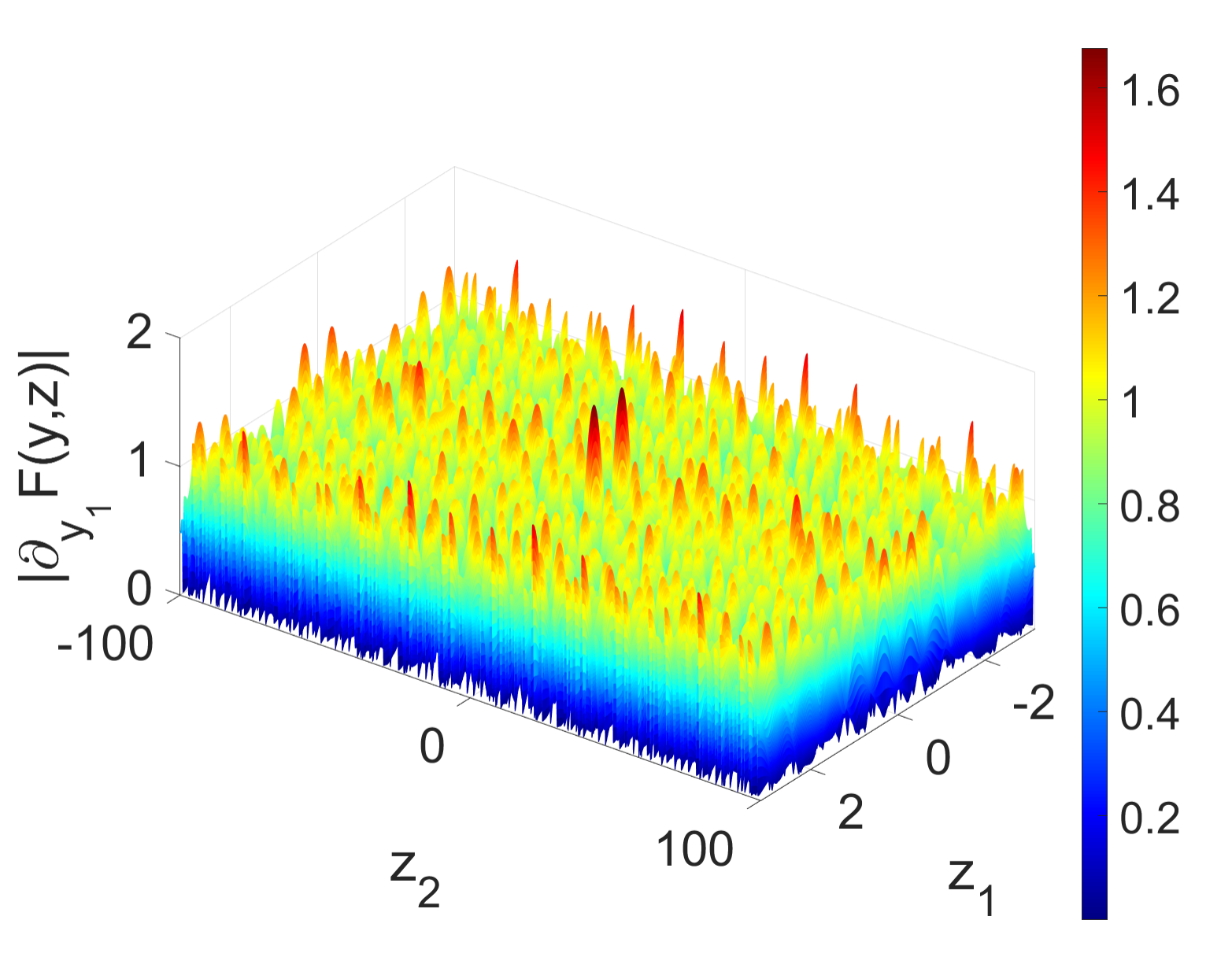}
  \end{minipage}}
  \hfill
  \subfigure[$|\partial_{y_1}F_\alpha(y,z)|$, $k=24$]{
  \begin{minipage}[b]{0.32\textwidth}
    \centering
\includegraphics[width=\textwidth]{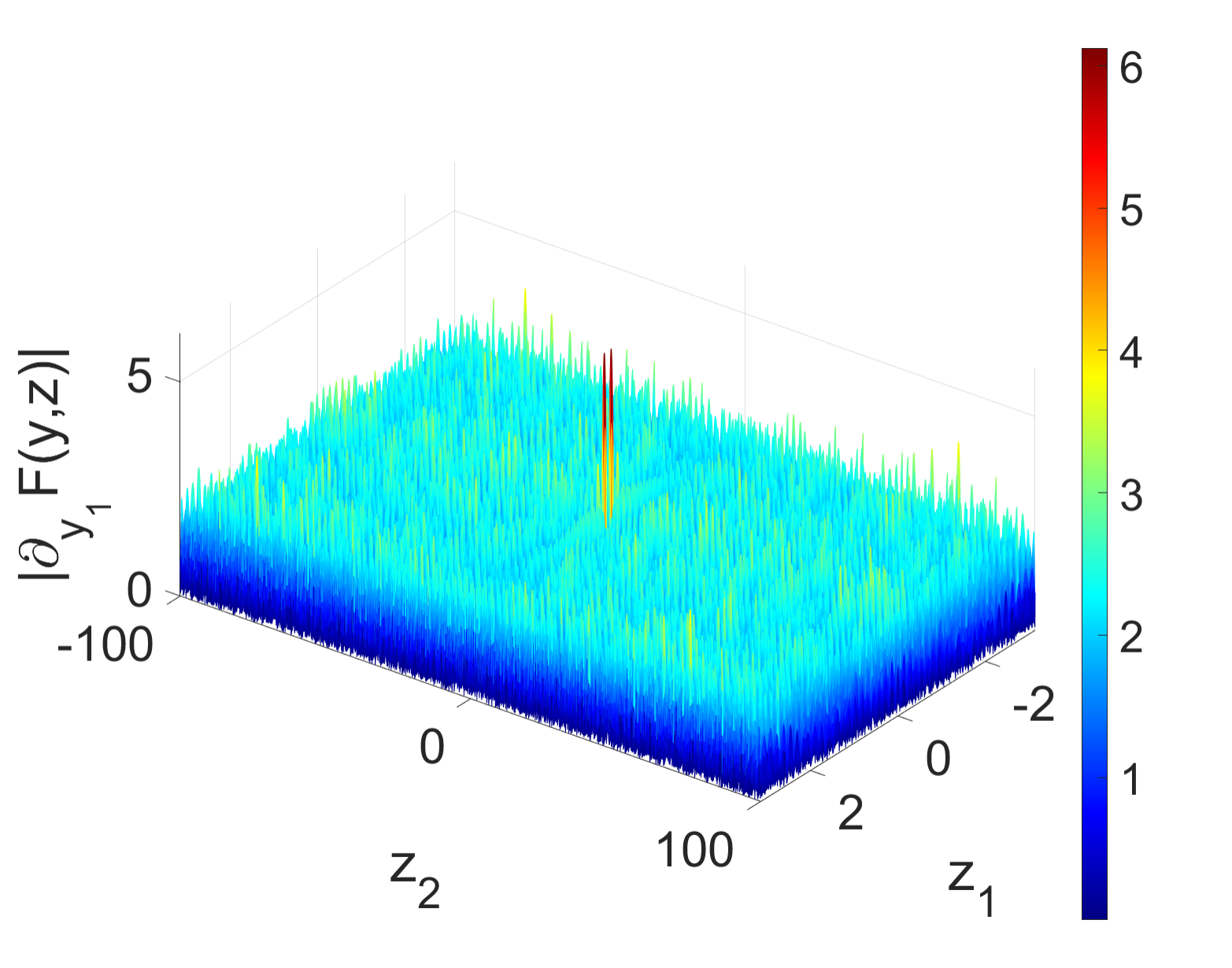}
  \end{minipage}}
  \\
  \subfigure[$|\partial_{y_2}F_\alpha(y,z)|$, $k=3$]{
  \begin{minipage}[b]{0.32\textwidth}
    \centering
\includegraphics[width=\textwidth]{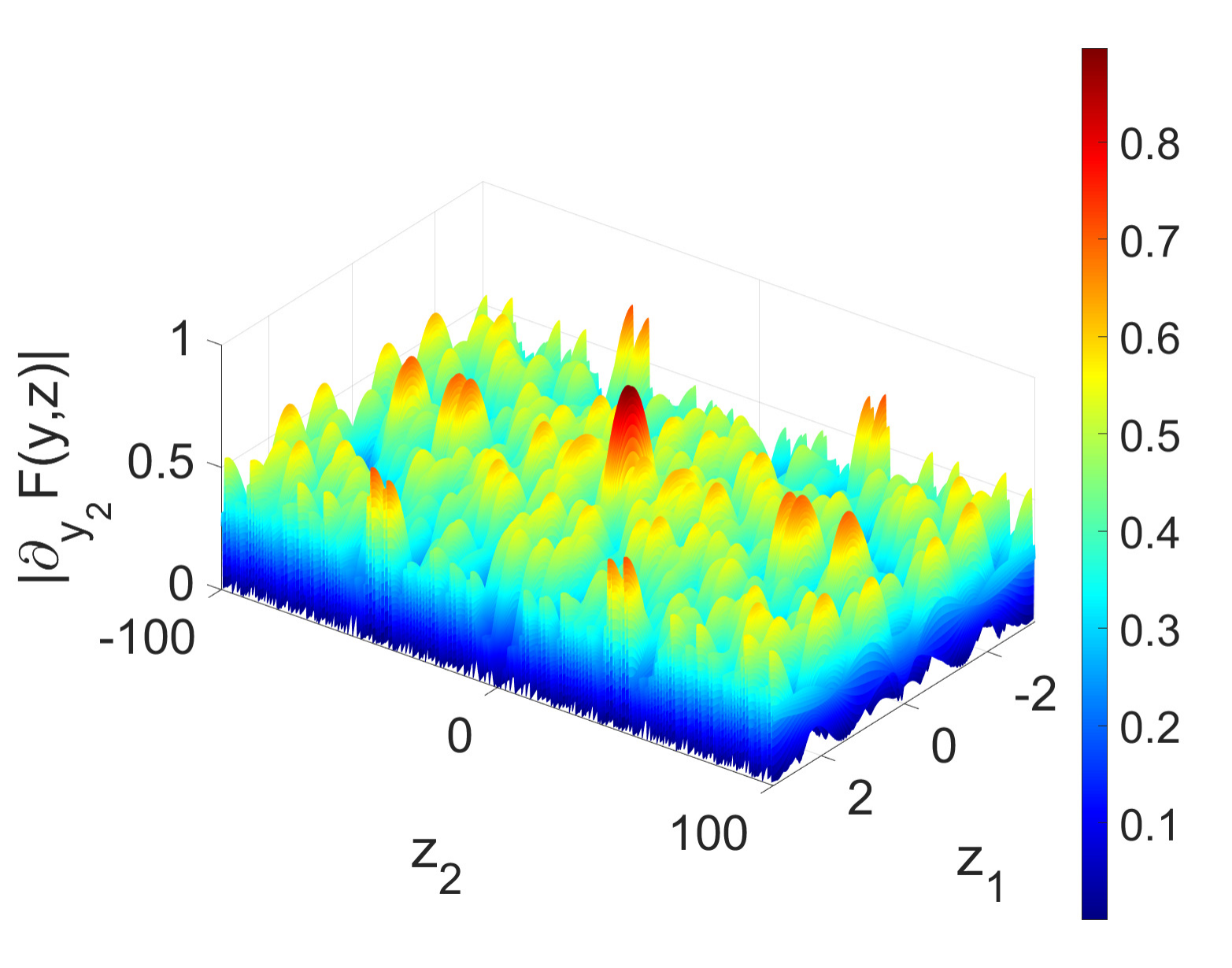}
  \end{minipage}}
  \hfill
  \subfigure[$|\partial_{y_2}F_\alpha(y,z)|$, $k=6$]{
  \begin{minipage}[b]{0.32\textwidth}
    \centering
\includegraphics[width=\textwidth]{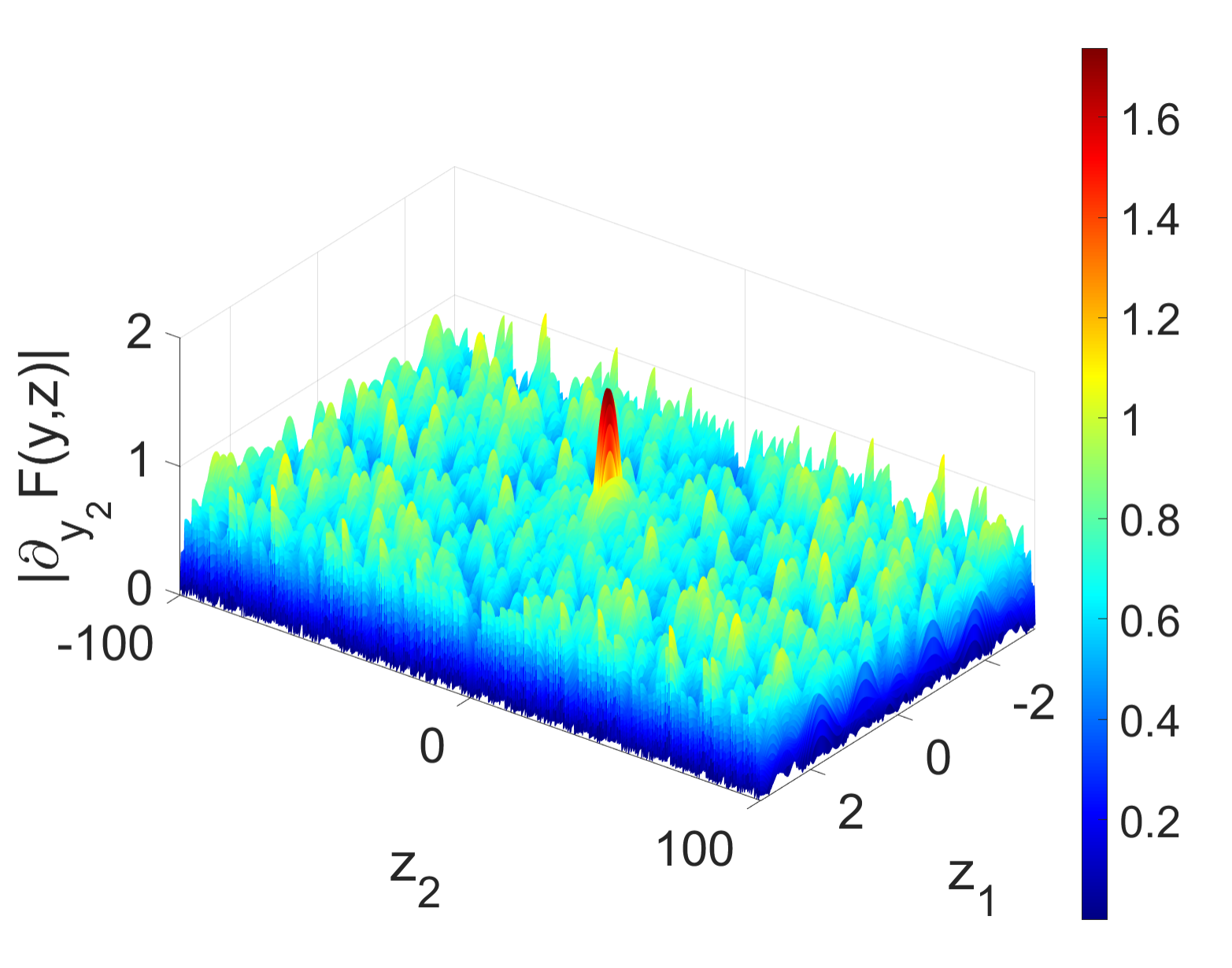}
  \end{minipage}}
  \hfill
  \subfigure[$|\partial_{y_2}F_\alpha(y,z)|$, $k=24$]{
  \begin{minipage}[b]{0.32\textwidth}
    \centering
\includegraphics[width=\textwidth]{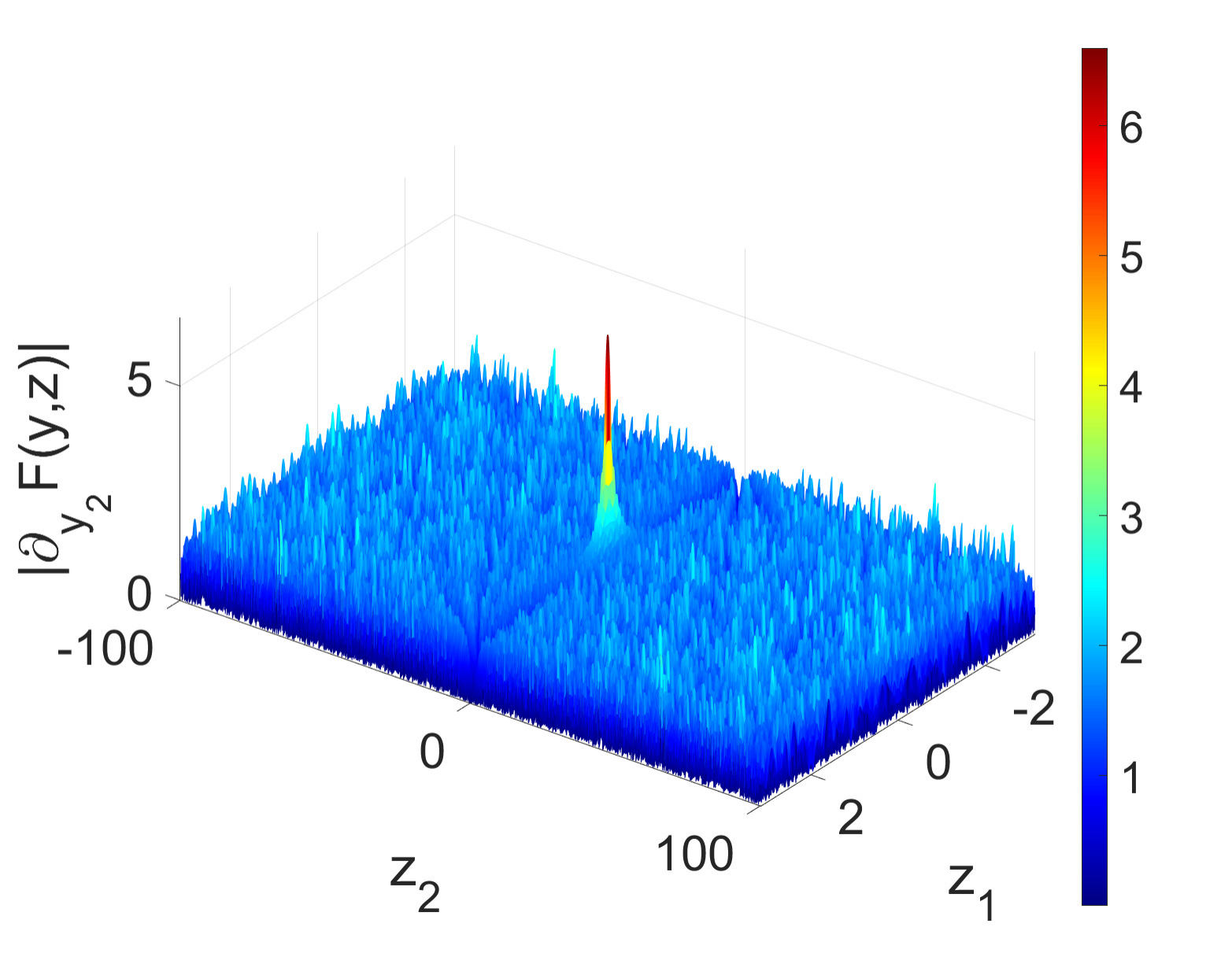}
  \end{minipage}}
\caption{Numerical illustration of the local high-frequency profiles in Theorem~\ref{thm:3.8}. From top to bottom we plot $|F_\alpha(y,z)|$, $|\partial_{y_1}F_\alpha(y,z)|$ and $|\partial_{y_2}F_\alpha(y,z)|$, respectively, for $y=(0,0)$ and 
$z\in [-\pi,\pi]\times[-100,100]$.
}\label{p2-fig6}
\end{figure}
\end{remark}

Now we can apply Theorem \ref{thm:3.8} to obtain the high-frequency properties of $g_\star(\cdot,z)$ ($\star=D,I,T$) when $z$ is restricted to a bounded sampling region in $\R^2_{\rm per}$.

\begin{theorem}\label{thm:boundary-data-high-frequency}
Let $K\subset\mathbb R^2_{\rm per}$ be a bounded sampling region
with $K\cap\Gamma\ne\varnothing$.
Assume that $k>1$ and $\alpha\in (-k,k)$ satisfy the quantitative
non-Wood condition \eqref{eq:3.16} for some $\mu\in[0,1)$ and $c_0>0$. 
Then there exist constants $C_0,C_1>0$, depending only on
$K,\Gamma,c_0$ and $K,\Gamma,c_0,\rho$, respectively, such that
\begin{equation}\label{eq:bd-on-surface}
\begin{cases}
\displaystyle
\|g_D(\cdot,z)\|_{L^\infty(\Gamma_{\rm per})}\ge \frac12-C_0k^{-(1-\mu)/4},
& z\in K\cap\Gamma,\\[2mm]
\displaystyle
\|g_D(\cdot,z)\|_{L^\infty(\Gamma_{\rm per})}\le C_0\bigl[k^{-1/2}\operatorname{dist}(z,\Gamma)^{-1/2}+k^{-(1-\mu)/4}\bigr],
& z\in K\backslash\Gamma,
\end{cases}
\end{equation}
and
\begin{equation}\label{eq:bd-impedance-transmission-away}
\begin{cases}
\displaystyle
\|g_I(\cdot,z)\|_{L^\infty(\Gamma_{\rm per})}\ge k\left(\frac{|\rho|}{2}-C_1k^{-(1-\mu)/4}\right),
& z\in K\cap\Gamma,\\[2mm]
\displaystyle
\|g_I(\cdot,z)\|_{L^\infty(\Gamma_{\rm per})}\le C_1 k\bigl[k^{-1/2}\operatorname{dist}(z,\Gamma)^{-1/2}+k^{-(1-\mu)/4}\bigr],
& z\in K\backslash\Gamma.
\end{cases}
\end{equation}
Moreover, $g_{T,1}(\cdot,z)$ satisfies the estimates in \eqref{eq:bd-on-surface} and $g_{T,2}(\cdot,z)$ satisfies the second estimate in \eqref{eq:bd-impedance-transmission-away}.
\end{theorem}

\begin{proof}
Set $\varepsilon_k:=k^{-(1-\mu)/4}$.
For $z\in K\cap\Gamma$, it follows from Theorem \ref{thm:3.8} and the facts $J_0(0)=1$ and $J_1(0)=0$ (see, e.g., \cite{CK2019}) that 
\begin{align}\label{33.30}
&\|g_D(\cdot,z)\|_{L^\infty(\Gamma_{\rm per})}
\ge |F_\alpha(z,z)|
\ge \frac12-C\varepsilon_k,\\
&\label{33.31}
\|g_I(\cdot,z)\|_{L^\infty(\Gamma_{\rm per})}
\ge |g_I(z,z)|
\ge k\left[\frac{|\rho|}{2}-C(1+|\rho|)\varepsilon_k\right].
\end{align}

Next, we consider the estimates for arbitrarily fixed $z\in K\backslash\Gamma$.
For any $y\in\Gamma$, we can choose $n\in\mathbb Z$ such that
\(
\widetilde{y}=(\widetilde{y}_1,\widetilde{y}_2):=y+(2\pi n,0)\) satisfying \(|\widetilde y_1-z_1|\le\pi
\);
it is clear that $\widetilde{y}\in\Gamma$ and thus
\(
\widetilde r:=|\widetilde y-z|
\ge \operatorname{dist}(z,\Gamma)
\).
Choose $H>0$ depending on $K$ and $\Gamma$, such that
\(
|y_2-z_2|\le H\) for any \(y\in\Gamma\) and \(z\in K\).
Then applying 
Theorem~\ref{thm:3.8} with such an $H$, the quasi-periodicity of $F_{\alpha}$, Lemma~\ref{lem:3.6} and Remark~\ref{A2},
we obtain that for any $y\in\Gamma$,
\begin{align}
|F_\alpha(y,z)|
&=|F_\alpha(\widetilde y,z)|
\le  C(k\widetilde r)^{-1/2}+\widetilde{C}\varepsilon_k \le C\bigl(k\operatorname{dist}(z,\Gamma)\bigr)^{-1/2}+\widetilde{C}\varepsilon_k,\label{3.34}\\
k^{-1}|\partial_{y_l} F_\alpha(y,z)|
&=k^{-1}|\partial_{y_l}F_\alpha(\widetilde y,z)|
\le  C(k\widetilde r)^{-1/2}+\widetilde{C}\varepsilon_k \nonumber\\
&\le C\bigl(k\operatorname{dist}(z,\Gamma)\bigr)^{-1/2}+\widetilde{C}\varepsilon_k,\quad l=1,2,\label{3.35}
\end{align}
for some constants $C,\widetilde{C}>0$.
These estimates imply that the second estimate in \eqref{eq:bd-on-surface} and the second estimate in \eqref{eq:bd-impedance-transmission-away} hold true. The proof is thus complete.
\end{proof}

\begin{remark}\label{re3.14}
Assume that $k$ and $\alpha$ satisfy the condition \eqref{eq:3.16} and let $K\subset\R^2_{\rm per}$ be a bounded sampling region containing \(\G_{\rm per}\).
For the case when $\Gamma$ is a sound-soft boundary or an impedance boundary, by 
Theorems \ref{p2-thm1} and \ref{p2-thm2}, the high-frequency properties of the boundary data $g_D$ and $g_I$ (see Theorem \ref{thm:boundary-data-high-frequency}) as well as
the well-posedness of the problems (DBVP) and (IBVP), it is expected that for sampling points $z$ 
restricted to the bounded sampling region $K$, if $k$ is chosen sufficiently large, then the imaging function $I_\alpha(z)$ takes large values when $z$ is near $\Gamma_{\rm per}$ and takes small values as $z$ moves away from $\Gamma_{\rm per}$. In particular, if we use measured scattered-field data with sufficiently large $k$, it is expected that artifacts in the image of $I_\alpha$ over $K$ will become much less prominent, thereby enabling us to recover the true periodic surface $\Gamma_{\rm per}$ (rather than artifacts) via the imaging function $I_\alpha$.
For the case when $\Gamma$ is a penetrable boundary, 
it can be seen from Theorem \ref{thm:boundary-data-high-frequency} that the high-frequency properties of $g_T=(g_{T,1},g_{T,2})$ are similar to those of $g_D$ and $g_I$ except that no lower bound estimate is available for $g_{T,2}(\cdot,z)$ on $z\in K\cap\Gamma$
and thus it is also expected that $I_\alpha$ has similar properties to those mentioned above for the sound-soft boundary and impedance boundary cases.
These properties of $I_\alpha$ are indeed confirmed in the numerical examples in Section \ref{p2-sec4}.
\end{remark}

\section{Numerical implementation and experiments for the direct imaging method}\label{p2-sec4}

In this section, we describe the numerical implementation of our direct imaging method (Algorithm \ref{p2-algo}) and present several numerical examples to evaluate its performance.

To compute the imaging function $I_\al(z)$ defined in \eqref{p2-eq3} numerically for 
each sampling point $z$, the integral on $\Gamma_{{\rm per},H}$ is discretized uniformly into 
$N-1$ sub-intervals so the step size is $h:=2\pi/(N-1)$. Define $y_{i}:=((i-1)h-\pi,H)$, 
$i=1,\ldots,N$. Then we use the trapezoidal rule with the integration points $y_{i},i=1,\ldots,N$, to approximate \eqref{p2-eq3} as follows:
\begin{align}
I_{app}(z)=\frac{h}{2}\left( |U_\alpha(y_{1},z)|^{2}
+\sum_{i=2}^{N-1}2|U_\alpha(y_{i},z)|^{2}+|U_\alpha(y_{N},z)|^{2}\right).\label{p2-eq19}
\end{align}

The direct imaging method based on the imaging function $I_\alpha$ is now described in Algorithm~\ref{p2-algo}.

\begin{algorithm}
\caption{Direct imaging method for periodic surfaces.}
\label{p2-algo}
{\bf Initialization:} Choose a sampling region $K\subset\R^2_{{\rm per}}$ containing the periodic surface $\G_{{\rm per}}$, the number $N$ of measurement points on $\G_{{\rm per},H}$, a mesh $\mathcal{T}_{\rm{m}}$ 
of $K$ within the imaging region $K$ and the wave numbers $k$ sufficiently large.

{\bf Step 1.} Collect the scattered-field data $u^{s}(y_{i}, m), m\in B_{\alpha},\;i=1,\ldots,N$.

{\bf Step 2.} For each sampling point $z\in\mathcal{T}_{\rm{m}}$ and $y_{i}\in\G_{{\rm per},H},\;i=1,\ldots,N$, 
compute $U_\alpha(y_i,z)$ using the formula \eqref{p2-eq2}.

{\bf Step 3.} For each sampling point $z\in \mathcal{T}_{\rm{m}}$, approximate the imaging function $I(z)$ 
by $I_{app}(z)$ given in \eqref{p2-eq19} and plot the image of $I_{app}(z)$ over the mesh $\mathcal{T}_{\rm{m}}$.

{\bf Step 4.} Locate all those sampling points $z\in\mathcal{T}_{\rm{m}}$ such that $I_{app}(z)$ takes a 
large value, which represent the shape of the periodic surface $\Gamma_{{\rm per}}$.
\end{algorithm}

\begin{remark}\label{re4.1}
Note that a direct imaging method is proposed in \cite{Zhang2020AMASES} for reconstructing 
general unbounded rough surfaces. 
Since a periodic surface can be regarded as an unbounded rough surface, then we will compare
Algorithm \ref{p2-algo} with the imaging algorithm proposed in \cite{Zhang2020AMASES}. To this end, 
we now introduce the imaging method in \cite{Zhang2020AMASES}. 
For $x\in\mathbb{R}^2 $ with $x=(x_1,x_2)$, define $x':=(x_1,-x_2)$. 
Let $\mathbb{S}^{1}_{-}:=\{d=(d_1,d_2):|d|=1, d_2<0\}$ denote the lower-half of the unit circle $\mathbb{S}^{1}$. 
Let $d:=(\cos(\theta),\sin(\theta))\in\mathbb{S}^{1}_-$ represent the incident direction of plane wave $e^{ikx\cdot d}$ with incident angle $\theta$ and let $u^s(\cdot,d)$
denote the scattered wave in $D^{+}$ generated by the incident plane wave with incident direction $d$.
Define $\Gamma_{H,A}:=\{(x_1,H)\in\mathbb{R}^2: |x_1|\leq A\}$ as a straight line segment above the 
surface $\Gamma$. The imaging function in \cite{Zhang2020AMASES} is given by 
\begin{align}
I_{rough}(z):=\left(\int_{\G_{H,A}}\left|\int_{\mathbb{S}_-^1}\left(u^s(x,d)e^{-ikz\cdot d}
-e^{ik(x'-z')\cdot d}\right)ds(d)\right|^2 dx\right)^2.\label{p2-eq25}
\end{align}
In the numerical experiments, we measure the scattered wave $u^s(x_i,d_j)$, $i=1,2,\ldots,N_1$, 
$j = 1, 2, \ldots, N_2 $, where $x_i$ and $d_j$ are uniformly distributed on $\Gamma_{H,A}$ and 
$ \mathbb{S}_-^1 $, respectively. Then the imaging function \eqref{p2-eq25} can be approximated by
\begin{align}
I^{app}_{rough}(z) = \left( \frac{|\Gamma_{H,A}|}{N_1} \left( \frac{\pi}{N_2} \right)^2 \sum_{i=1}^{N_1}\left|\sum_{j=1}^{N_2}\left(u^s(x_i,d_j)e^{-ikz\cdot d_j} 
- e^{ik (x_i' - z') \cdot d_j} \right) \right|^2 \right)^2.
\label{p2-eq26}
\end{align}
\end{remark}

For $m \in B_{\alpha}$ and $y_{i}$ given in Algorithm \ref{p2-algo}, the noisy data is defined as
\begin{align*}
u^s_{noise}(y_i,m)=u^s(y_i,m)+\rho_{noise}(\xi_1+i\xi_2)\max_{i=1,\ldots,N}\left|u^{s}(y_i,m)\right|,
\end{align*}
where $\xi_1$ and $\xi_2$ follow the standard normal distribution $N(0,1)$ and $\rho_{noise}\in(0,1)$ is a manually adjustable noise ratio. 

We use $\G^{q}$, $q=a,b,c,d,e,f,g,h,i,j,k$, to denote the exact periodic surfaces of 
period $2\pi$ in the $x_1$ direction to be recovered with our imaging algorithm,
where $\Gamma^{i}$ and $\Gamma^{j}$ are defined as
\begin{align*}
&\Gamma^{i}: \quad f(t) = 0.5 + 0.1\sin(4t)\exp[{-1.2(\cos(t)-1)^2}],\\
&\Gamma^{j}: \quad f(t) = 0.5 + 0.3 \exp[{-10(\cos(t)-1)^2}],
\end{align*}
and the other periodic surfaces are given by the Fourier polynomials
\begin{align*}
f(t) = a_0 + \sum_{n=1}^{10}[a_{n}\cos(nt) + b_{n}\sin(nt)].
\end{align*}
We will use solid black lines to represent these exact periodic surfaces in the corresponding
examples.

In all experiments in this section, $N=256$ 
is taken as the number of measurement points in Algorithm \ref{p2-algo}.  
To generate the synthetic data, the forward scattering problems are solved by using the Nystr\"{o}m method developed in \cite{Meier2000,LSZ2016} for unbounded rough surface scattering problems.

\textbf{Example 1.}
We compare the performance of our Algorithm \ref{p2-algo} and Algorithm 1 in \cite{Zhang2020AMASES}, which employs the imaging function \eqref{p2-eq25}. We set the number $N_1=256$ 
of the measurement points in \eqref{p2-eq26} and take the measurement surface height $H=1$. 

\begin{figure}[!htbp]
  \subfigure[Our Method, $40$ incident plane waves ]{
  \begin{minipage}[b]{0.32\textwidth}
    \centering
\includegraphics[width=\textwidth]{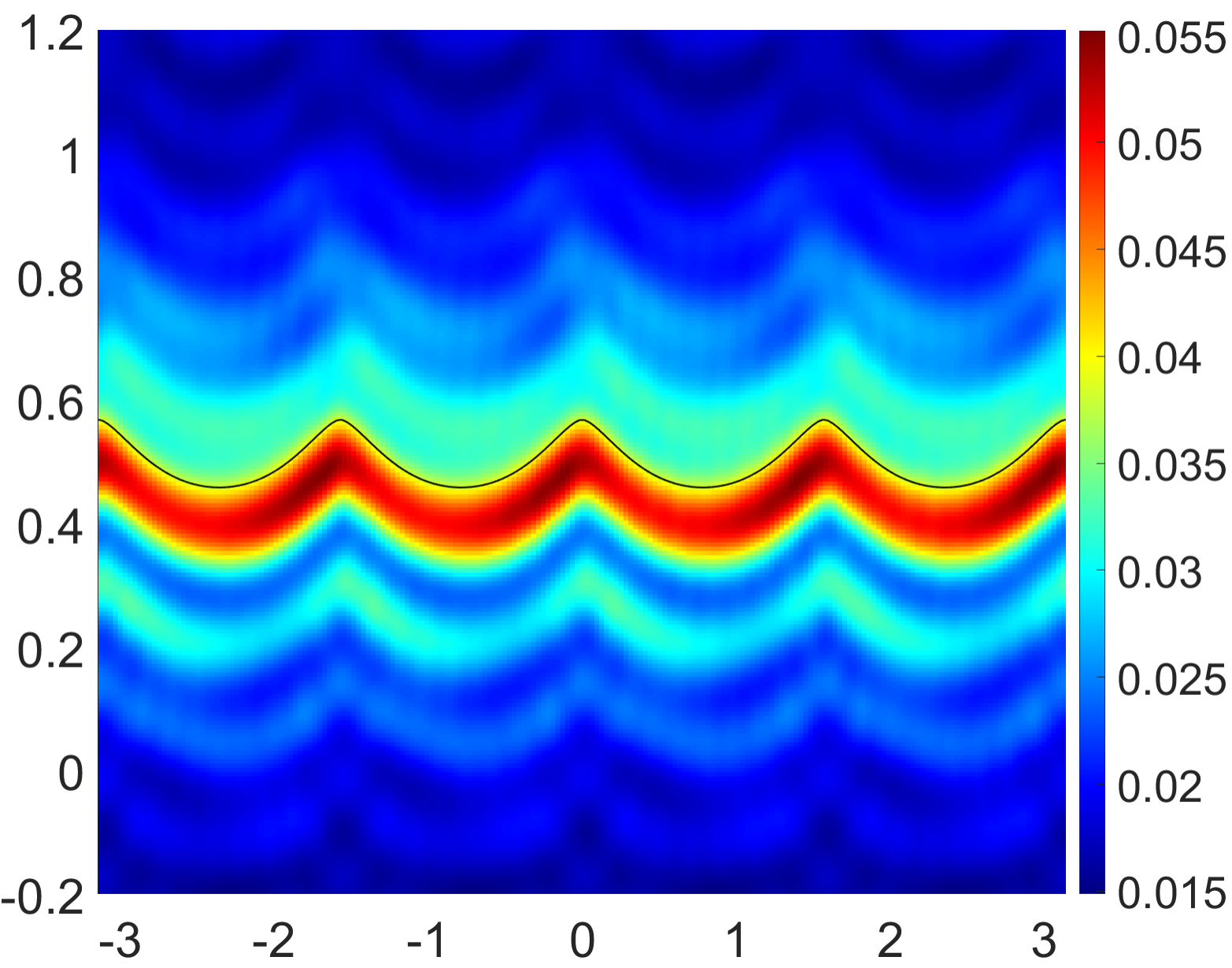}
  \end{minipage}}
\hfill
\subfigure[$N_2=40$,  $A=\pi$ ]{
  \begin{minipage}[b]{0.32\textwidth}
    \centering
\includegraphics[width=\textwidth]{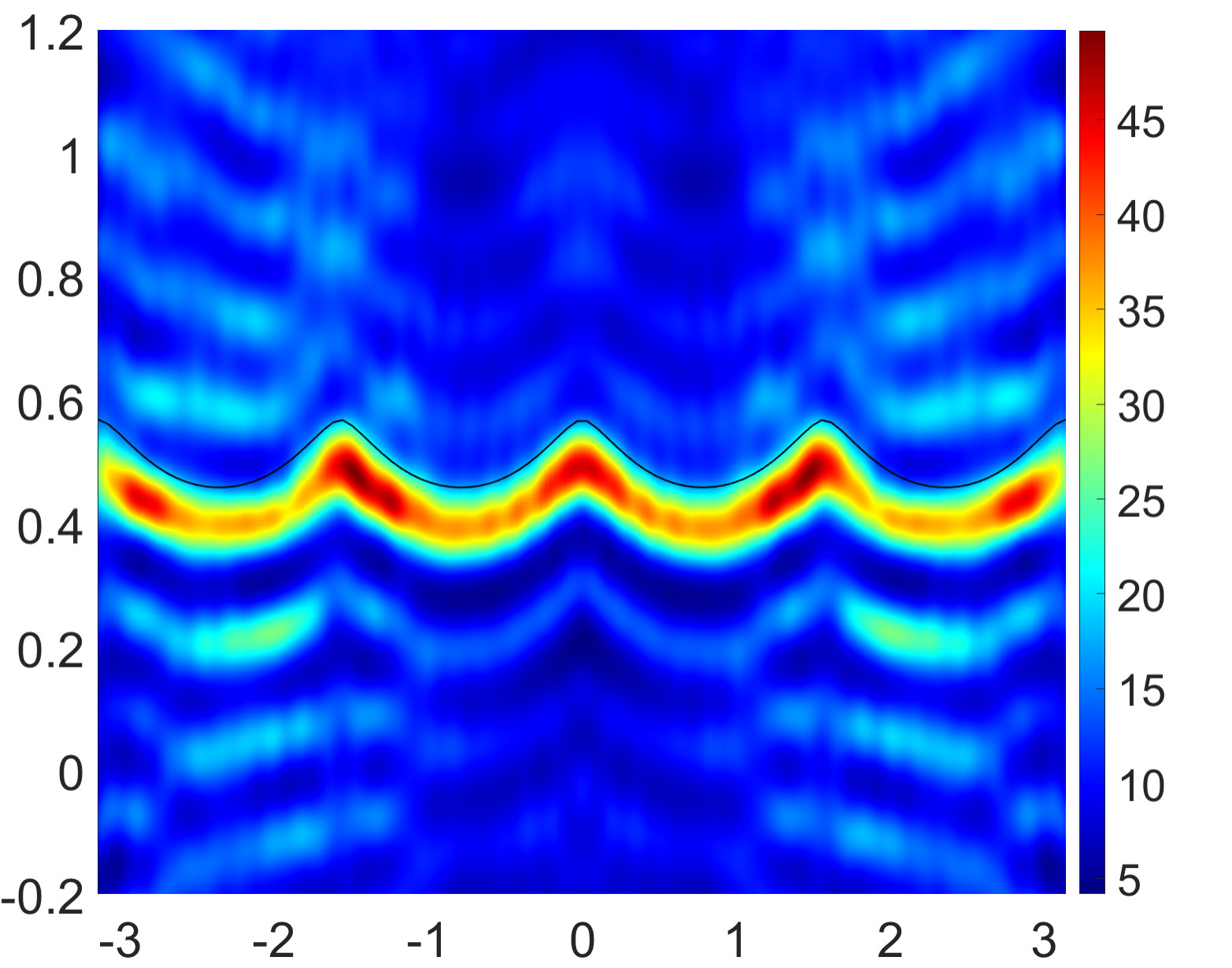}
  \end{minipage}}
  \hfill
  \subfigure[$N_2=60$,  $A=\pi$ ]{
  \begin{minipage}[b]{0.32\textwidth}
    \centering
\includegraphics[width=\textwidth]{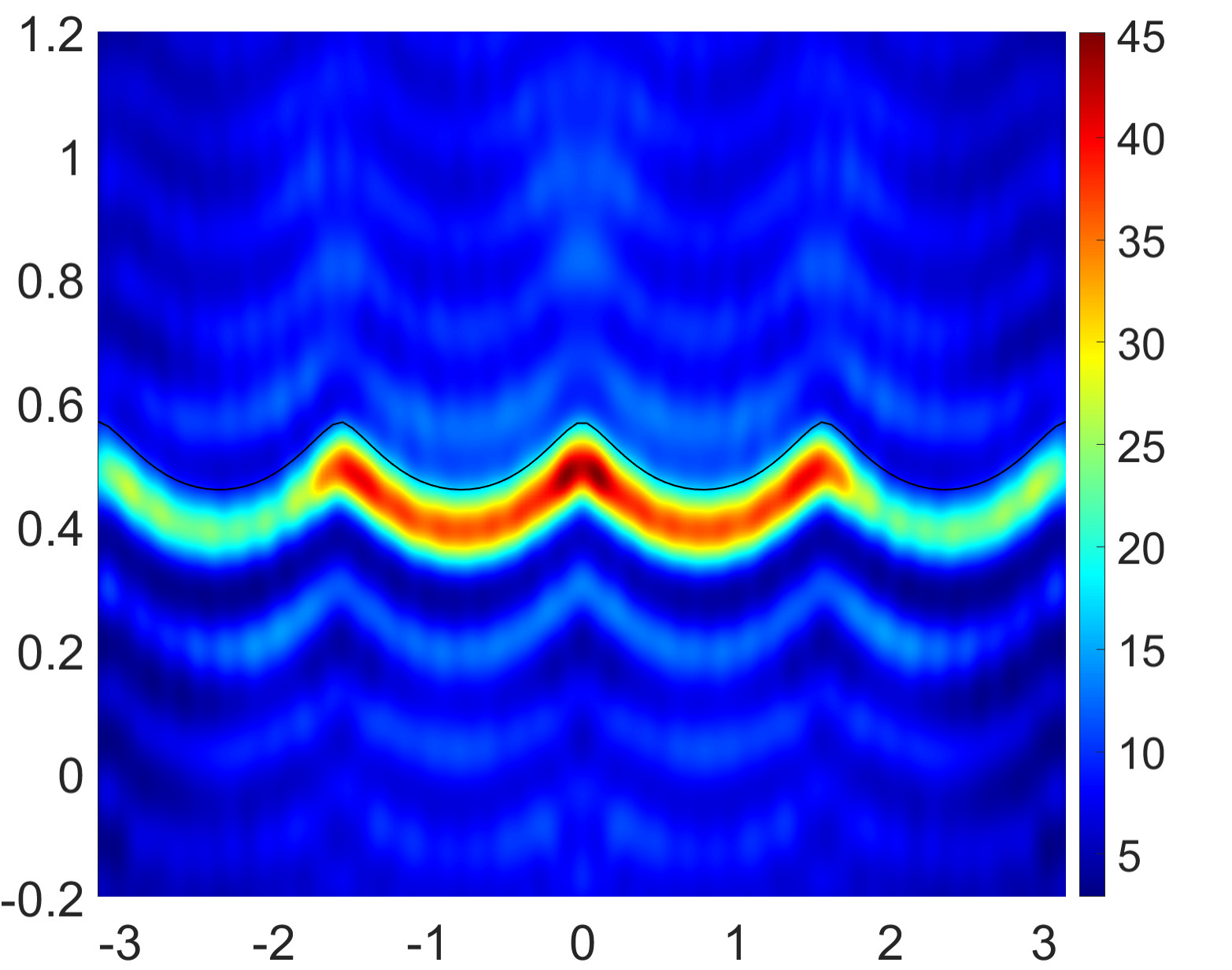}
  \end{minipage}}
\\
  \subfigure[$N_2=150$,  $A=\pi$ ]{
  \begin{minipage}[b]{0.32\textwidth}
    \centering
\includegraphics[width=\textwidth]{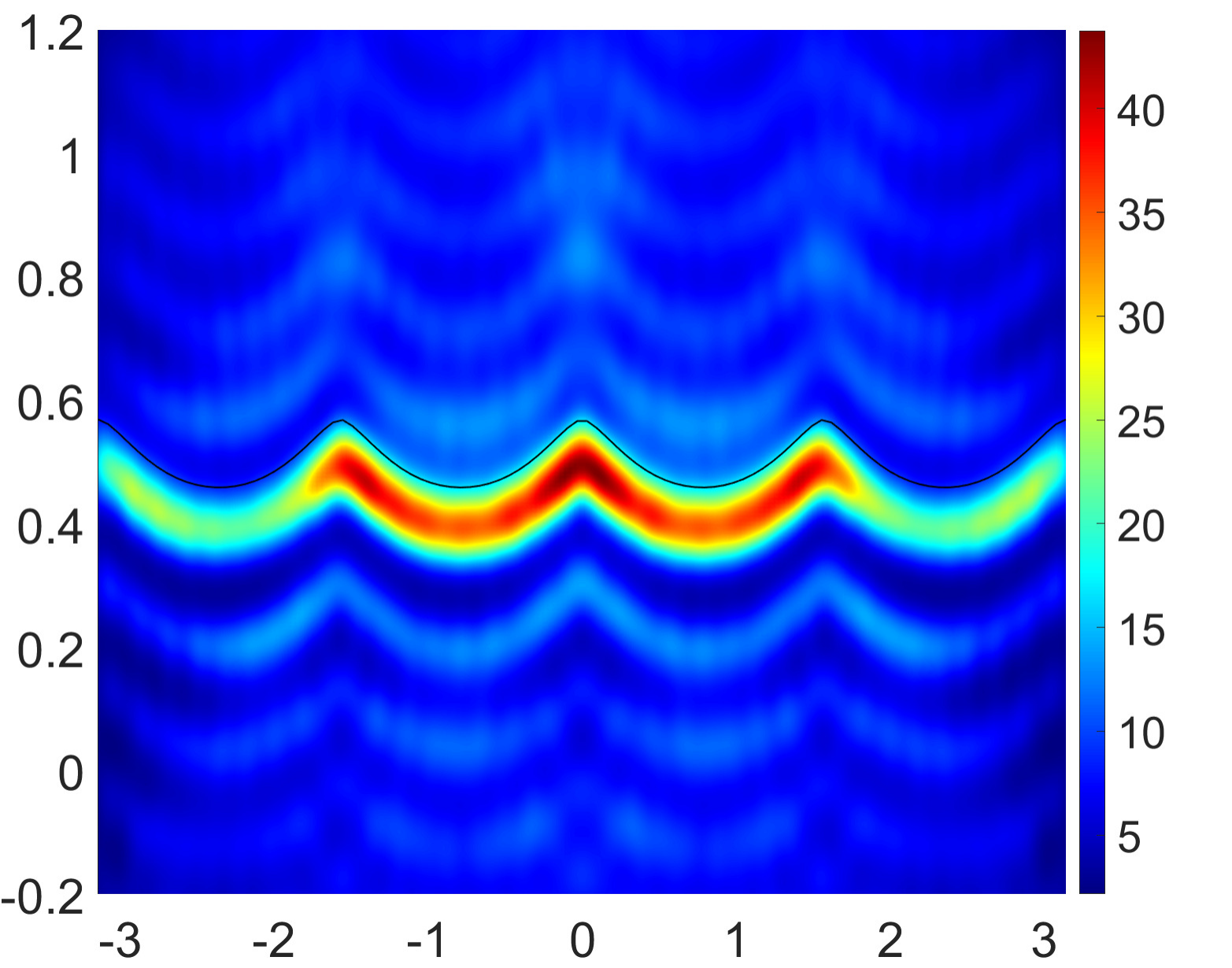}
  \end{minipage}}
\hfill
\subfigure[$N_2=150$,  $A=1.5\pi$ ]{
  \begin{minipage}[b]{0.32\textwidth}
    \centering
\includegraphics[width=\textwidth]{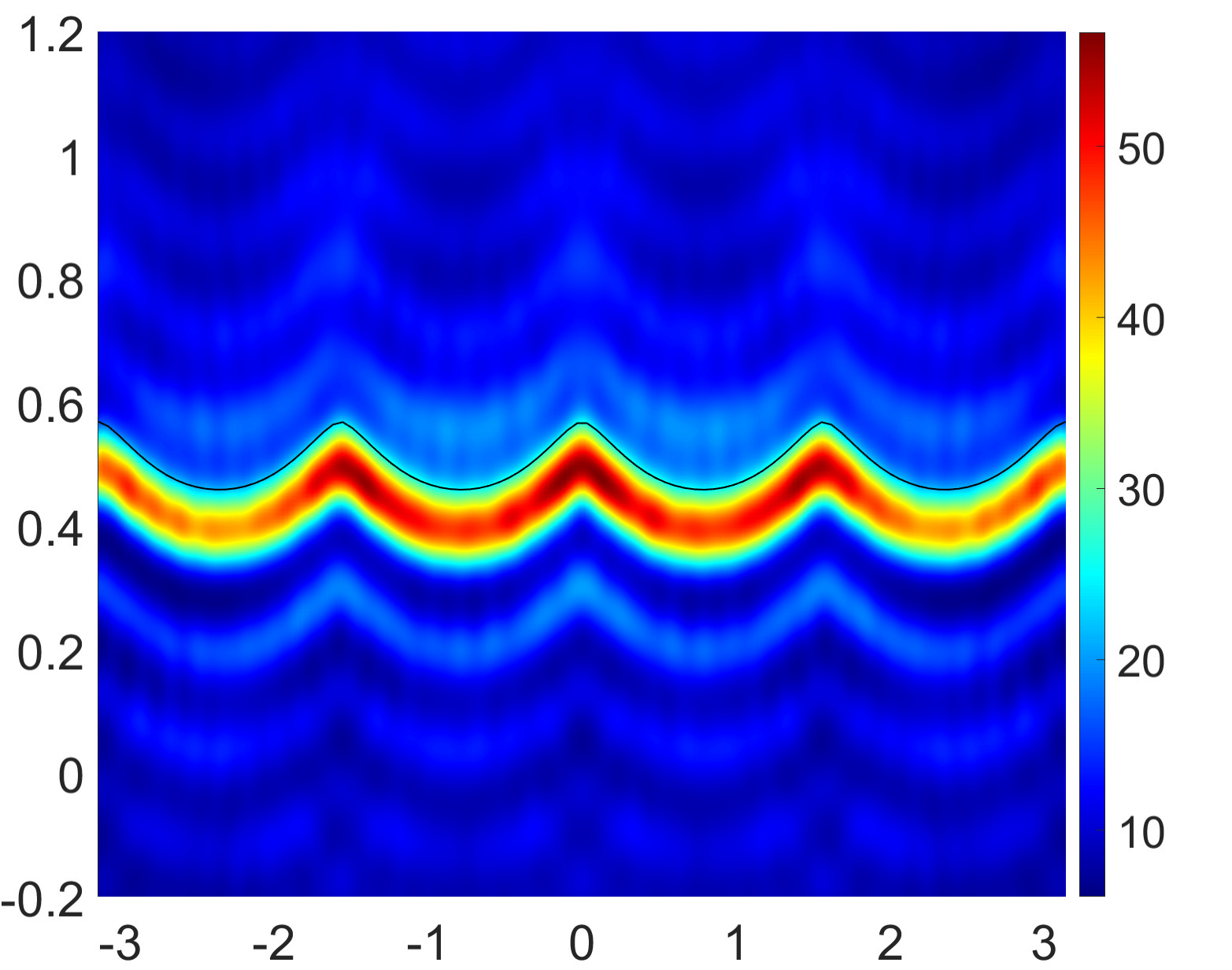}
  \end{minipage}}
  \hfill
  \subfigure[$N_2=150$,  $A=2\pi$  ]{
  \begin{minipage}[b]{0.32\textwidth}
    \centering
\includegraphics[width=\textwidth]{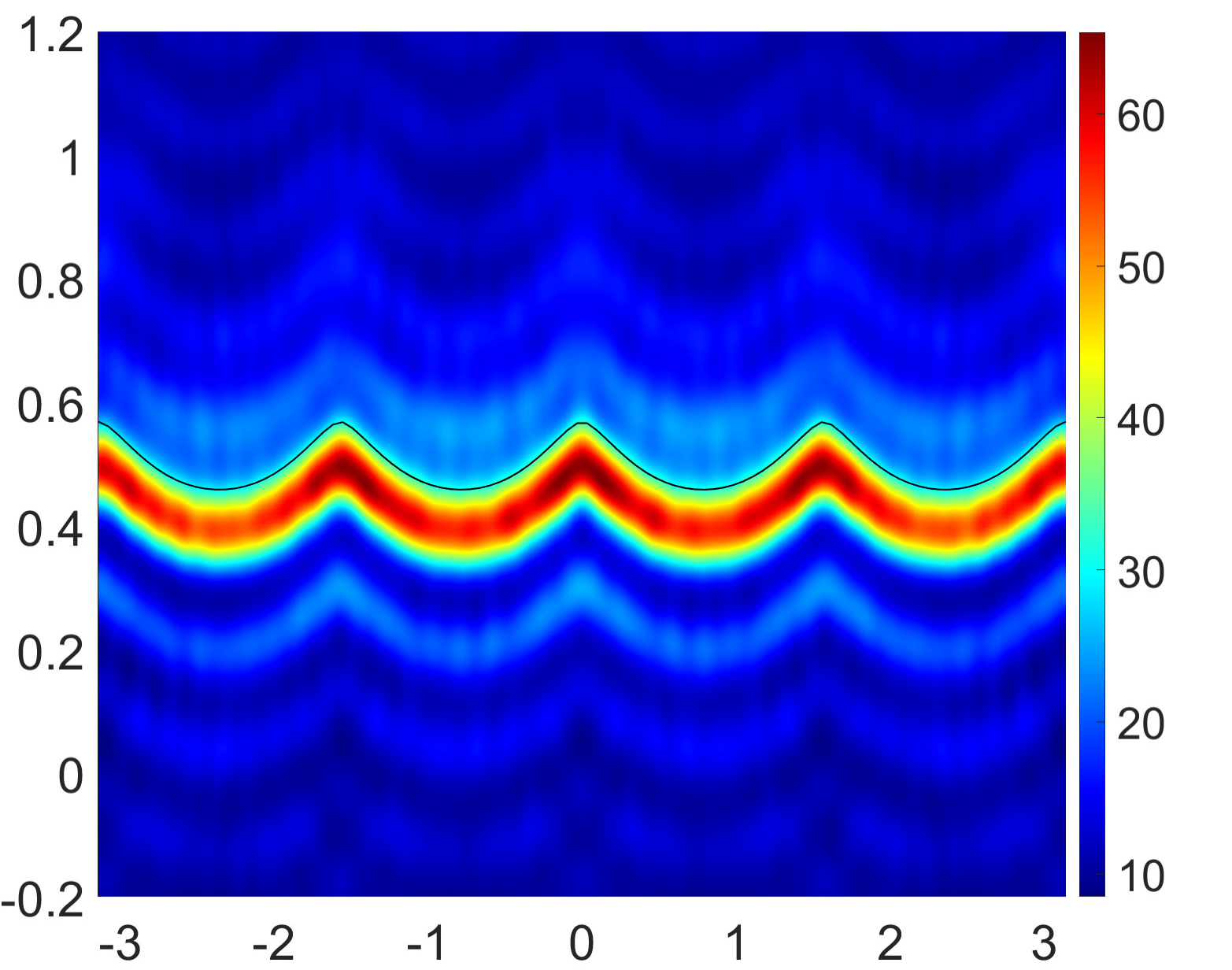}
  \end{minipage}}
\caption{Imaging results of the compared algorithms for the penetrable periodic surface $\G^{a}$ 
with $k=20$ and $k'=8$. 
Image (a) is the imaging result produced by Algorithm \ref{p2-algo} with $40$ incident plane waves 
and Images (b)--(f) are the imaging results produced by Algorithm 1 in \cite{Zhang2020AMASES} with $(N_2,A)=(40,\pi),(60,\pi),(150,\pi),(150,1.5\pi),(150,2\pi)$, respectively.
}\label{p2-fig7}
\end{figure}

We first consider the penetrable periodic surface $\Gamma^{a}$ with $k=20$ and $k'=8$. 
Figure \ref{p2-fig7} (a) presents the imaging result given by Algorithm \ref{p2-algo}. 
Figure \ref{p2-fig7} (b)--(f) present the imaging results given by Algorithm 1 in \cite{Zhang2020AMASES} 
based on the approximate imaging function \eqref{p2-eq26} with $(N_2,A)=(40,\pi),(60,\pi),(150,\pi),(150,1.5\pi),(150,2\pi)$, respectively, where $N_2$ denotes the number of incident plane waves.

\begin{figure}[!htbp]
  \subfigure[Our Method ]{
  \begin{minipage}[b]{0.32\textwidth}
    \centering
\includegraphics[width=\textwidth]{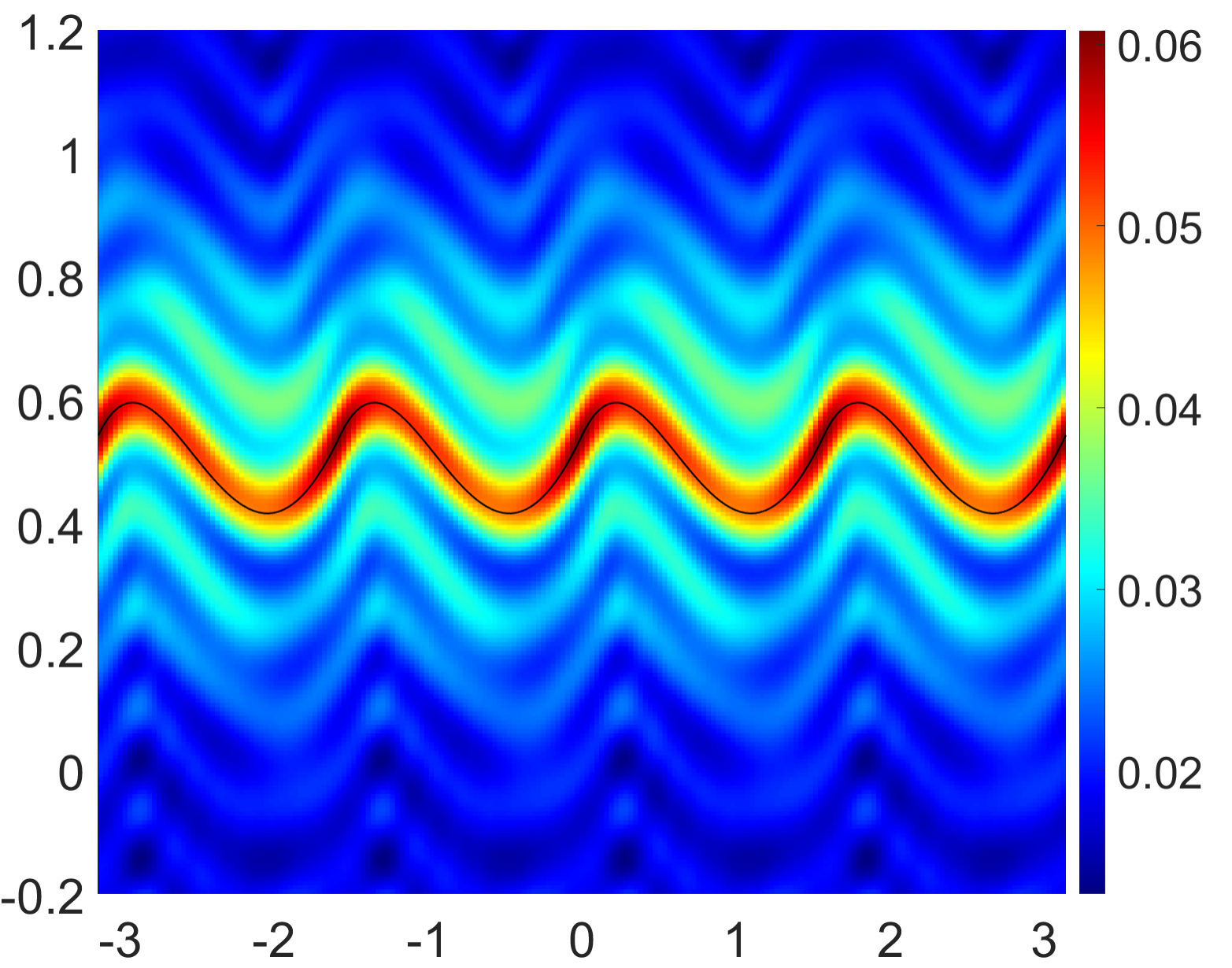}
  \end{minipage}}
\hfill
\subfigure[$N_2=40$, $A=\pi$ ]{
  \begin{minipage}[b]{0.32\textwidth}
    \centering
\includegraphics[width=\textwidth]{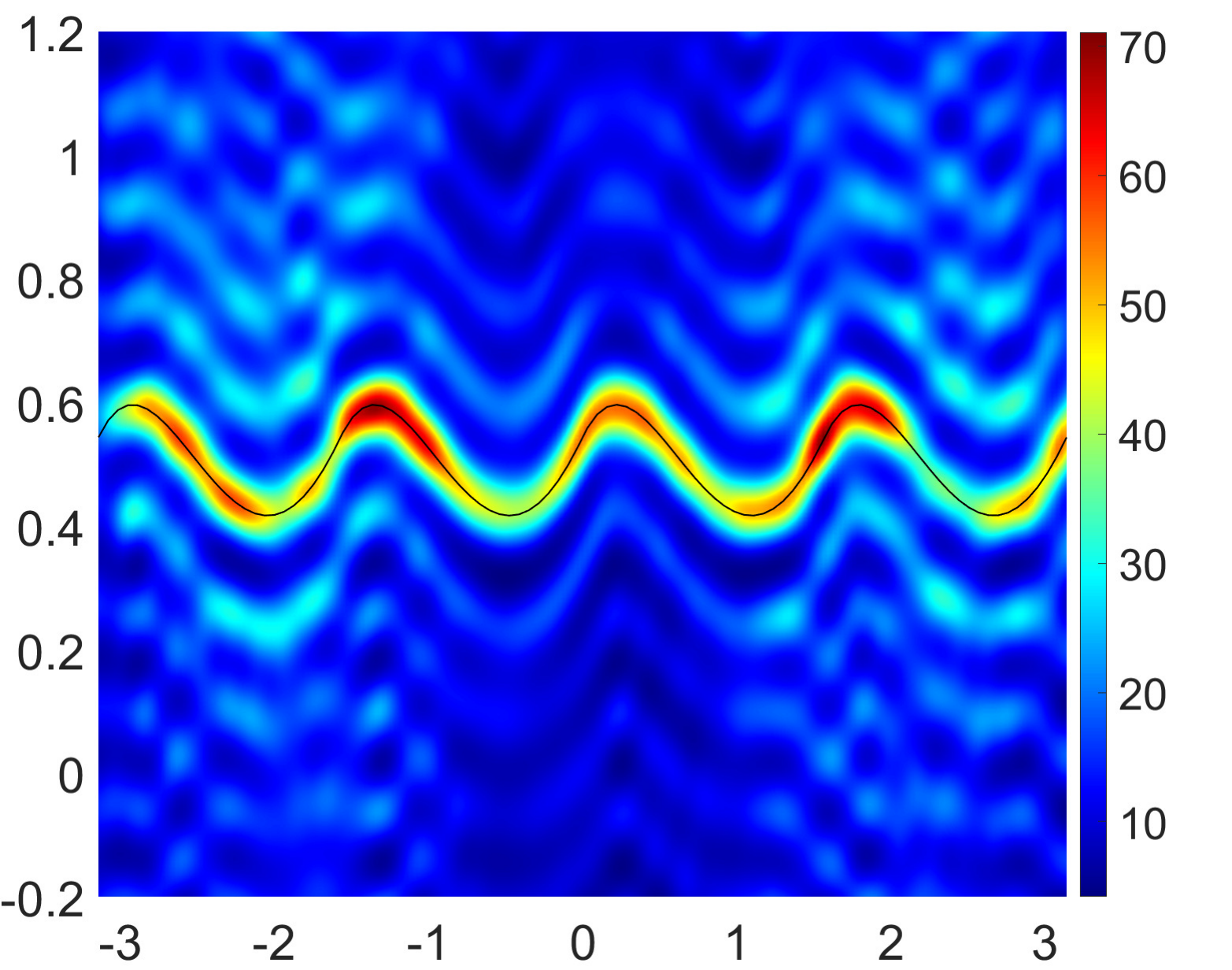}
  \end{minipage}}
  \hfill
  \subfigure[$N_2=60$, $A=\pi$ ]{
  \begin{minipage}[b]{0.32\textwidth}
    \centering
\includegraphics[width=\textwidth]{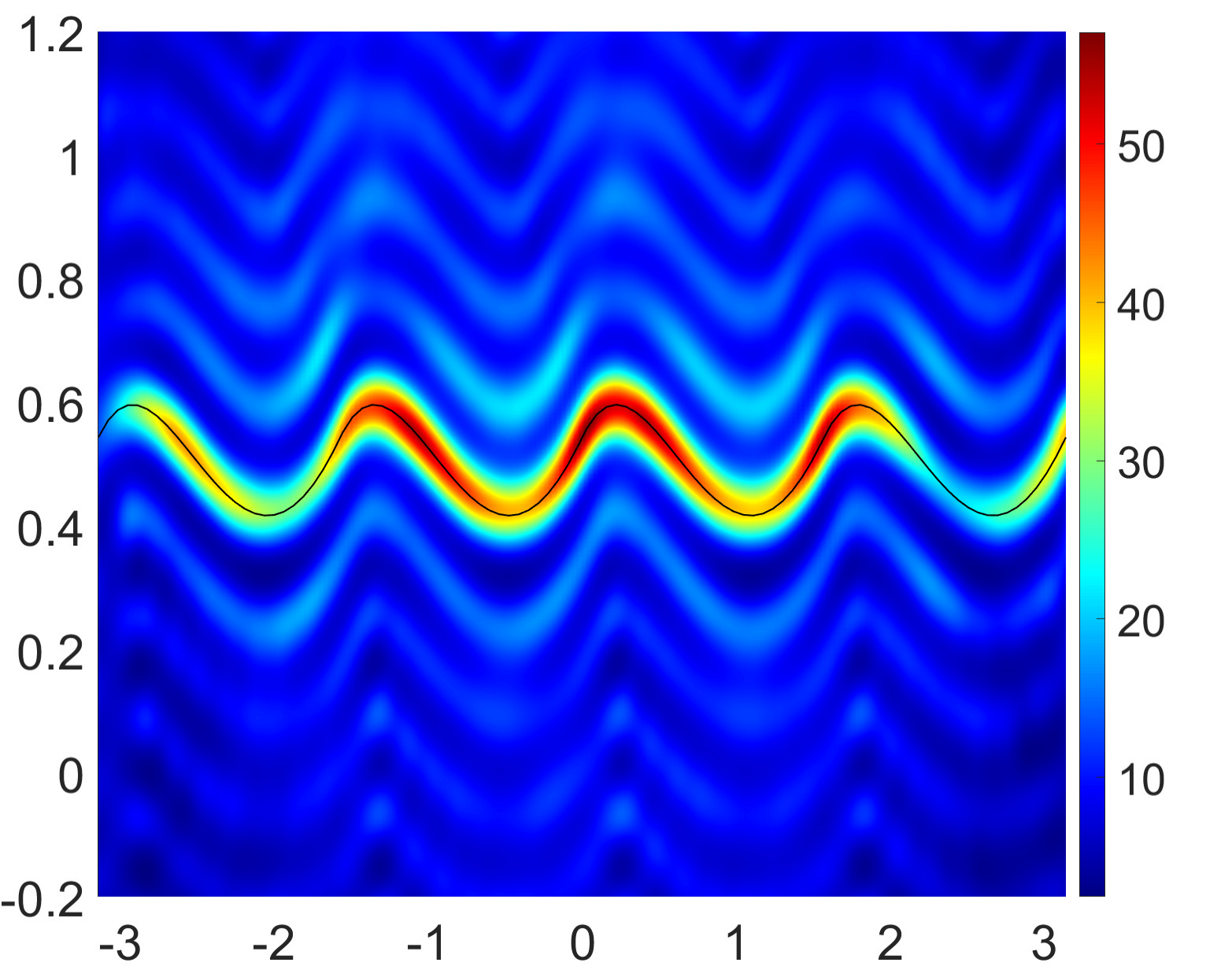}
  \end{minipage}}
\\
  \subfigure[$N_2=150$, $A=\pi$ ]{
  \begin{minipage}[b]{0.32\textwidth}
    \centering
\includegraphics[width=\textwidth]{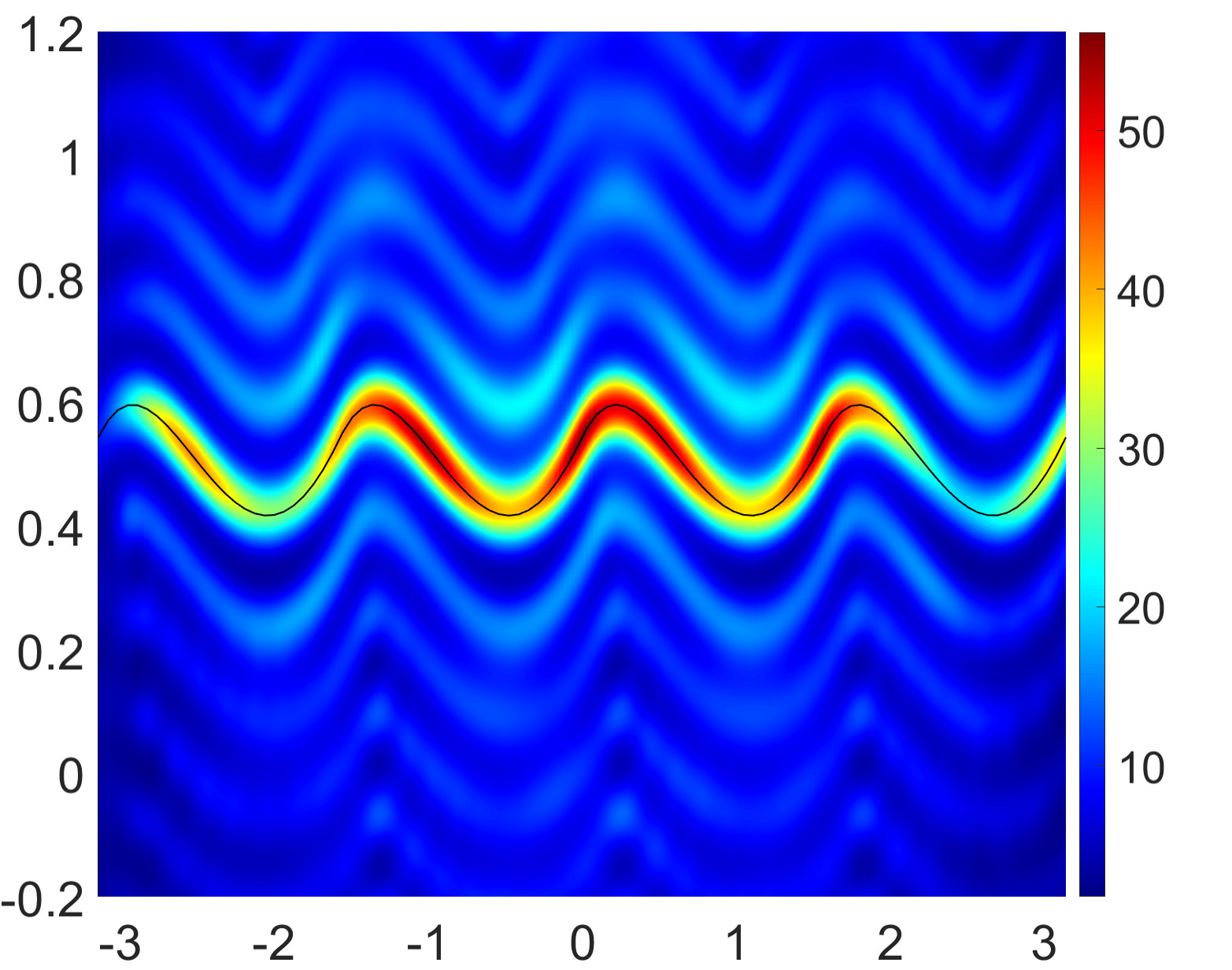}
  \end{minipage}}
\hfill
\subfigure[$N_2=150$, $A=1.5\pi$]{
  \begin{minipage}[b]{0.32\textwidth}
    \centering
\includegraphics[width=\textwidth]{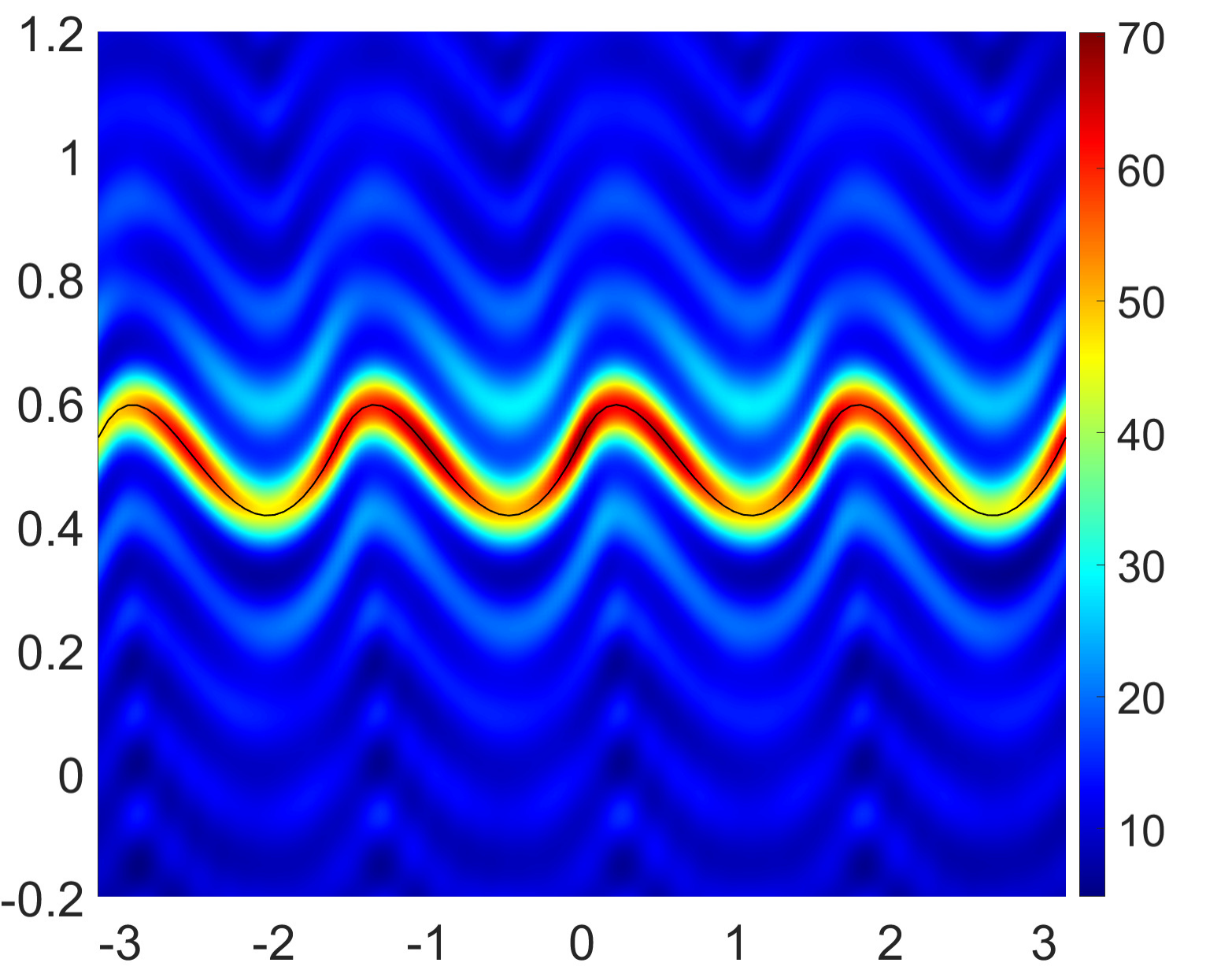}
  \end{minipage}}
  \hfill
  \subfigure[$N_2=150$, $A=2\pi$]{
  \begin{minipage}[b]{0.32\textwidth}
    \centering
\includegraphics[width=\textwidth]{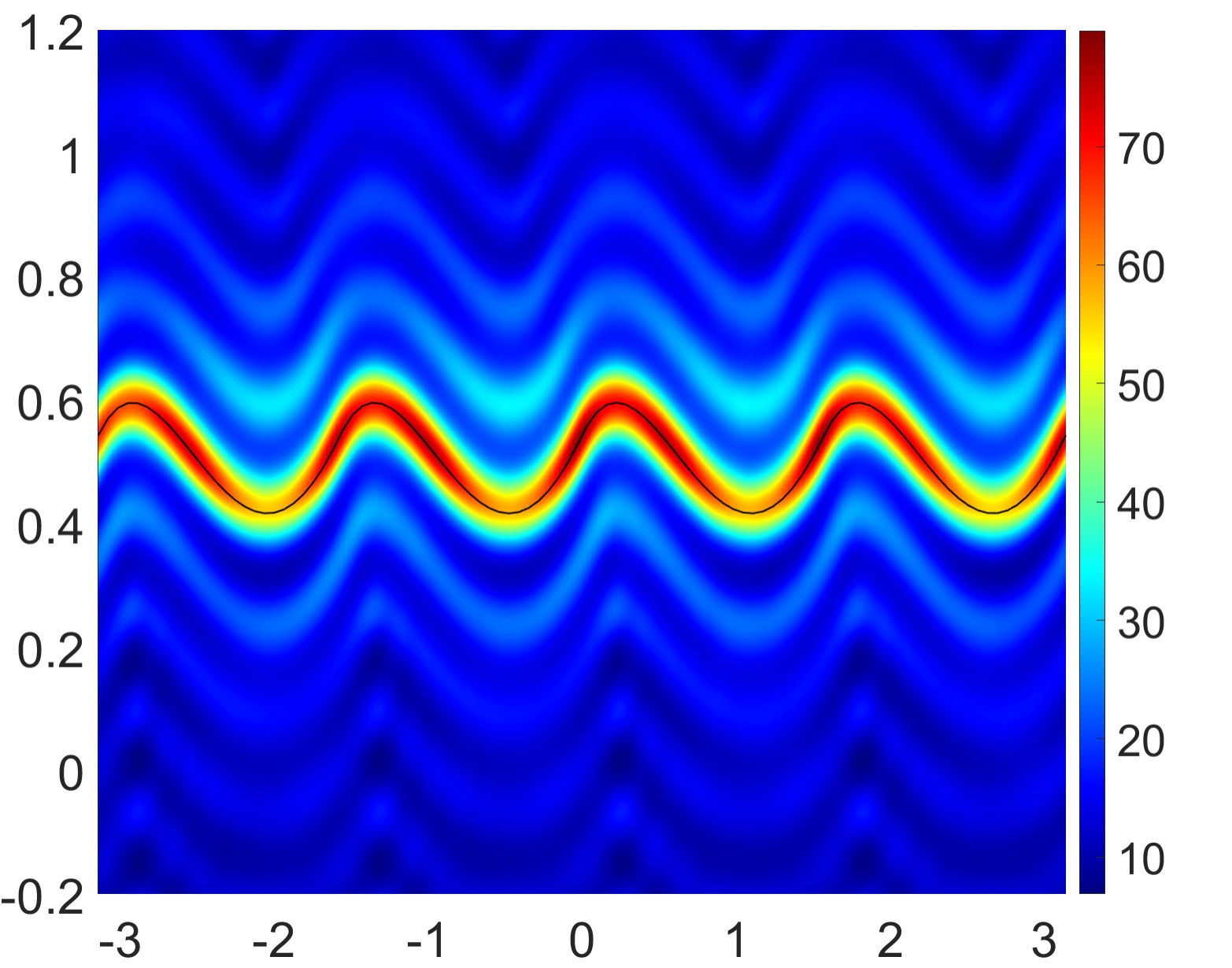}
  \end{minipage}}
\caption{Imaging results of the compared algorithms for the perfectly conducting surface $\G^{b}$ 
with $k=20$. 
Image (a) is the imaging result provided by Algorithm \ref{p2-algo} with $40$ incident plane waves 
and Images (b)--(f) are the imaging results produced by Algorithm 1 of \cite{Zhang2020AMASES} with $(N_2,A)=(40,\pi),(60,\pi),(150,\pi),(150,1.5\pi),(150,2\pi)$, respectively.
}\label{p2-fig8}
\end{figure}

We now present the imaging result for the perfectly conducting surface $\G^{b}$ with $k=20$. 
Figure \ref{p2-fig8} (a) shows the imaging result obtained by Algorithm \ref{p2-algo} and 
Figure \ref{p2-fig8} (b)--(f) show the imaging results obtained by Algorithm 1 of \cite{Zhang2020AMASES} 
based on the approximate imaging function \eqref{p2-eq26} 
with $N_{2}$ and $A$ being the same as in Figure \ref{p2-fig7}. 

\begin{figure}[!htbp]
  \subfigure[Our Method ]{
  \begin{minipage}[b]{0.32\textwidth}
    \centering
\includegraphics[width=\textwidth]{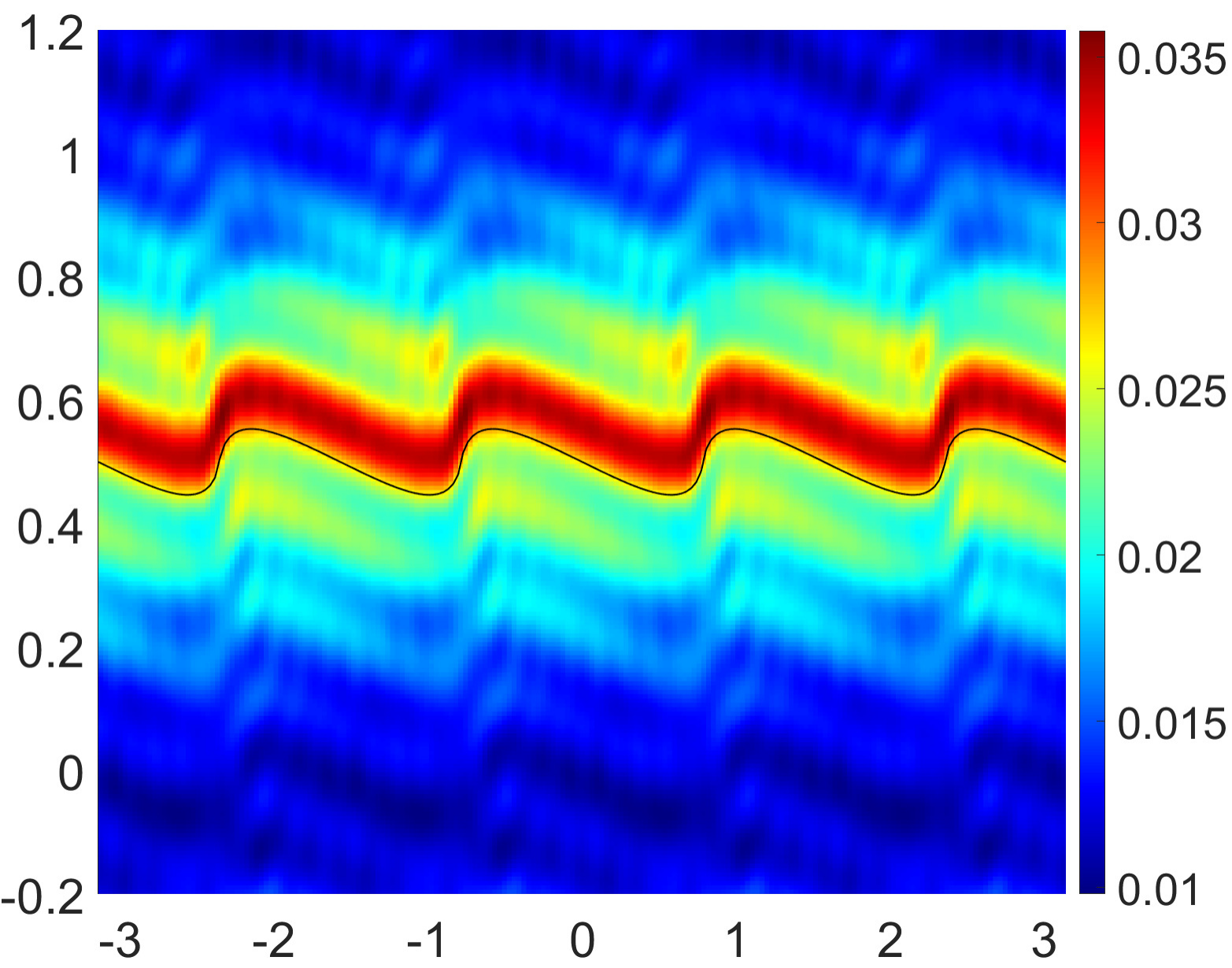}
  \end{minipage}}
\hfill
\subfigure[$N_2=40$, $A=\pi$ ]{
  \begin{minipage}[b]{0.32\textwidth}
    \centering
\includegraphics[width=\textwidth]{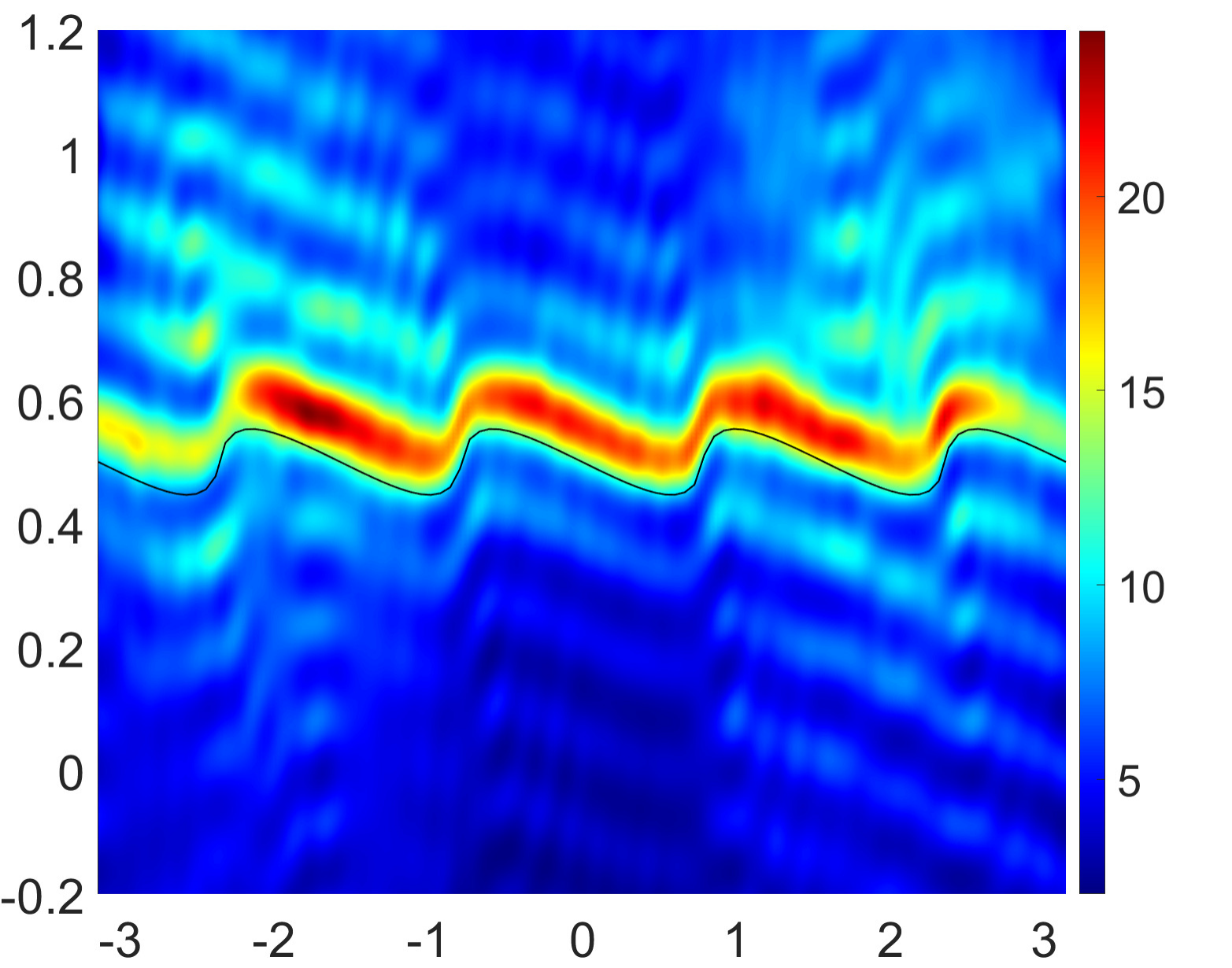}
  \end{minipage}}
  \hfill
  \subfigure[$N_2=60$, $A=\pi$ ]{
  \begin{minipage}[b]{0.32\textwidth}
    \centering
\includegraphics[width=\textwidth]{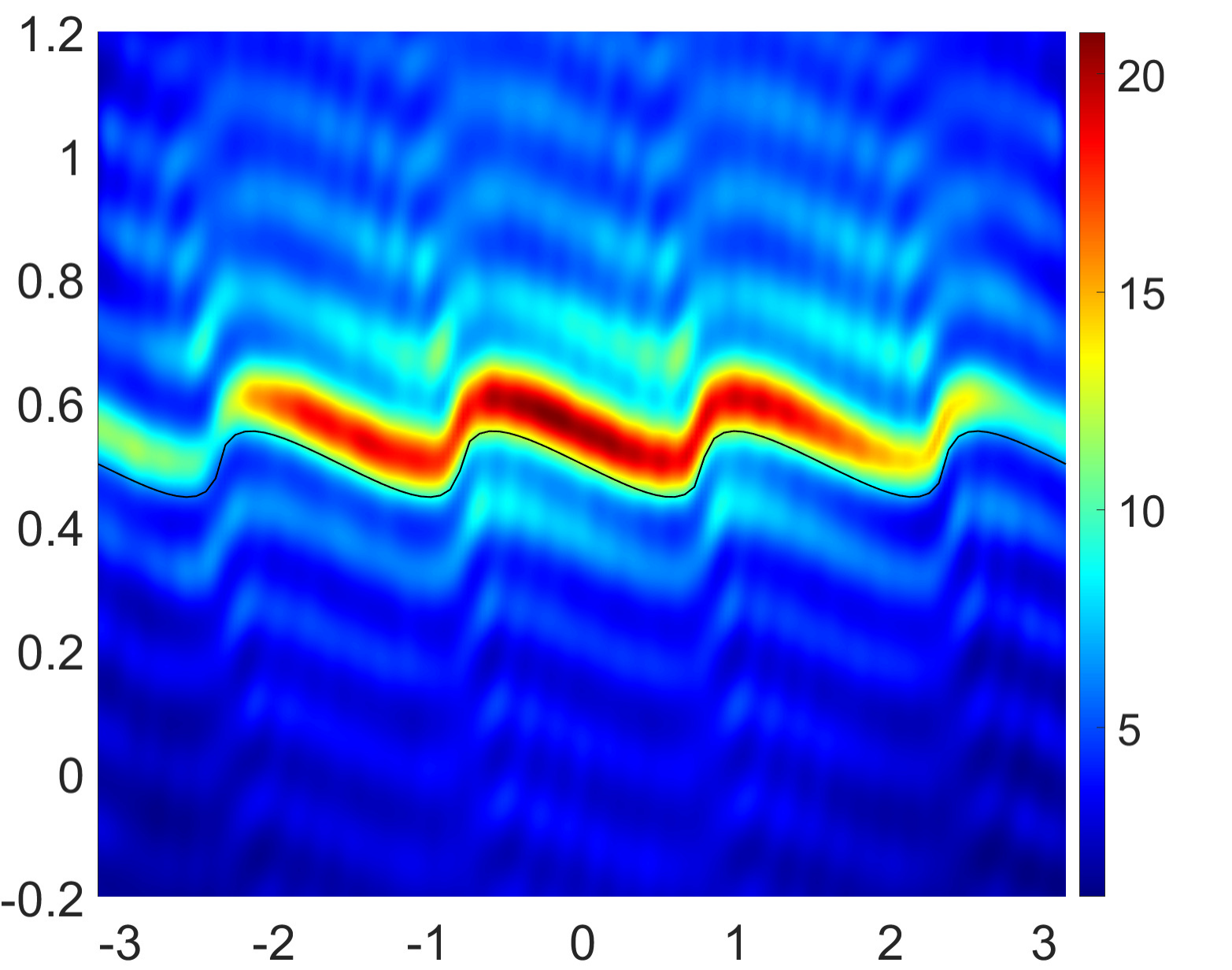}
  \end{minipage}}
\\
  \subfigure[$N_2=150$, $A=\pi$ ]{
  \begin{minipage}[b]{0.32\textwidth}
    \centering
\includegraphics[width=\textwidth]{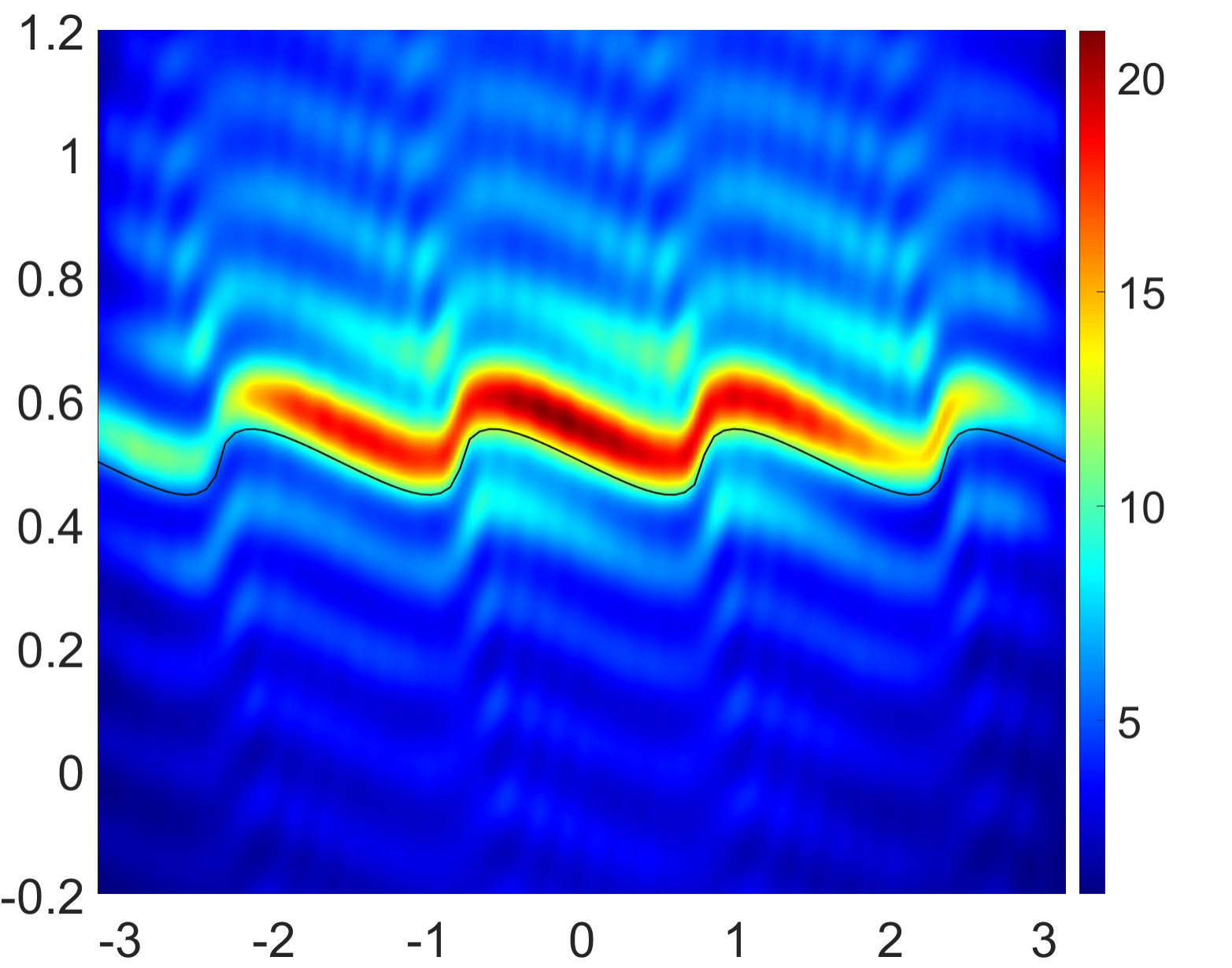}
  \end{minipage}}
\hfill
\subfigure[$N_2=150$, $A=1.5\pi$ ]{
  \begin{minipage}[b]{0.32\textwidth}
    \centering
\includegraphics[width=\textwidth]{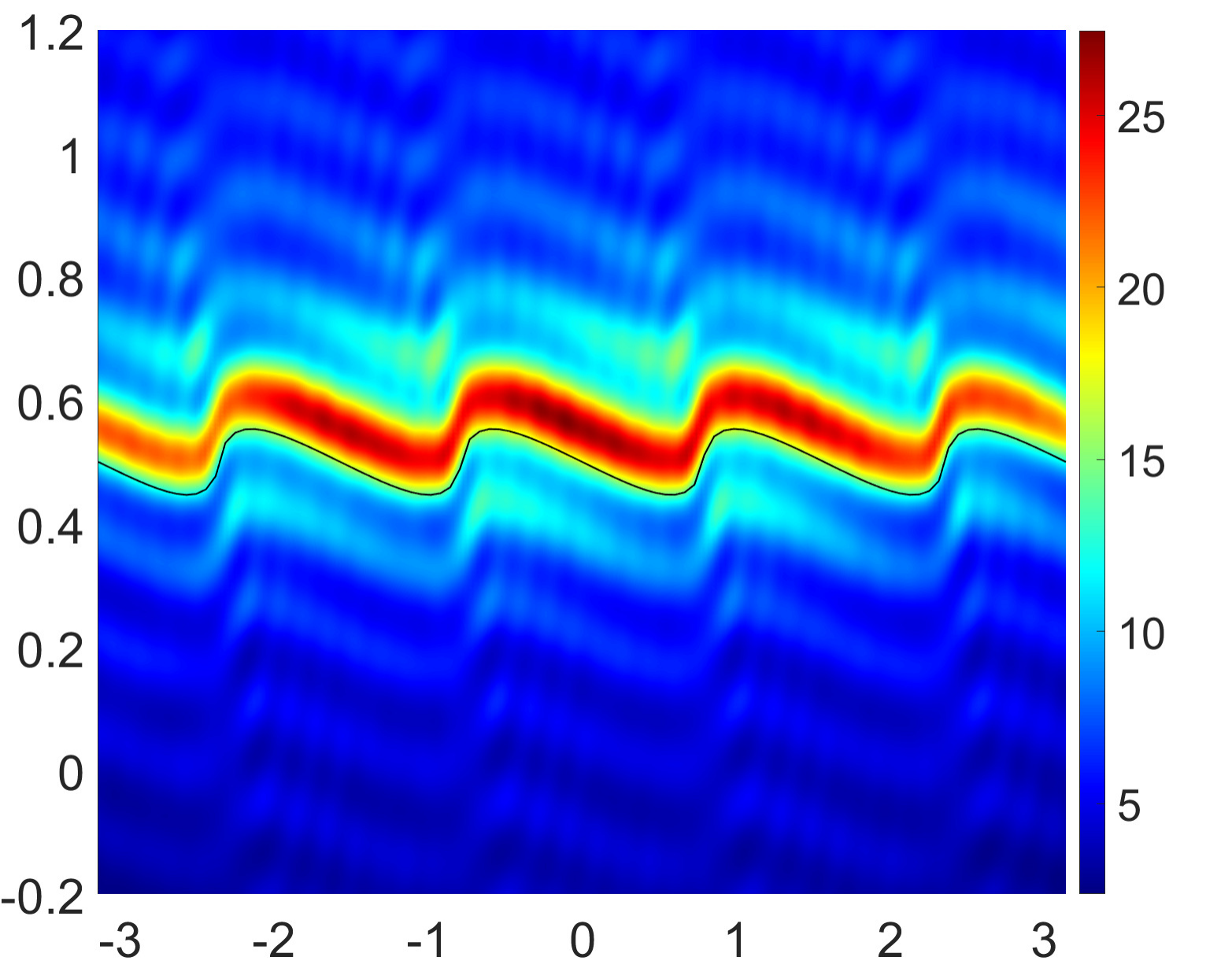}
  \end{minipage}}
  \hfill
  \subfigure[$N_2=150$, $A=2\pi$ ]{
  \begin{minipage}[b]{0.32\textwidth}
    \centering
\includegraphics[width=\textwidth]{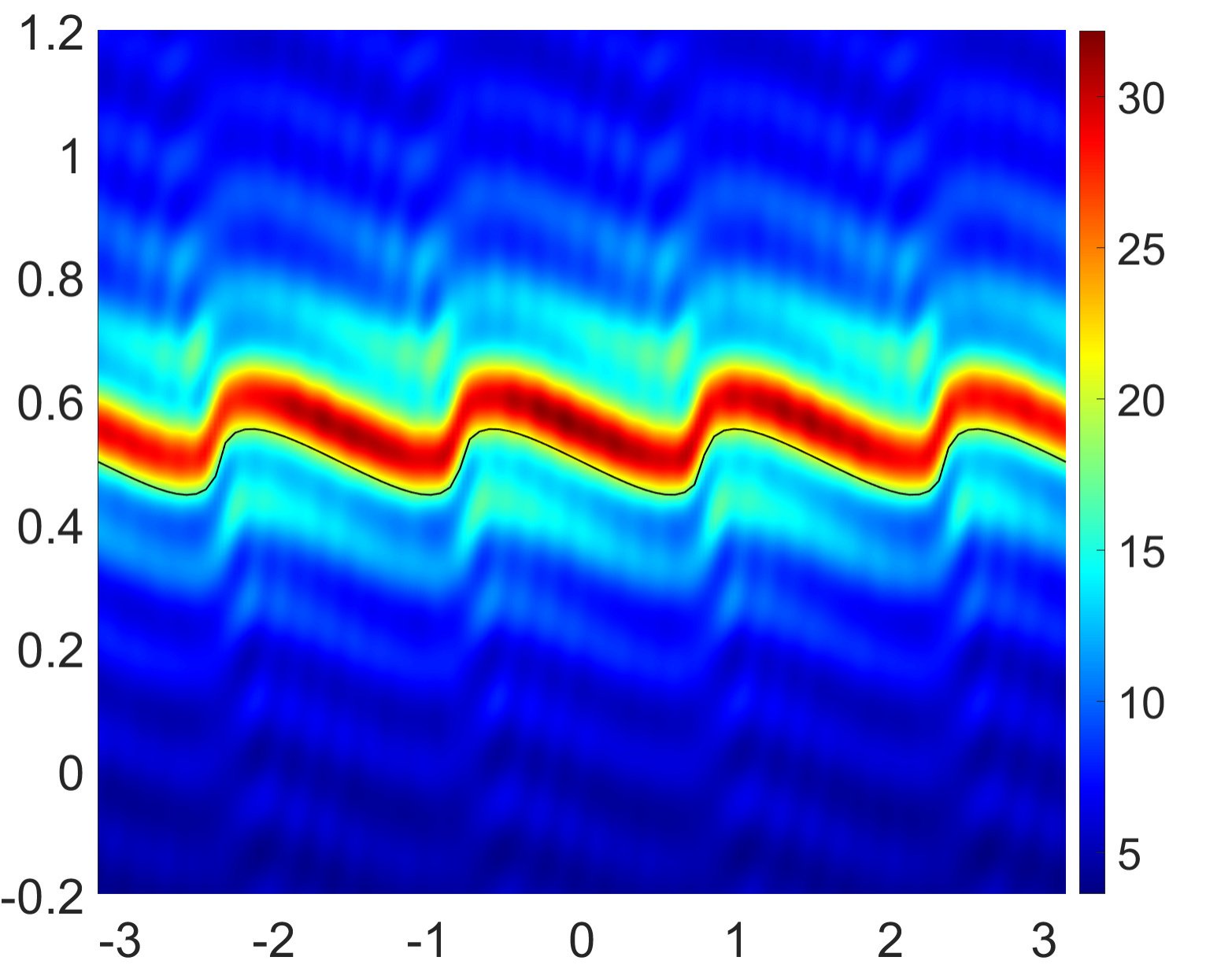}
  \end{minipage}}
\caption{Imaging results of the compared algorithms for the impedance surface $\G^{c}$ 
with $k=20$ and the impedance parameter $\rho=0.5-0.5i$.
Image (a) is the imaging result provided by Algorithm \ref{p2-algo} with $40$ incident plane waves 
and Images (b)--(f) are the imaging results produced by Algorithm 1 of \cite{Zhang2020AMASES} with $(N_2,A)=(40,\pi),(60,\pi),(150,\pi),(150,1.5\pi),(150,2\pi)$, respectively.
}\label{p2-fig9}
\end{figure}

Finally, we present the imaging results for the impedance surface $\Gamma^{c}$ with $k=20$ and 
the impedance parameter $\rho=0.5-0.5i$. Figure \ref{p2-fig9} displays the imaging result 
generated by Algorithm \ref{p2-algo}, and Figure \ref{p2-fig9} (b)--(f) show the imaging results
obtained by Algorithm 1 of \cite{Zhang2020AMASES} using the approximate imaging function 
\eqref{p2-eq26}, where $N_{2}$ and $A$ are the same as in Figure \ref{p2-fig7}. 

From Figures \ref{p2-fig7}--\ref{p2-fig9} it is seen that our method requires fewer incident plane waves and a smaller size of the measurement surface compared with the method in \cite{Zhang2020AMASES} using the approximate imaging function \eqref{p2-eq26}.

\begin{figure}[!htbp]
\subfigure[$\Gamma^{d}$,  $\rho_{noise} = 0\%$]{
  \begin{minipage}[b]{0.32\textwidth}
    \centering
\includegraphics[width=\textwidth]{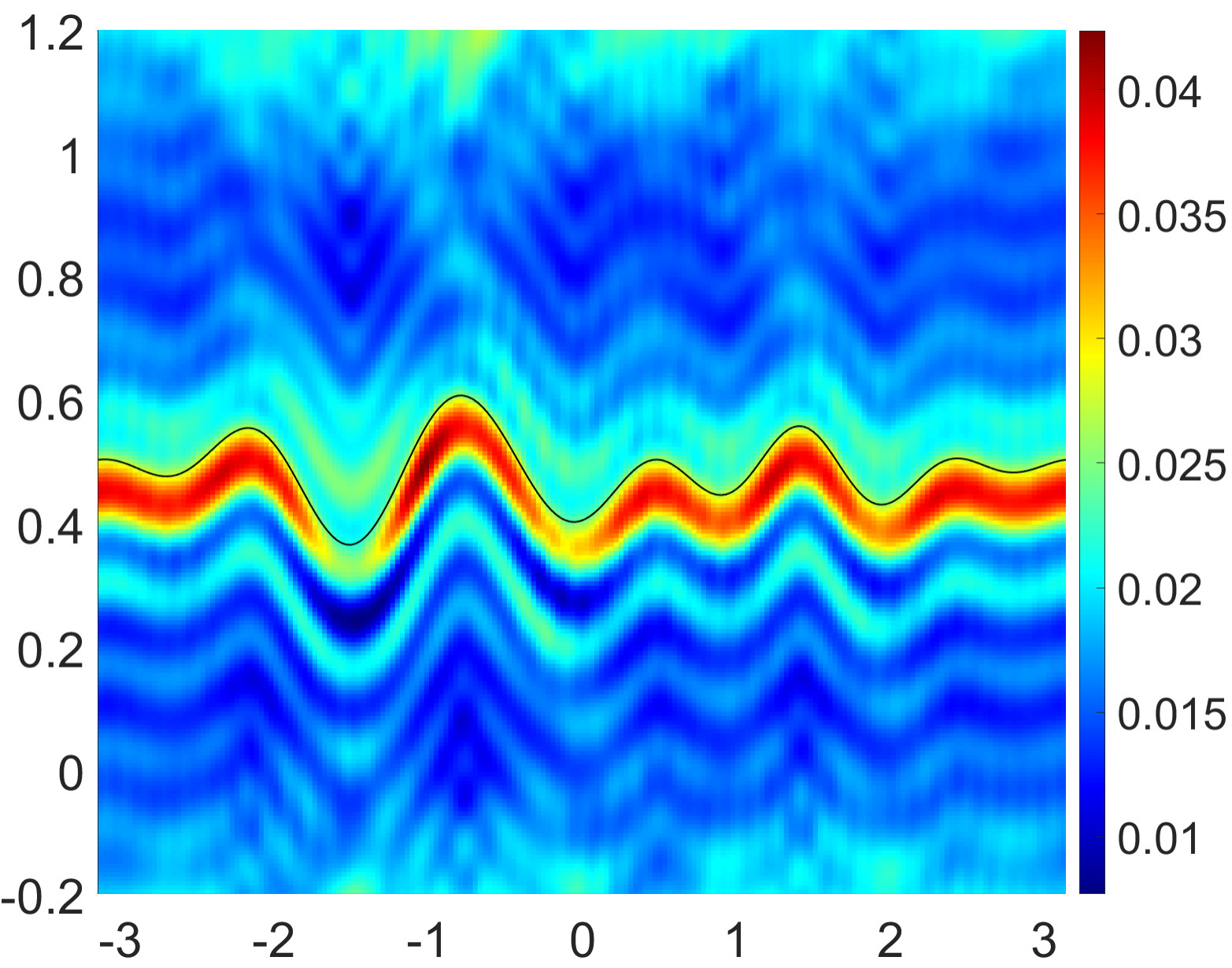}
  \end{minipage}}
\hfill
\subfigure[$\Gamma^{d}$,  $\rho_{noise} = 30\%$ ]{
  \begin{minipage}[b]{0.32\textwidth}
    \centering
\includegraphics[width=\textwidth]{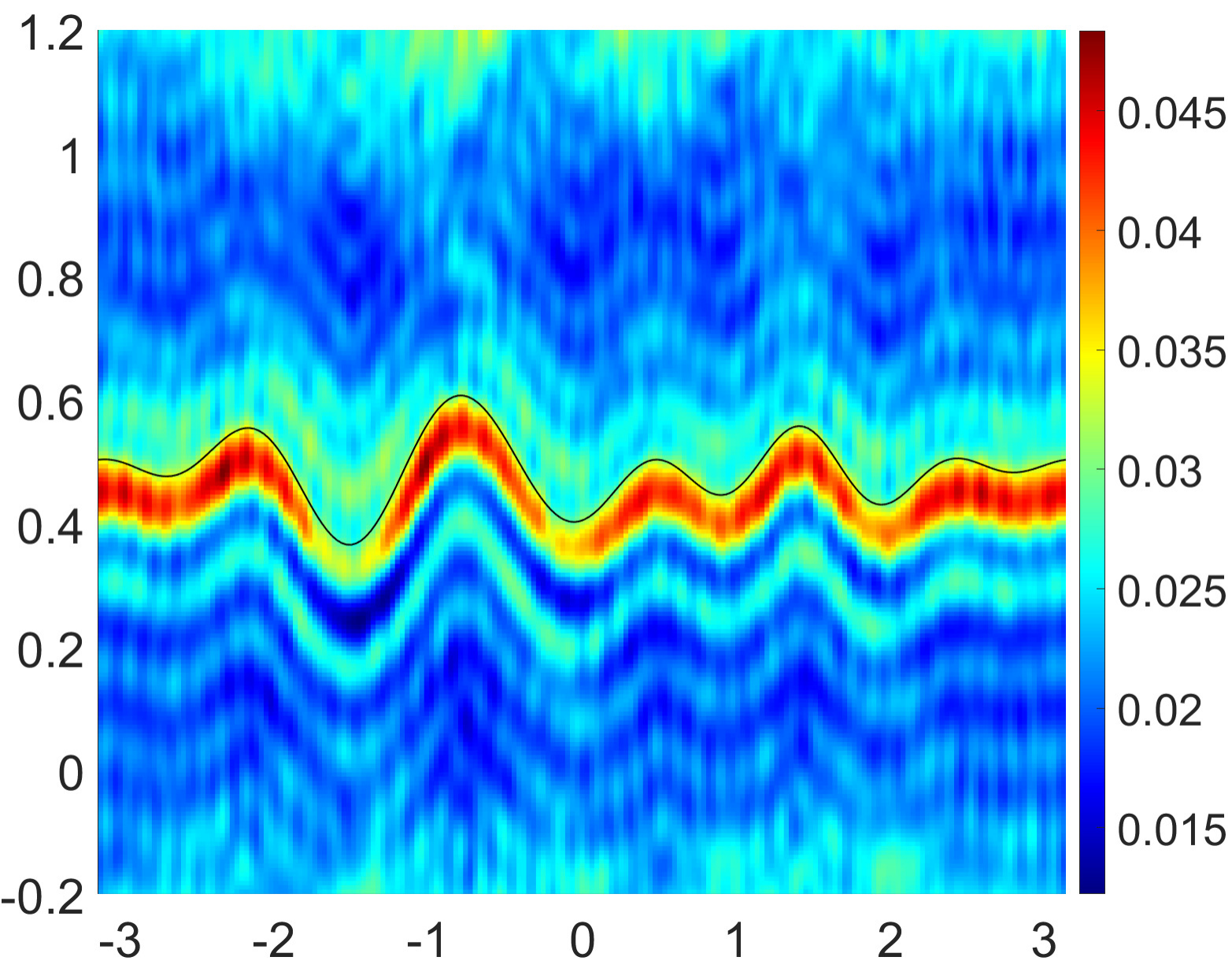}
  \end{minipage}}
  \hfill
  \subfigure[$\Gamma^{d}$,  $\rho_{noise} = 60\%$ ]{
  \begin{minipage}[b]{0.32\textwidth}
    \centering
\includegraphics[width=\textwidth]{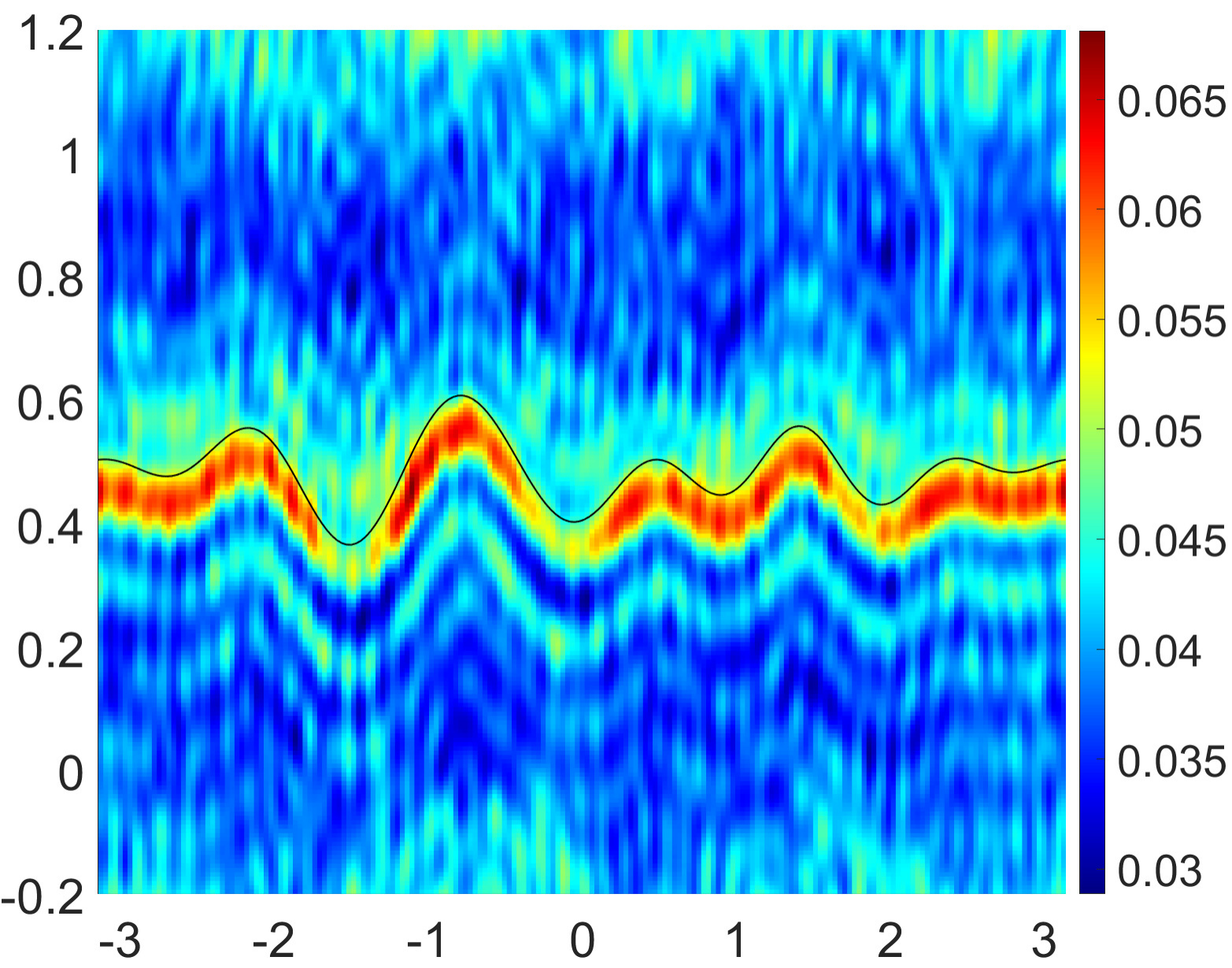}
  \end{minipage}}
  \\
  \subfigure[$\Gamma^{e}$,  $ \rho_{noise} =0\%$ ]{
  \begin{minipage}[b]{0.32\textwidth}
    \centering
\includegraphics[width=\textwidth]{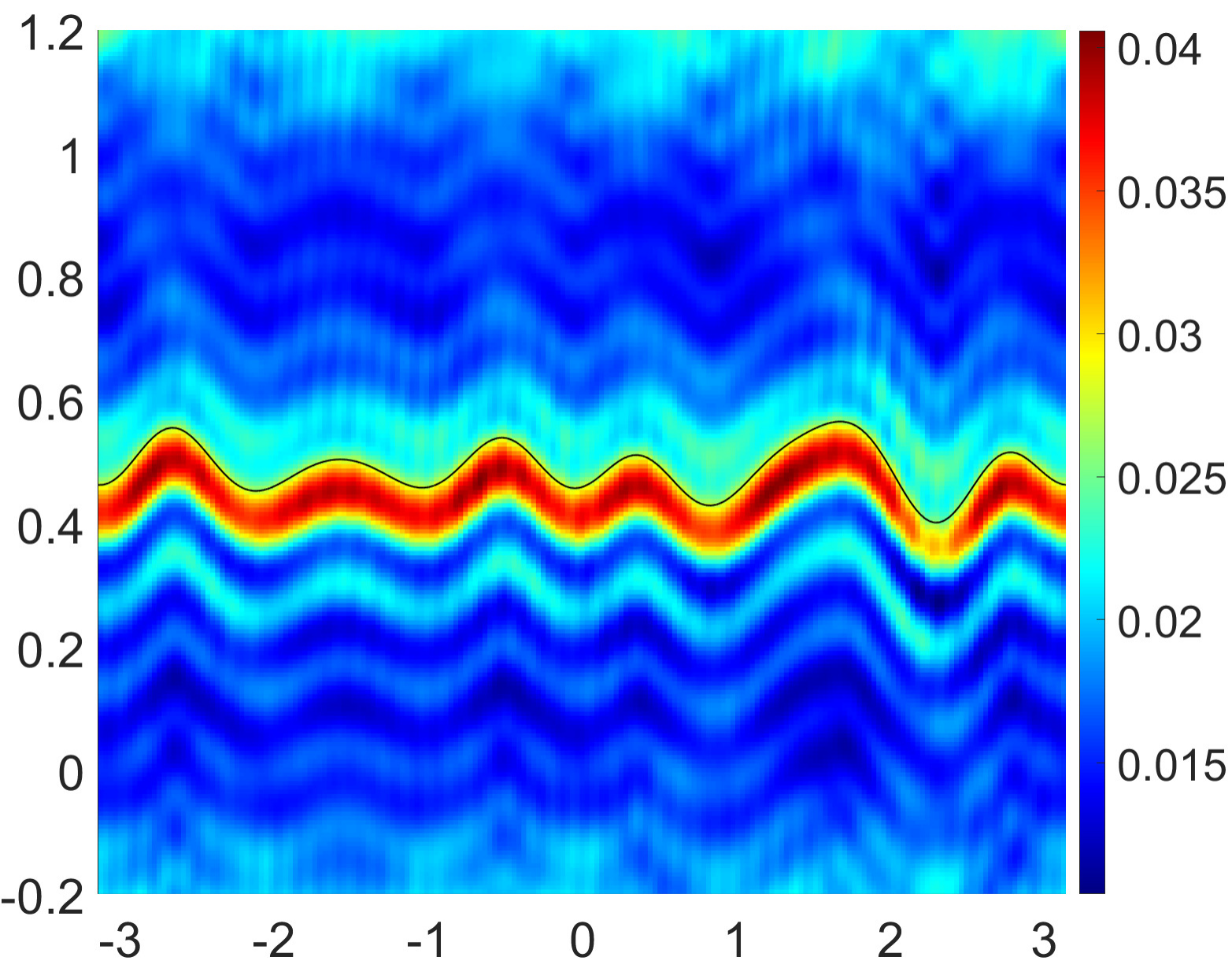}
  \end{minipage}}
\hfill
\subfigure[$\Gamma^{e}$,  $\rho_{noise} =30\%$ ]{
  \begin{minipage}[b]{0.32\textwidth}
    \centering
\includegraphics[width=\textwidth]{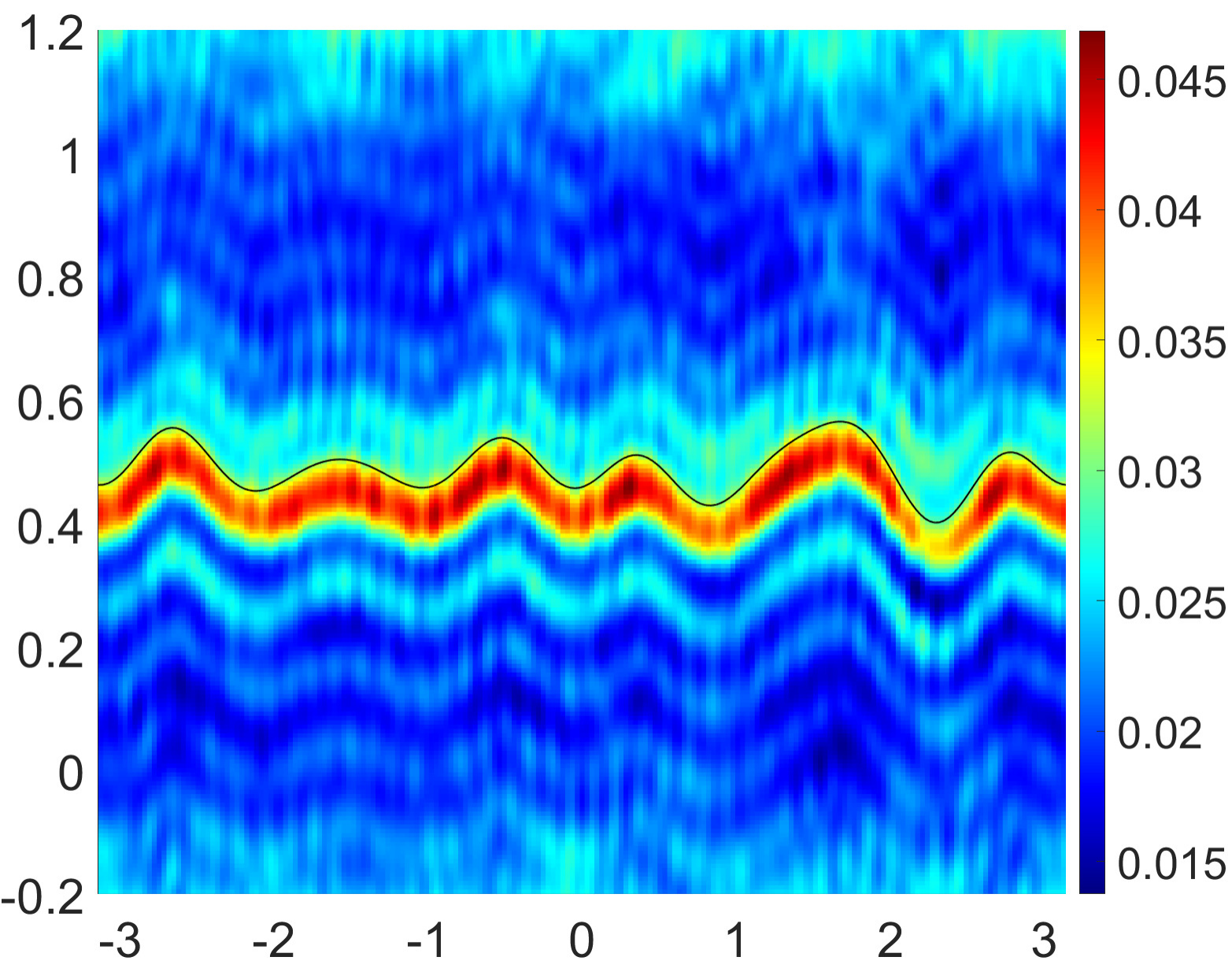}
  \end{minipage}}
  \hfill
  \subfigure[$\Gamma^{e}$,  $\rho_{noise} =60\%$ ]{
  \begin{minipage}[b]{0.32\textwidth}
    \centering
\includegraphics[width=\textwidth]{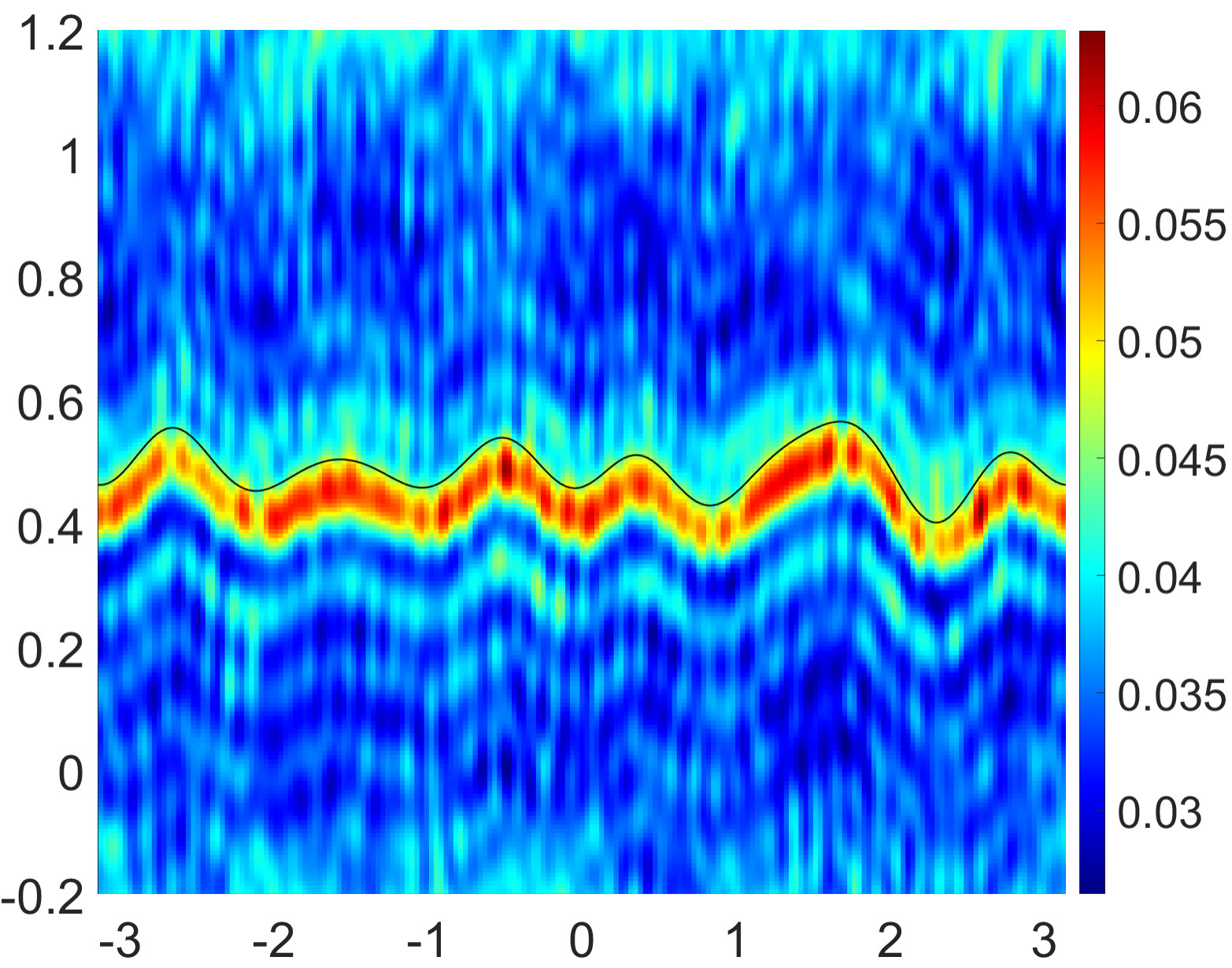}
  \end{minipage}}
\caption{Imaging results of our imaging algorithm for the penetrable periodic surfaces $\G^{d}$ (the first row) 
and $\Gamma^{e}$ (the second row) in the case of noised data with noise level $\rho_{noise}=0\%, 30\%, 60\%$. 
}\label{p2-fig5}
\end{figure}

\textbf{Example 2.}
This example evaluates the effect of noise on the imaging results of our imaging algorithm 
(Algorithm \ref{p2-algo}). We consider two penetrable periodic surfaces
$\G^{d}$ and $\G^{e}$ with wavenumbers $k=25$ and $k'=8$, incidence angle $\theta=3\pi/5$ and 
the measurement surface $\Gamma_{{\rm per},2}$. 
Figure \ref{p2-fig5} presents the imaging results for the penetrable periodic surfaces $\G^{d}$ (the first row) 
and $\Gamma^{e}$ (the second row) in the case of noised data with noise level $\rho_{noise}$ being $0\%$, $30\%$ and $60\%$, respectively. 
From Figure \ref{p2-fig5} it can be observed that the imaging quality gradually deteriorates as 
the noise level increases. However, even with a noise level of $60\%$, the proposed imaging algorithm still yields relatively satisfactory results.

\begin{figure}[!htbp]
    \subfigure[$\Gamma^{f}$,  $\Gamma_{{\rm per}, 5}$]{
      \begin{minipage}[b]{0.23\textwidth}
        \centering
\includegraphics[width=\textwidth]{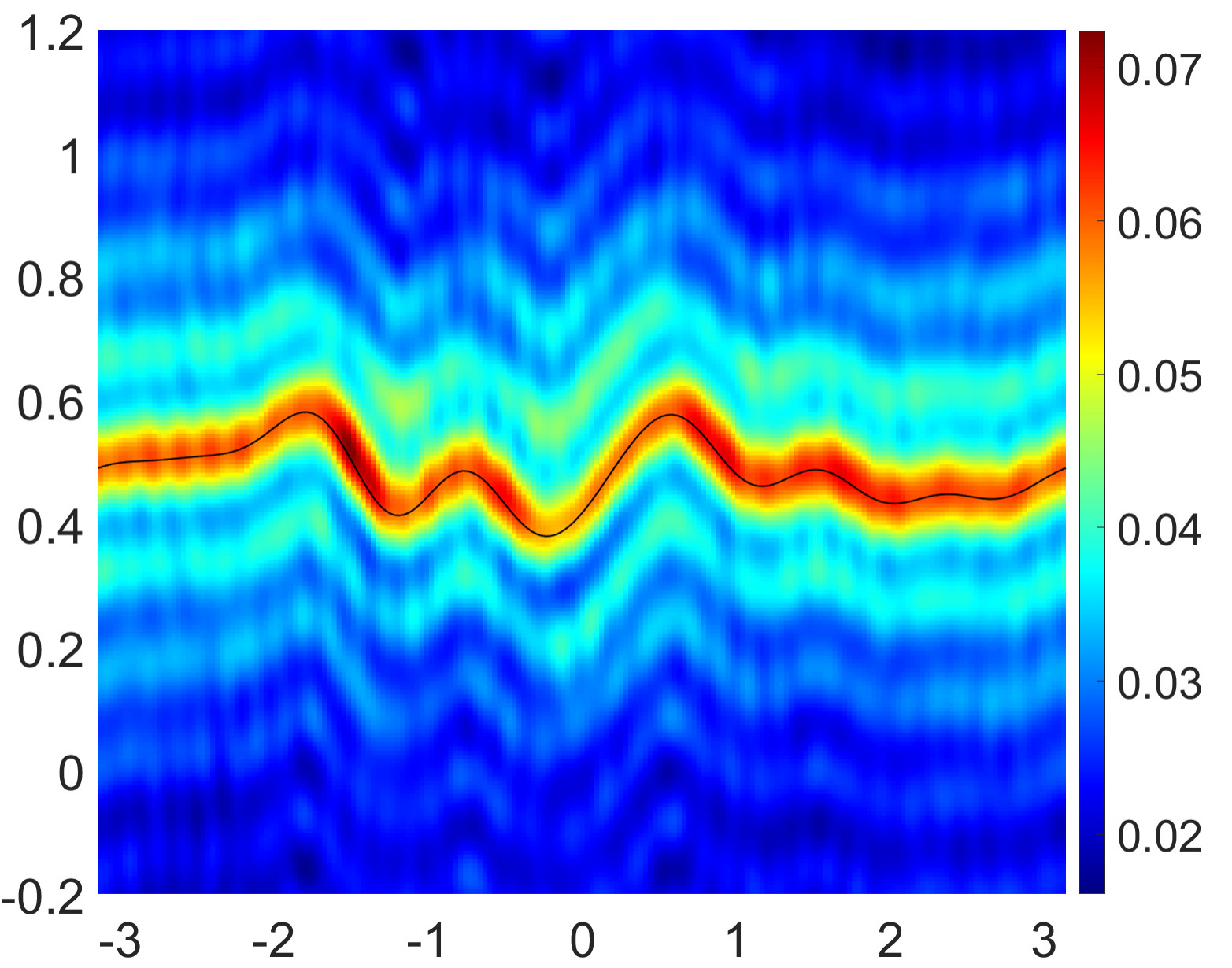}
      \end{minipage}}
    \hfill
    \subfigure[$\Gamma^{f}$,  $\Gamma_{{\rm per}, 10}$]{
      \begin{minipage}[b]{0.23\textwidth}
        \centering
\includegraphics[width=\textwidth]{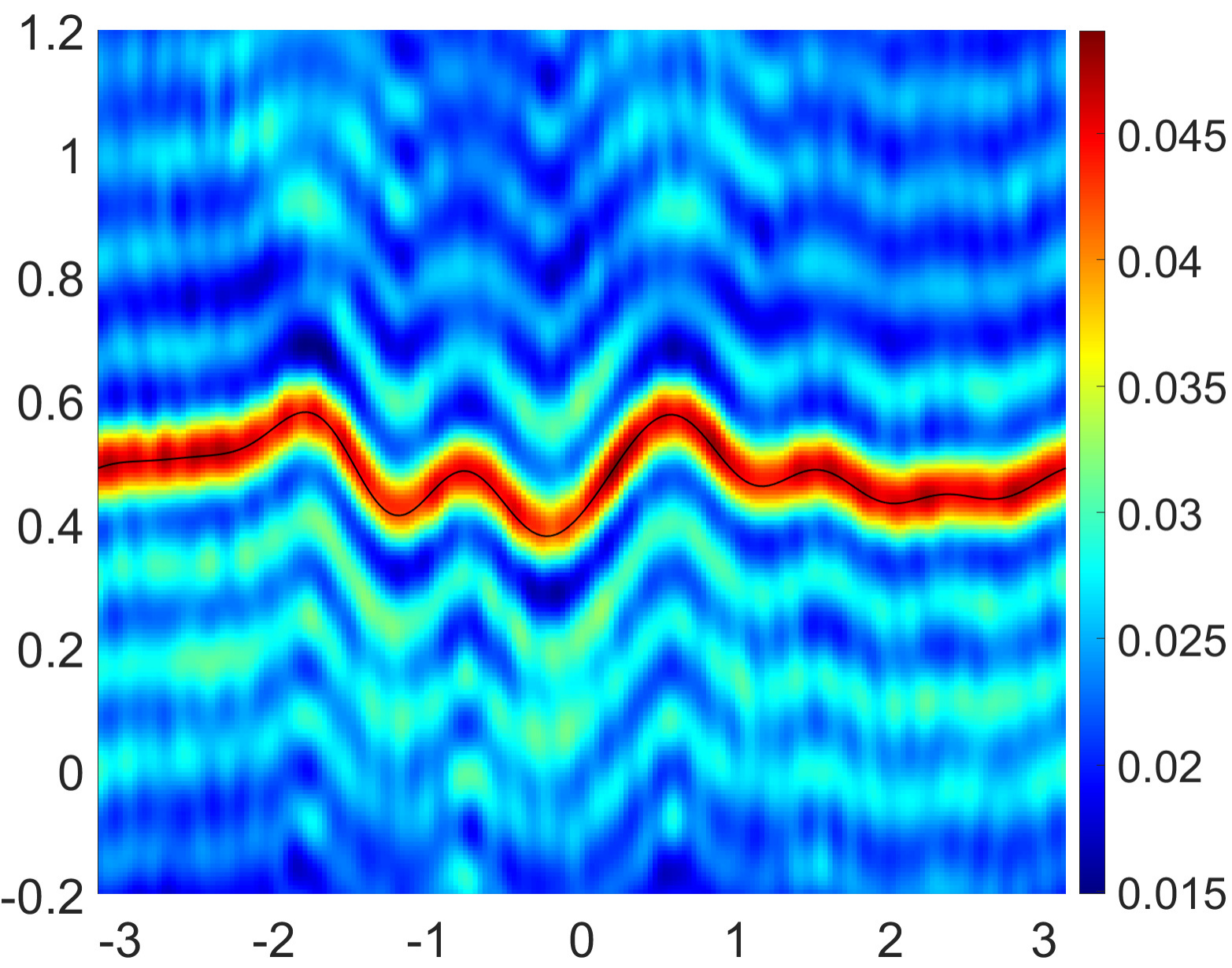}
      \end{minipage}}
      \hfill
      \subfigure[$\Gamma^{f}$,  $\Gamma_{{\rm per}, 30}$]{ 
     \begin{minipage}[b]{0.23\textwidth}
        \centering
\includegraphics[width=\textwidth]{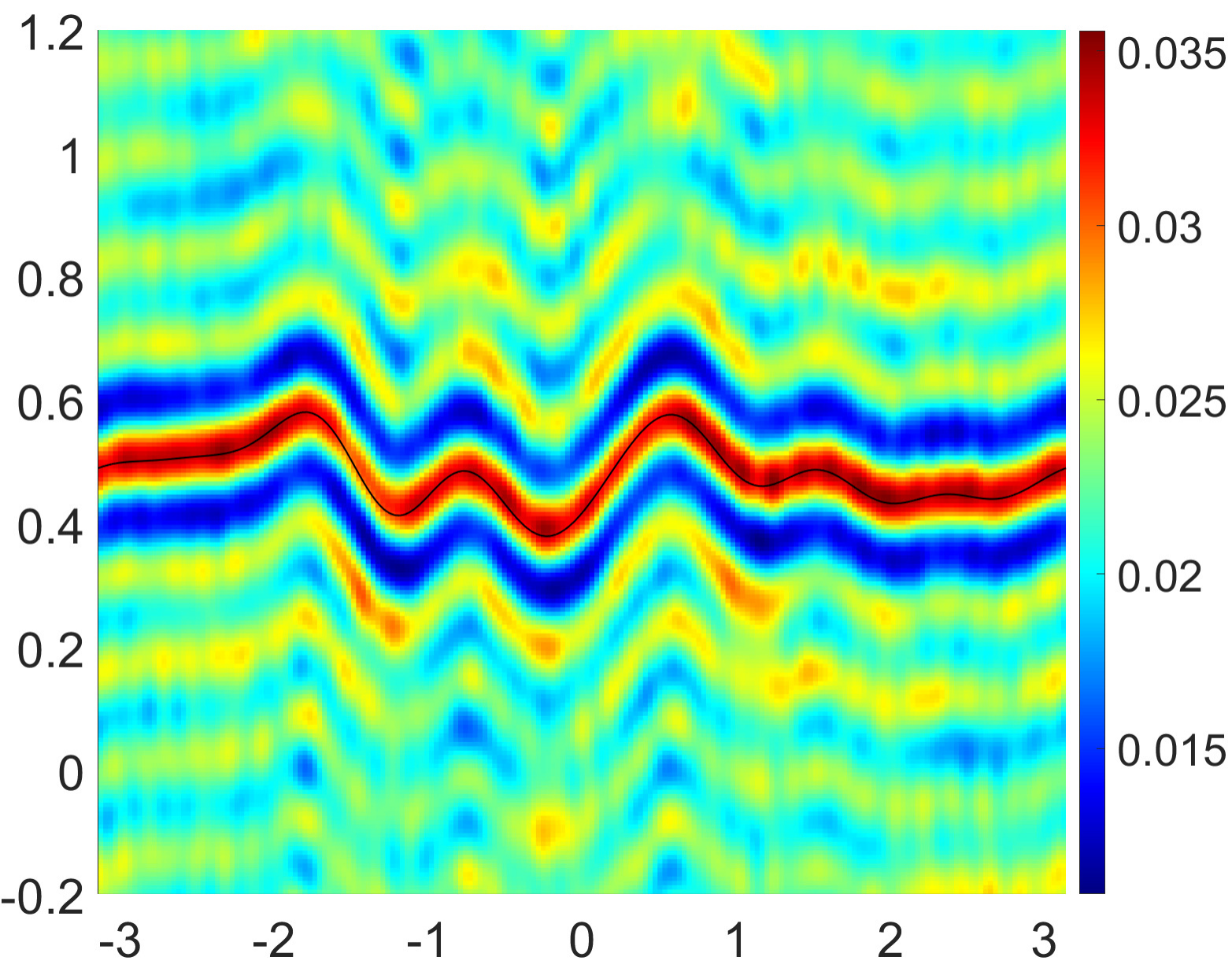}
      \end{minipage}}
      \hfill
      \subfigure[$\Gamma^{f}$,  $\Gamma_{{\rm per}, 50}$]{ 
     \begin{minipage}[b]{0.23\textwidth}
        \centering
\includegraphics[width=\textwidth]{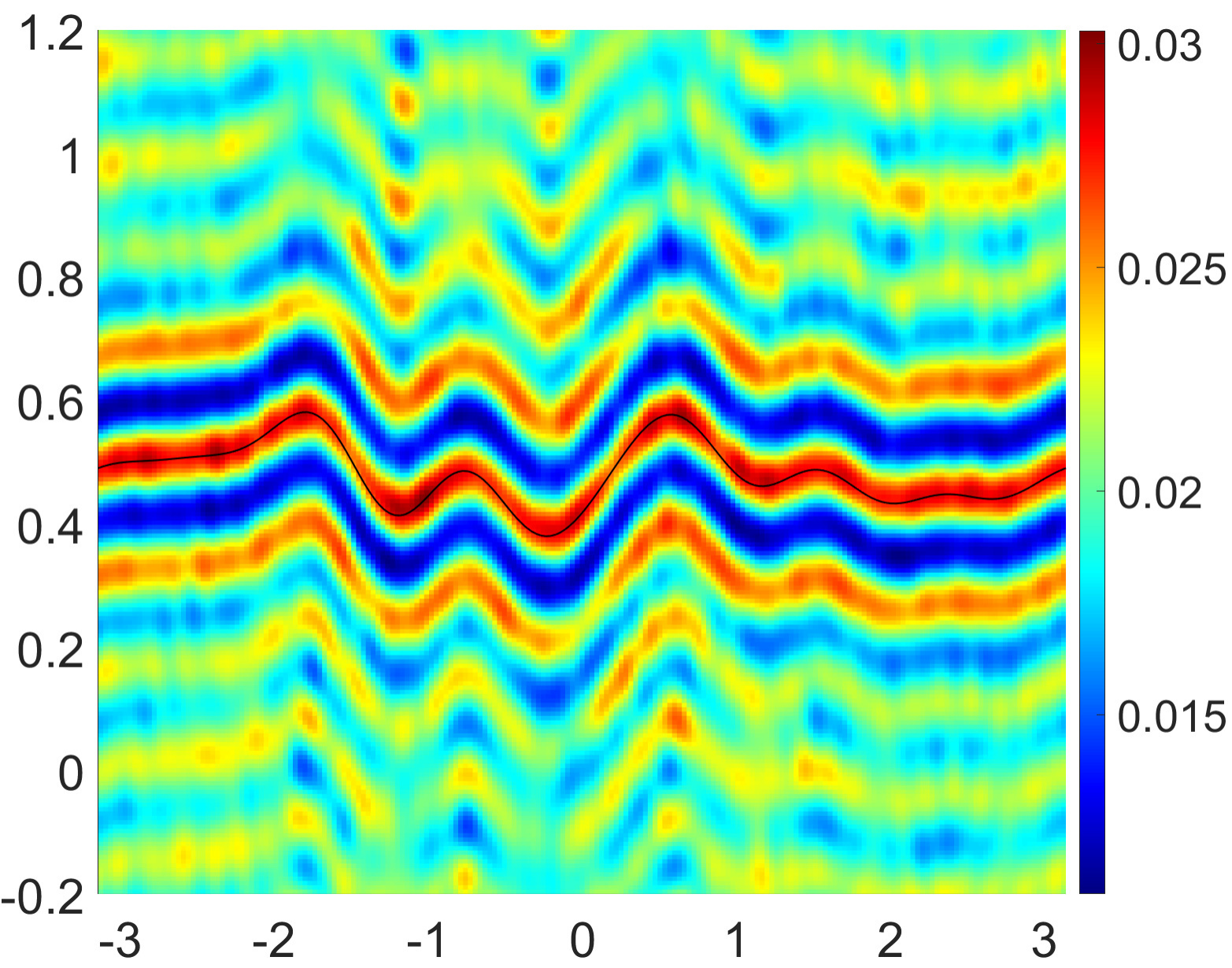}
      \end{minipage}}
      \\
      \subfigure[$\Gamma^{g}$,  $\Gamma_{{\rm per}, 5}$]{
        \begin{minipage}[b]{0.23\textwidth}
        \centering
\includegraphics[width=\textwidth]{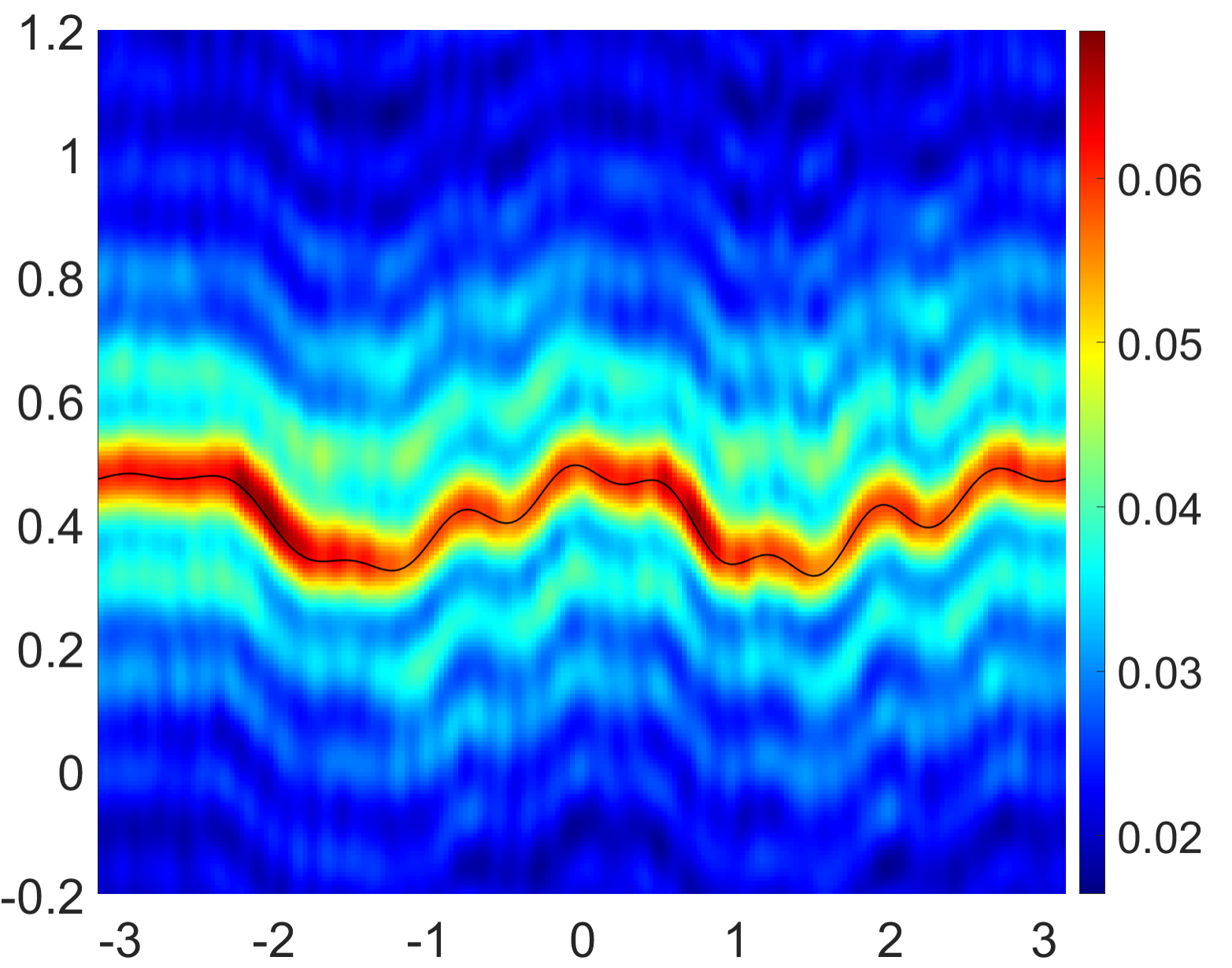}
      \end{minipage}}
\hfill
\subfigure[$\Gamma^{g}$,  $\Gamma_{{\rm per}, 10}$]{\begin{minipage}[b]{0.23\textwidth}
        \centering
\includegraphics[width=\textwidth]{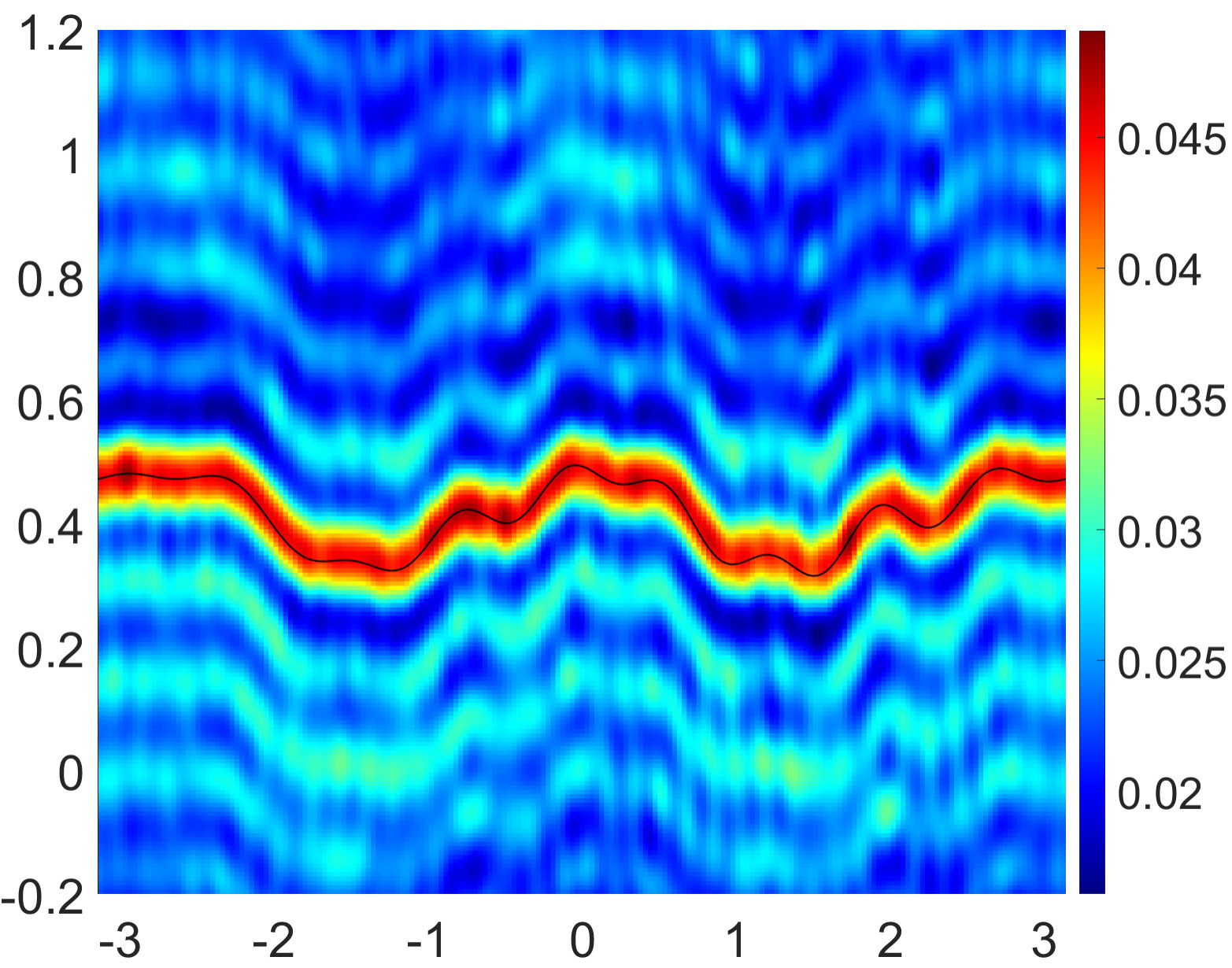}
      \end{minipage}}
      \hfill
      \subfigure[$\Gamma^{g}$,  $\Gamma_{{\rm per}, 30}$]{\begin{minipage}[b]{0.23\textwidth}
        \centering
\includegraphics[width=\textwidth]{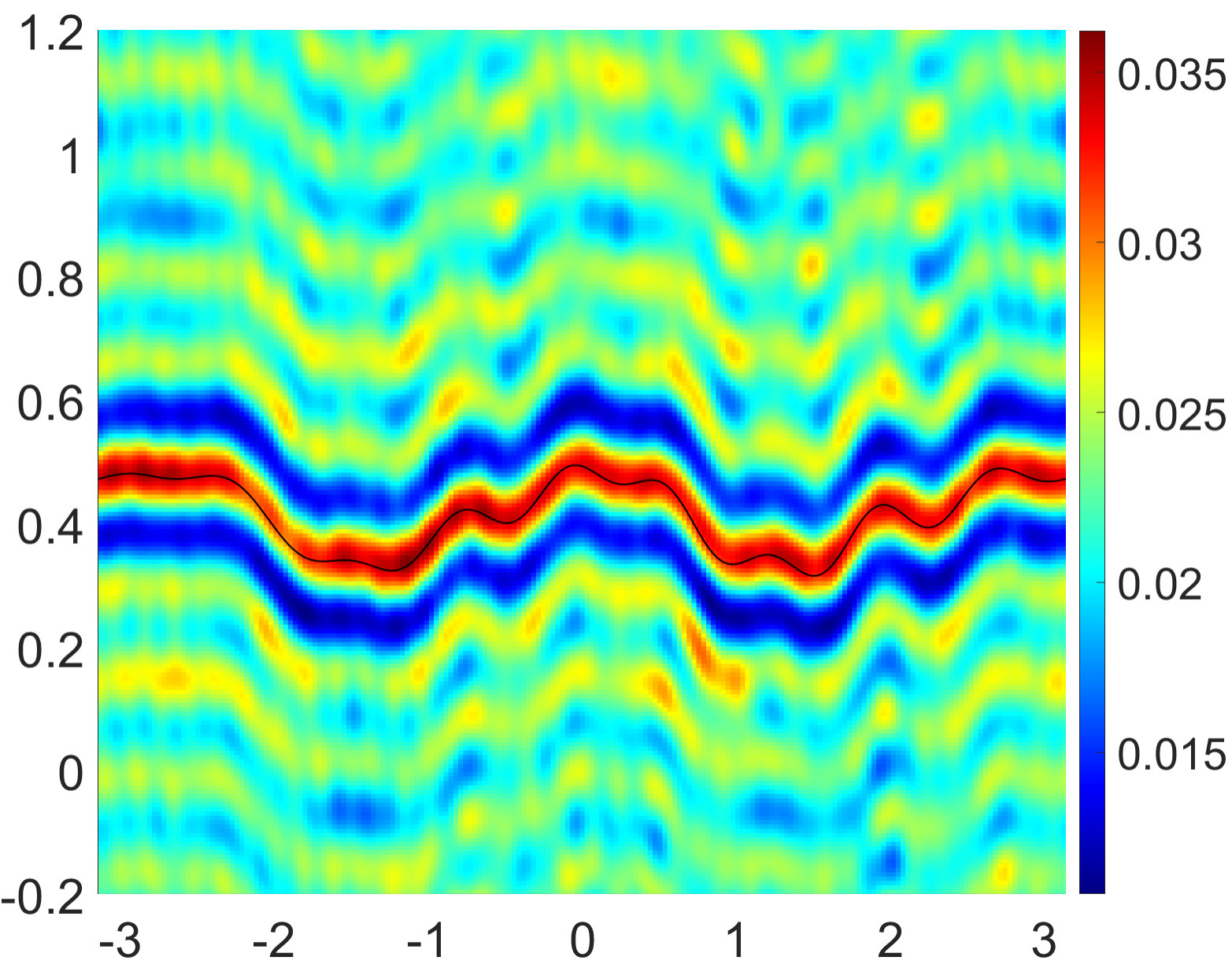}
      \end{minipage}}
      \hfill
      \subfigure[$\Gamma^{g}$,  $\Gamma_{{\rm per}, 50}$]{\begin{minipage}[b]{0.23\textwidth}
        \centering
\includegraphics[width=\textwidth]{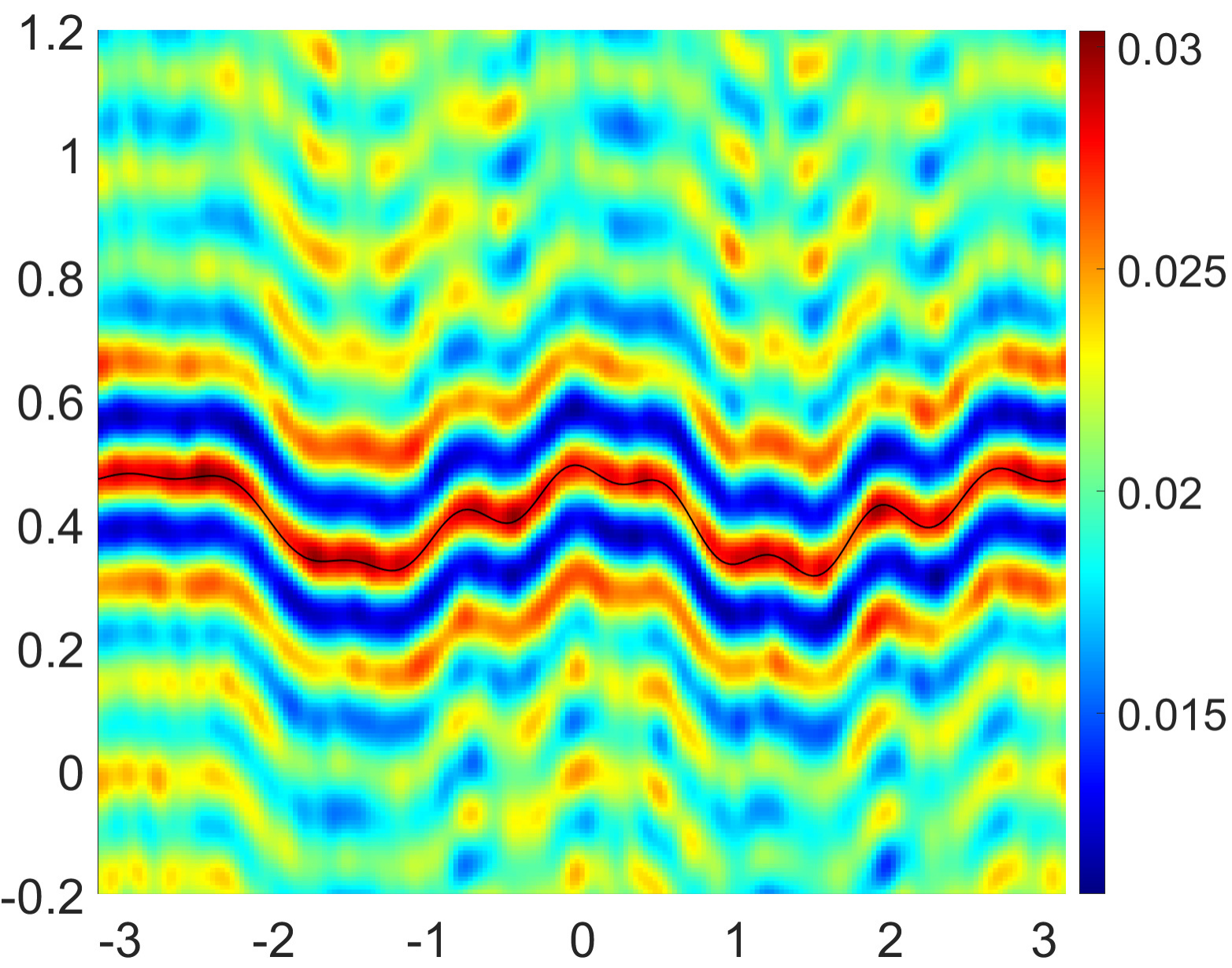}
      \end{minipage}}
\caption{Imaging results of our imaging algorithm for the perfectly conducting periodic 
surfaces $\G^{f}$ (the first row) and $\G^{g}$ (the second row) with the measurement 
surface $\G_{{\rm per},H}$ for the case when $H=5,10,30,50$. The noise level of the measurement 
data is $20\%$.
}\label{p2-fig2}
\end{figure}

\textbf{Example 3.}
This example evaluates the effect of the measurement surface height on the performance of our imaging
algorithm. We consider two perfectly conducting periodic surfaces $\G^{f}$ and $\G^{g}$. 
In the experiments, the incident angle $\theta={3\pi}/{5}$, the wave number $k=20$ and the 
measurement data contain $20\%$ noise.  
Figure \ref{p2-fig2} presents the imaging results for the surface $\G^{f}$ (the first row) and 
the surface $\G^{g}$ (the second row) with the measurement surface $\G_{{\rm per},H}$ for the case when 
$H=5,10,30,50$. 
The imaging results show that the proposed method can recover the unknown surface even when the 
measurement surface height is large.

\begin{figure}[!htbp]
\centering
\subfigure[$\Gamma^{i}$, solid curve]{
      \begin{minipage}[b]{0.235\textwidth}
        \centering
\includegraphics[width=\textwidth]{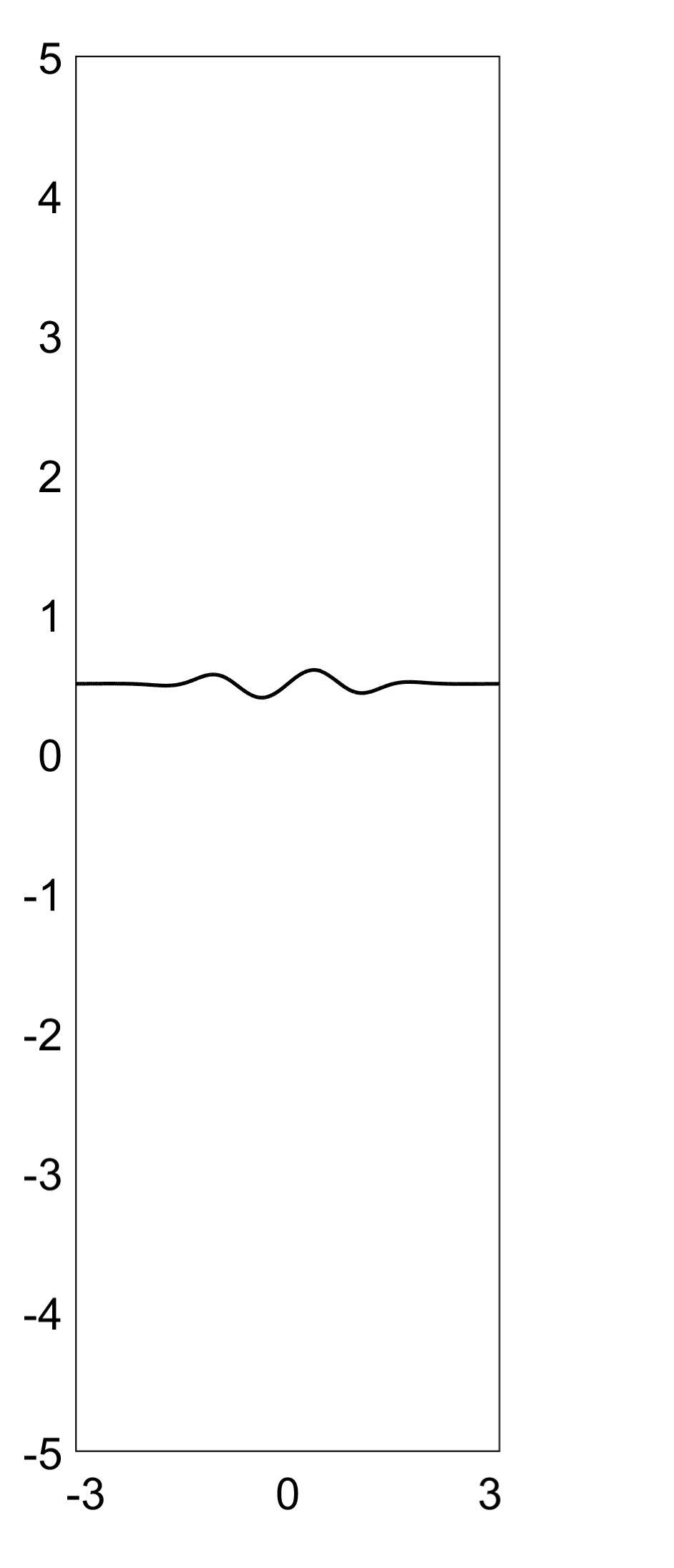}
      \end{minipage}}
    \hfill
    \subfigure[$\Gamma^{i}$, $k=5$]{
      \begin{minipage}[b]{0.235\textwidth}
        \centering
\includegraphics[width=\textwidth]{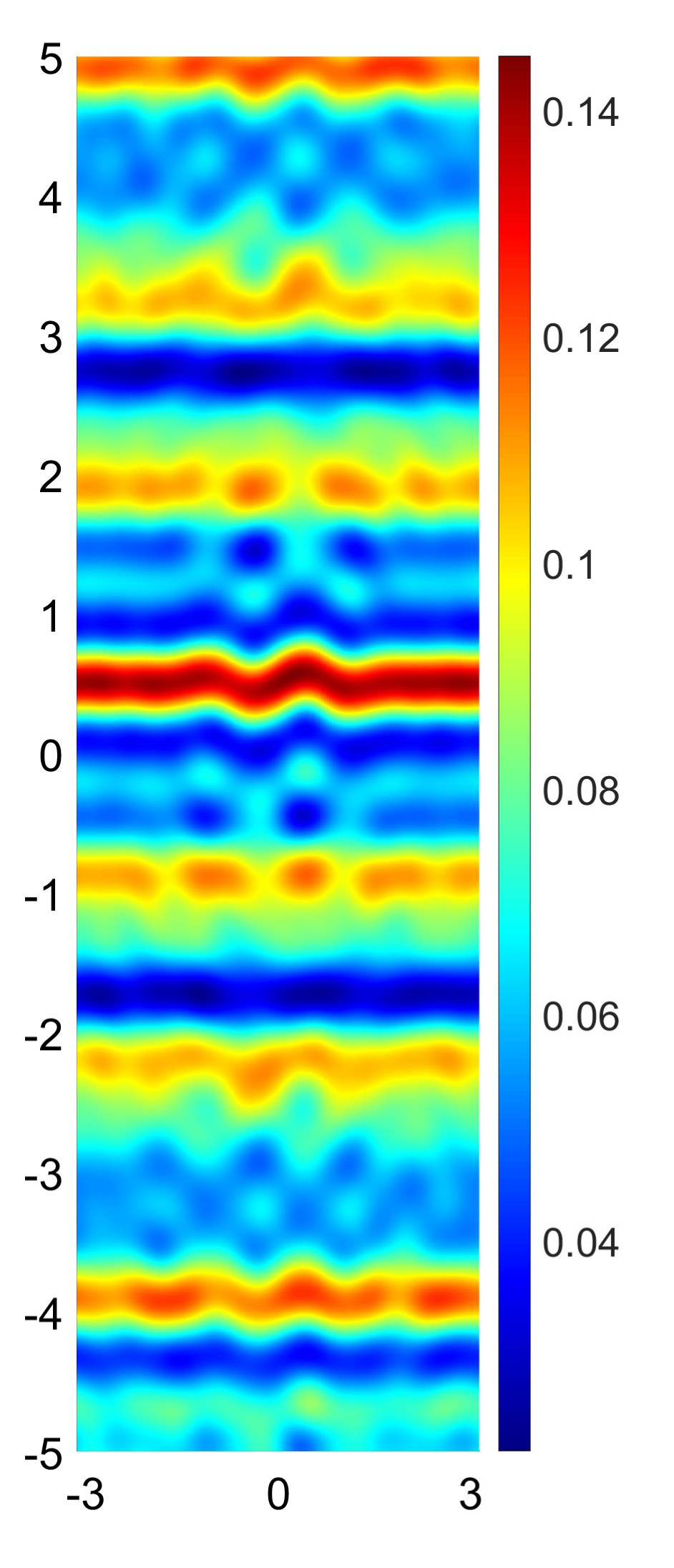}
      \end{minipage}}
      \hfill
      \subfigure[$\Gamma^{i}$, $k=10$]{
      \begin{minipage}[b]{0.235\textwidth}
        \centering
\includegraphics[width=\textwidth]{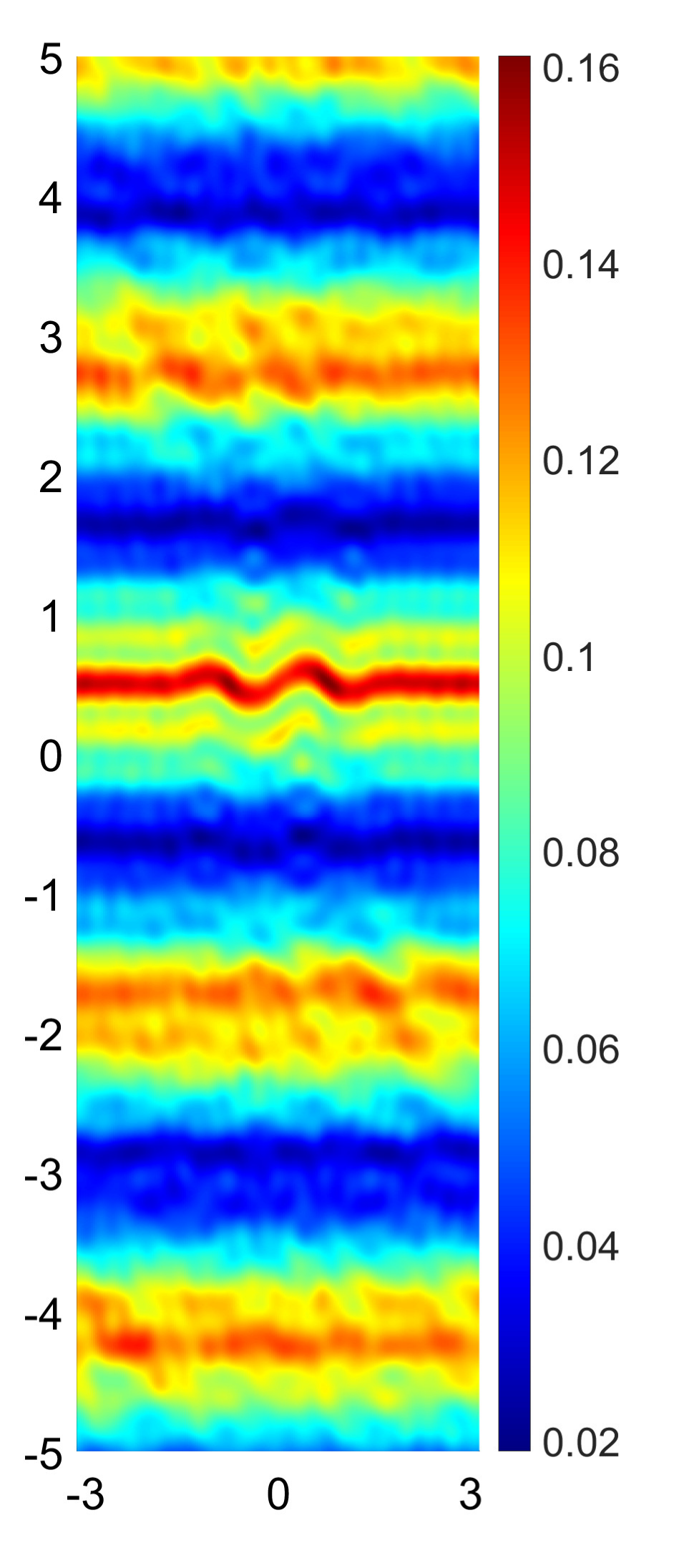}
      \end{minipage}}
      \hfill
      \subfigure[$\Gamma^{i}$, $k=25$]{
      \begin{minipage}[b]{0.235\textwidth}
        \centering
\includegraphics[width=\textwidth]{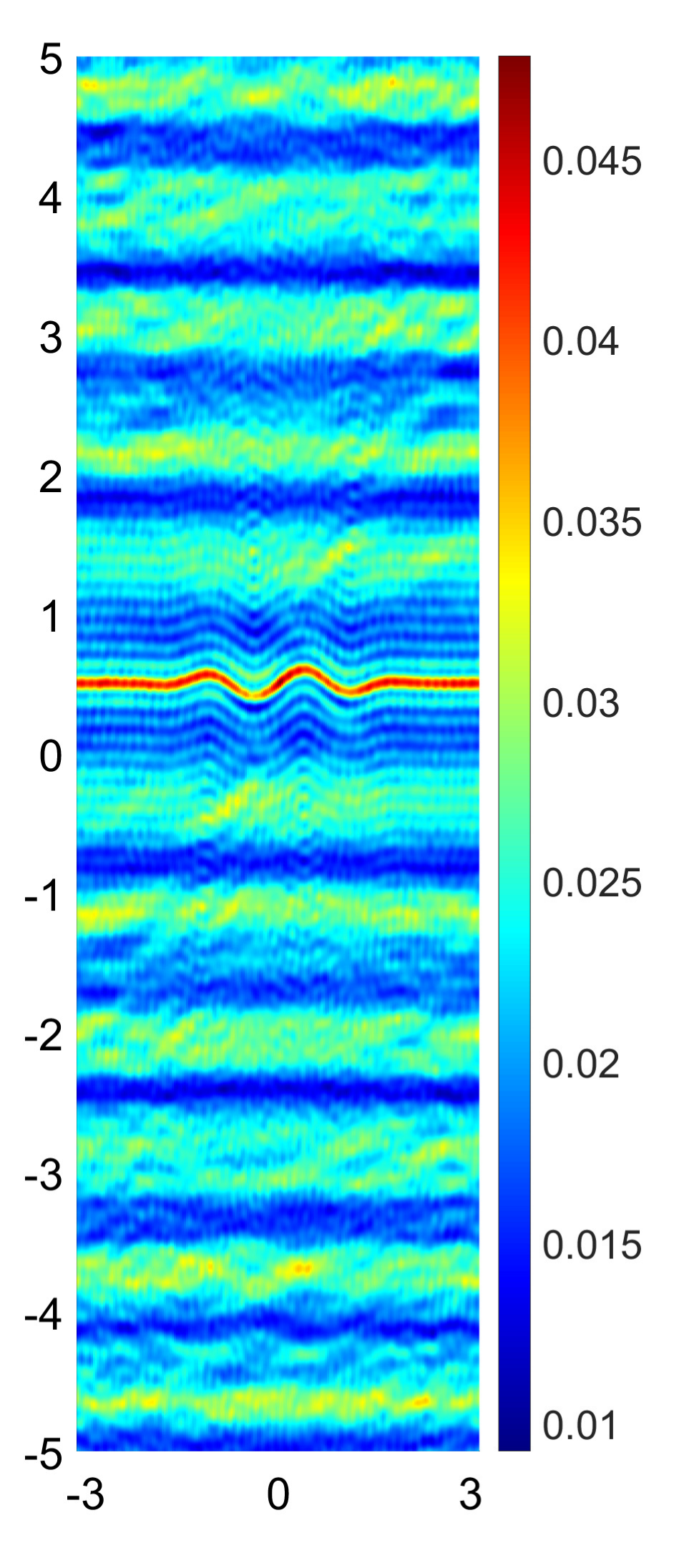}
      \end{minipage}}
\caption{Imaging results of our algorithm for the perfectly conducting
periodic surface $\G^{i}$ in the case with the wave number
$k=5,10,25$. The noise level of the measurement data is $20\%$.
The solid black curve in (a) shows the true periodic surface.}
\label{p2-fig1-artifacts}
\end{figure}

\textbf{Example 4.}
This example evaluates the effect of the wave numbers on the imaging results of our imaging algorithm.
We consider the recovery of the perfectly conducting periodic surface $\G^{i}$ from 
the measurement data with $20\%$ noise. 
The incident angle is selected as $\theta=3\pi/5$ and the measurement surface is taken as $\G_{{\rm per},2}$.
Figure~\ref{p2-fig1-artifacts} presents the imaging results for the surface $\G^{i}$ in the cases with the wave number $k=5,10,25$. 
It can be observed from Figure~\ref{p2-fig1-artifacts} that as the wave number increases, the resolution of the imaging result for the periodic surface improves.
Moreover, Figure~\ref{p2-fig1-artifacts} shows that on a fixed sampling set, artifacts appear prominently in the image of $I_\alpha$ for the small wave numbers $k=5,10$ and become much less prominent for the large wave number $k=25$, which is consistent with the discussion in Remark~\ref{re3.14}.

\begin{figure}[!htbp]
\centering
\subfigure[$\Gamma^{f}$, solid curve]{
      \begin{minipage}[b]{0.235\textwidth}
        \centering
\includegraphics[width=\textwidth]{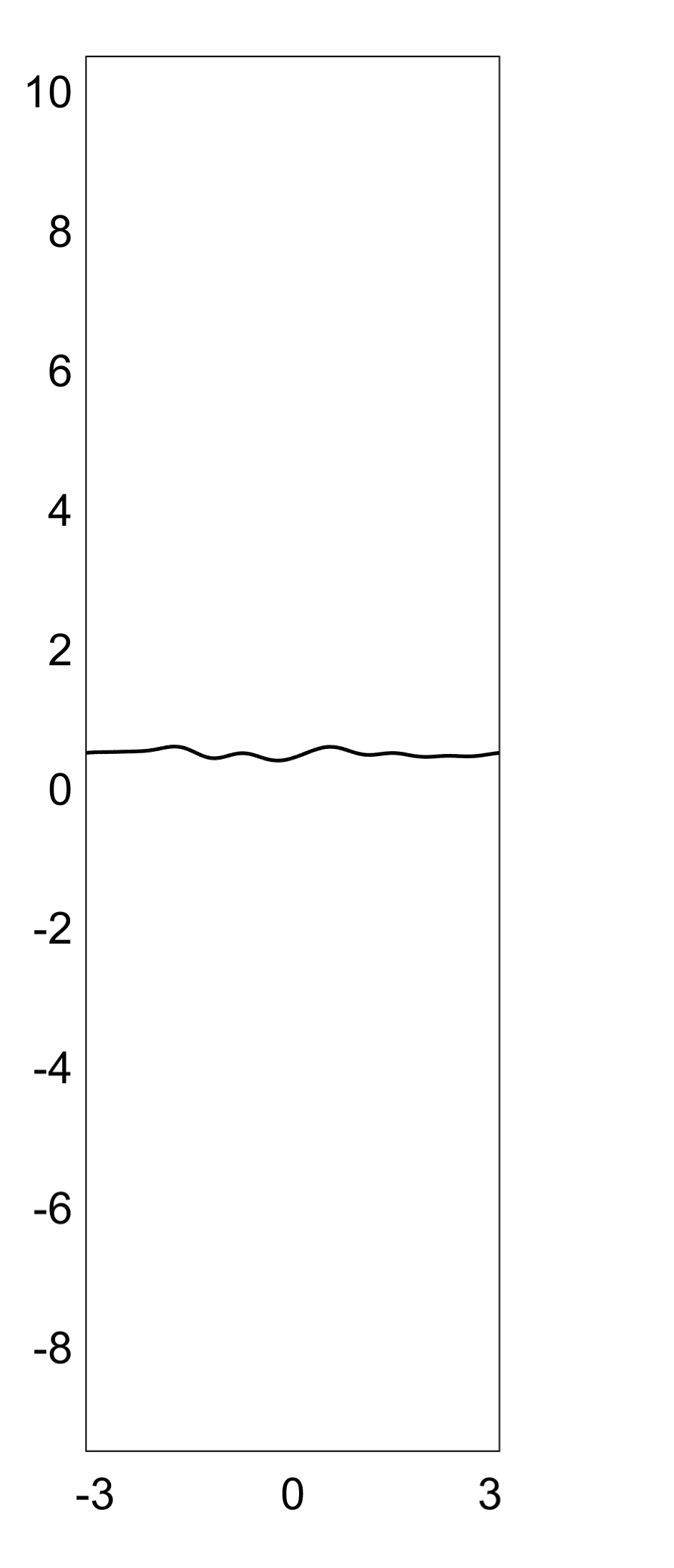}
      \end{minipage}}
      \hfill
      \subfigure[$M=1$]{
      \begin{minipage}[b]{0.235\textwidth}
        \centering
\includegraphics[width=\textwidth]{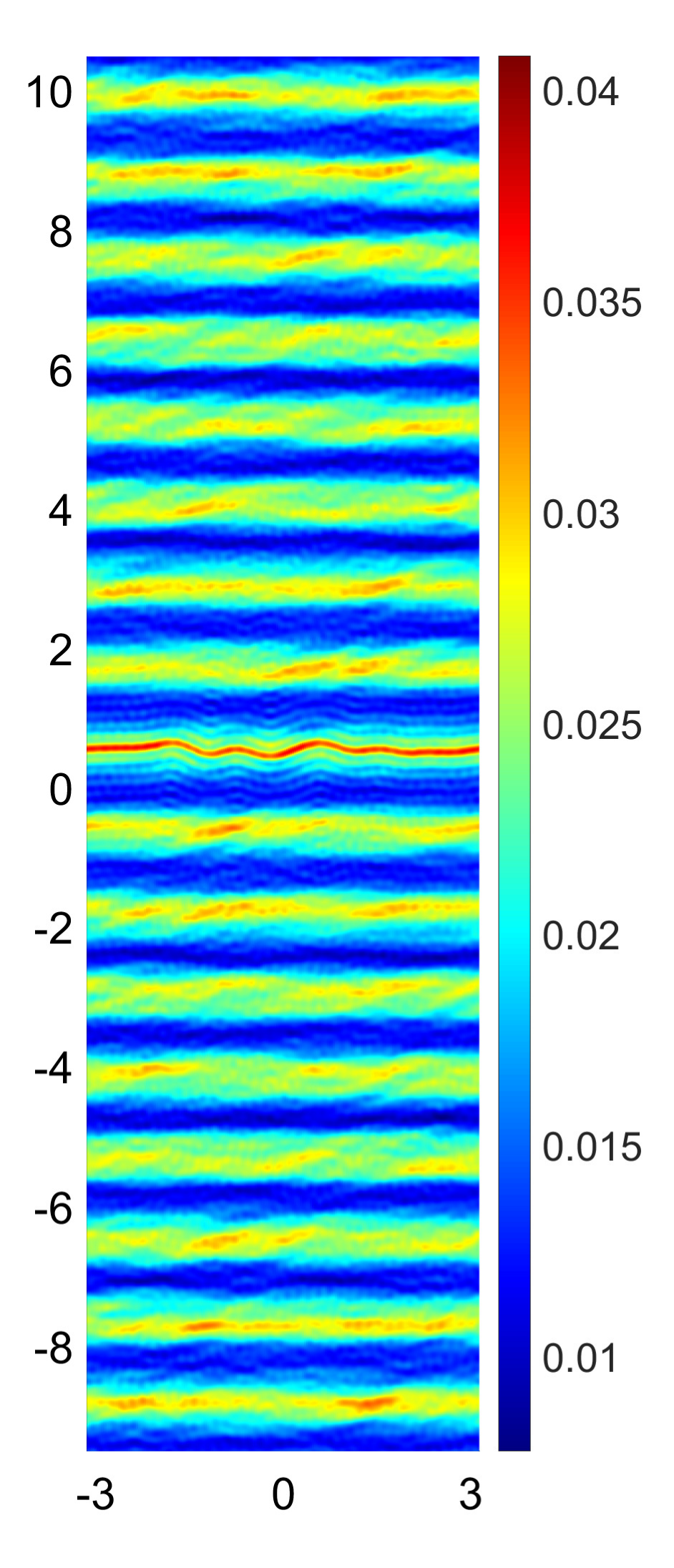}
      \end{minipage}}
      \hfill
      \subfigure[$M=2$]{
      \begin{minipage}[b]{0.235\textwidth}
        \centering
\includegraphics[width=\textwidth]{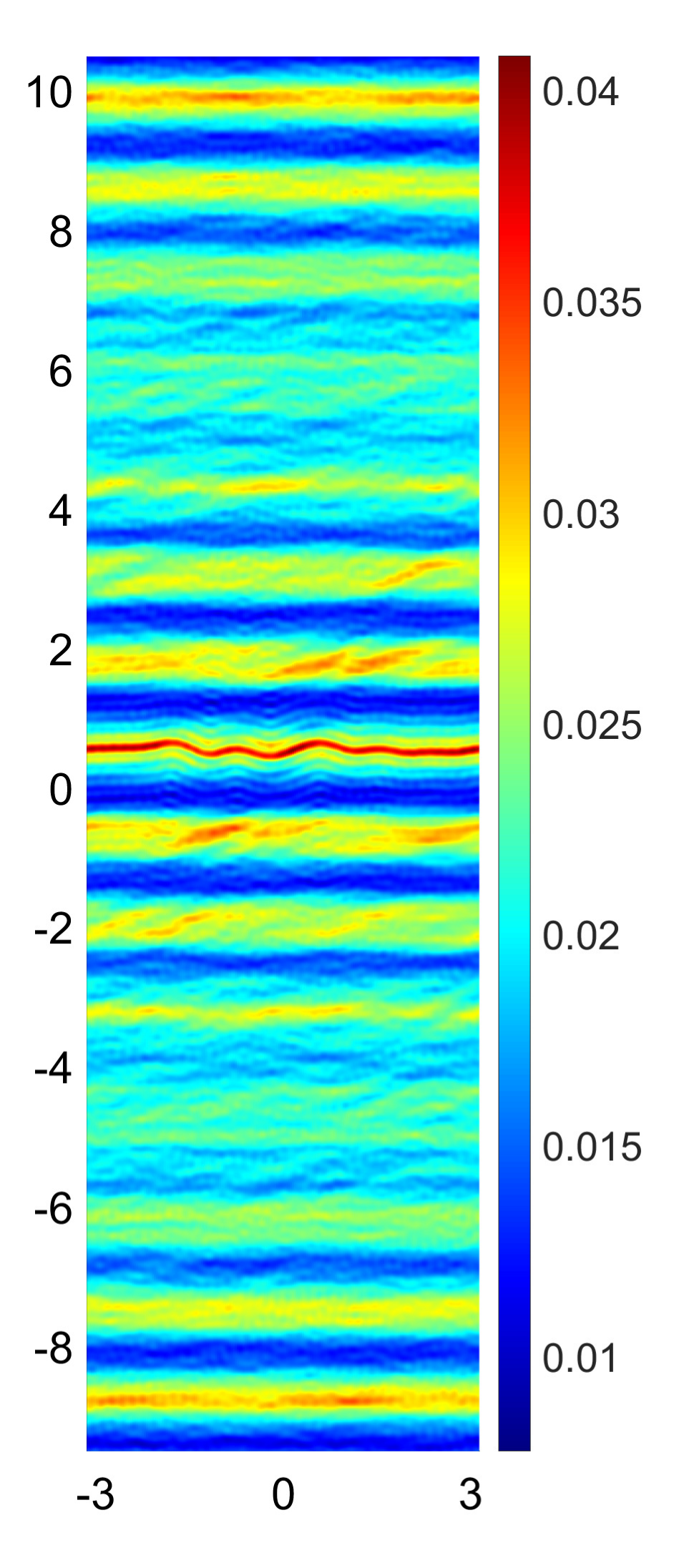}
      \end{minipage}}
      \hfill
      \subfigure[$M=3$]{
      \begin{minipage}[b]{0.235\textwidth}
        \centering
\includegraphics[width=\textwidth]{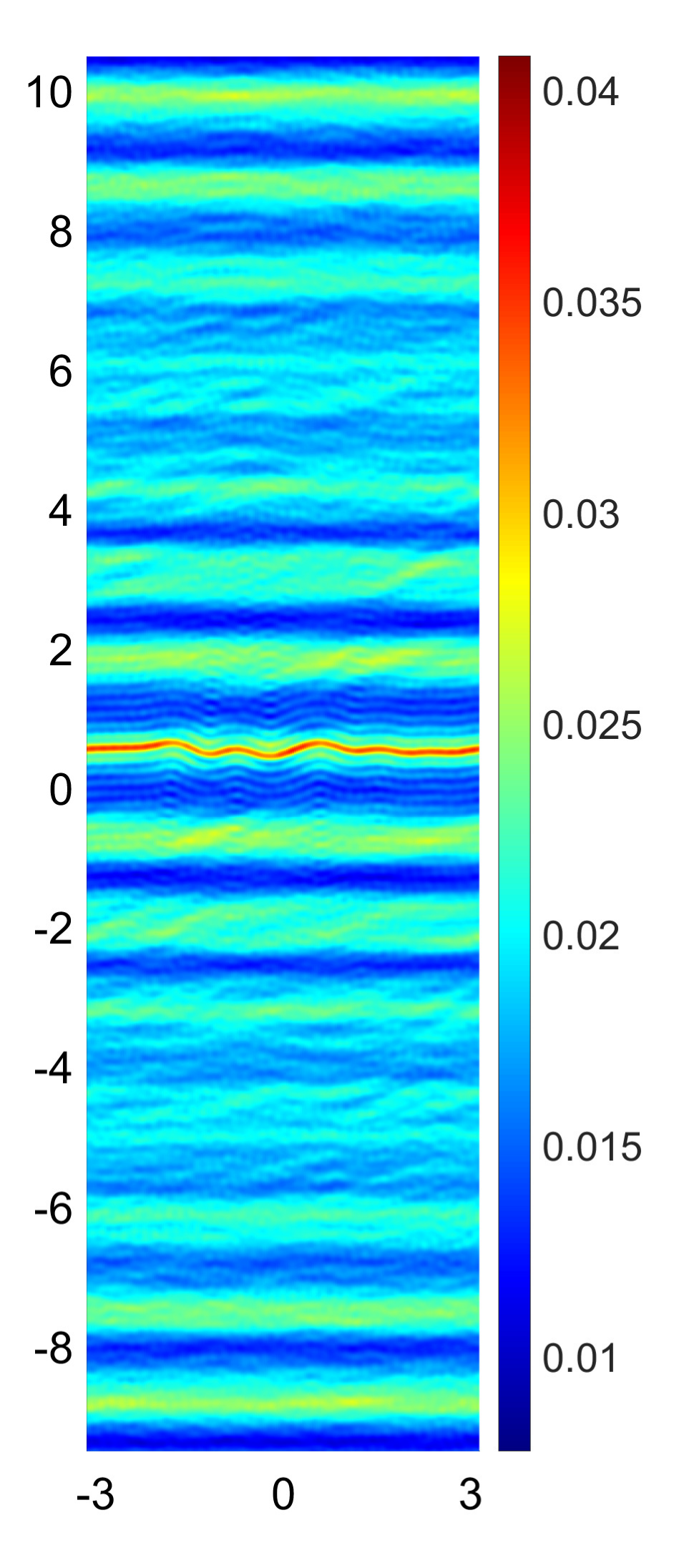}
      \end{minipage}}
\caption{Imaging results with single and multiple incident angles for the problem (IBVP) with
$k=20$, $\rho=0.5-0.5i$, measurement surface $\Gamma_{{\rm per},2}$,
and $20\%$ noise.
The solid black curve in (a) shows the true periodic surface.
(b)--(d) show the imaging results for 
$I_M$ with $M=1,2,3$.}
\label{p2-fig3}
\end{figure}

\textbf{Example 5.}
In this example, we present the imaging results for single and multiple incident angles. We consider the problem (IBVP) with $k=20$,
$\rho=0.5-0.5i$, measurement surface $\Gamma_{{\rm per},2}$, and noise ratio
$20\%$. The periodic surface is $\Gamma^{f}$.
Let $\alpha_\ell=k\cos\theta_\ell$ with
$\theta_1={\pi}/{5}$,
$\theta_2={\pi}/{4}$,
$\theta_3={2\pi}/{7}$.
For $M=1,2,3$, define the averaged imaging function
\[
I_M(z):=\frac1M\sum_{\ell=1}^{M} I_{\alpha_\ell}(z),
\]
where $I_{\alpha_\ell}$ is given by \eqref{p2-eq3} with $\alpha=\alpha_\ell$.
Figure~\ref{p2-fig3} shows the imaging results for $M=1,2,3$. It can be observed from Figure~\ref{p2-fig3} that on a fixed sampling set, prominent artifacts appear in the image of $I_M$ with $M=1$, while these artifacts are suppressed to a greater extent as the number of incident angles increases. This indicates that using measured data acquired from a sufficiently large number of incident angles may help significantly improve the quality of imaging results.
We hope to study this
phenomenon in the future.

\section{Conclusion}
\label{p2-sec5}

In this paper, we propose a direct imaging method for inverse scattering problems
by periodic surfaces, based on the imaging function $I_\alpha$.
The imaging function $I_\alpha$ is defined in terms of scattered-field data generated by a finite number of incident plane waves and measured above the periodic surface.
Our analysis shows that the image of $I_\alpha$ in the unbounded domain \(\mathbb{R}^2_{\rm per}\) may contain infinitely many artifacts.
However, by further high-frequency asymptotic analysis of $I_\alpha$, it is expected that under the quantitative non-Wood condition \eqref{eq:3.16} on $k$ and $\alpha$, 
if we use measured data with sufficiently large wave number $k$, artifacts in the image of \(I_\alpha\) on a fixed bounded sampling region containing \(\Gamma_{\rm per}\) will become much less prominent, and our imaging method can thereby recover the true periodic surface \(\Gamma_{\rm per}\) rather than artifacts.
Numerical experiments
show that our method can produce
rapid and satisfactory reconstructions of periodic surfaces with Dirichlet, impedance, or transmission boundary conditions, and that it is robust with respect to noisy data.
Compared with the direct imaging method proposed for general
unbounded rough surfaces in \cite{Zhang2020AMASES}, the method proposed herein for periodic surfaces makes essential use of the periodic structure and requires less
measurement data under the same measurement height. Future work will consider
extensions to the cases of elastic and electromagnetic waves.

\section*{Acknowledgements}

We thank Mr. Yongli Peng at Peking University for helpful discussions on Lemma~\ref{p2-thm10}. 
The work of H. Liu and J. Yang is partially supported by National Key R\&D Program of China (2022YFA1005102) and the National Science Foundation of China (11961141007). The work of B. Zhang and H. Zhang is partially supported by the NNSF of China grants (12431016 and 12271515).

\appendix

\section{Proofs for several theorems in Section~\ref{p2-sec3}}\label{app:technical-proofs}

\subsection{Proof of Lemma~\ref{p2-thm8}}\label{app:proof-p2thm8}

\begin{proof}
The case with $x,y\in\overline{D^+_{{\rm per}}}$ is proved in \cite[Lemma 3.3]{NiuLvGao2024IP}.
This result can be easily extended to the case with $x,y\in D^+$ via the Rayleigh expansion 
conditions of $v$ and $\hat{v}$. The case with $x,y\in D^{-}$ can be proved similarly.
Hence, we only provide a proof for the case with $x\in D^+,y\in D^-$ here. 
The case with $x\in D^-,y\in D^+$ follows analogously.  

Assume that $x=(x_1,x_2)\in D^{+}$ and $y=(y_1,y_2)\in D^{-}$. Then there exist two unique integers 
$m_{0}$ and $n_{0}$ such that $x_1-2m_{0}\pi\in(-\pi,\pi]$ and $y_1-2n_{0}\pi\in(-\pi,\pi]$. 
Define $x^{*}:=(x_1-2m_{0}\pi,x_2)\in\overline{D^{+}_{{\rm per}}}$ and 
$y^{*}:=(y_1-2n_{0}\pi,y_2)\in \overline{D^{-}_{{\rm per}}}$. Since
\ben
v^{tot}(x,y)&=& e^{i 2m_{0}\pi\alpha-i 2n_{0}\pi\alpha}v^{tot}(x^{*},y^{*})\\
\hat{v}^{tot}(y,x)&=& e^{i 2n_{0}\pi\hat{\alpha}-i 2m_{0}\pi\hat{\alpha}}\hat{v}^{tot}(y^{*},x^{*})
=e^{i2m_{0}\pi\alpha-i2n_{0}\pi\alpha}\hat{v}^{tot}(y^{*},x^{*}),
\enn
we only need to verify that $v^{tot}(x^{*},y^{*})=\hat{v}^{tot}(y^{*},x^{*})$. 
Without loss of generality we may assume further that $x\in\ov{D^{+}_{{\rm per}}}$ with 
$x_{1}\in (-\pi, \pi]$ and $y\in\overline{D^{-}_{{\rm per}}}$ with $y_1\in (-\pi,\pi]$.

We first consider the case where $x\in D^{+}_{{\rm per}}$ and $y\in D^{-}_{{\rm per}}$. Take $H>\max\{f_+,x_2+\epsilon\}$ for some $\epsilon>0$. Let $B_{r}(z)$ denote the ball centered at $z\in\mathbb{R}^2$ with radius $r>0$. Choose $\epsilon>0$ sufficiently small so that $\overline{B_{\epsilon}(x)}\cap\overline{B_{\epsilon}(y)}=\emptyset$ and $\overline{B_{\epsilon}(x)\cup B_{\epsilon}(y)}\subset \mathbb{R}^{2}_{{\rm per}}\backslash \Gamma_{{\rm per}}$. 
For $a\in\mathbb{R}$ and $h>f_{+}$ define $\gamma_{a,h}$ by 
\begin{align*}
\gamma_{a,h}:=\{(x_1,x_2):x_1=a, x_2\in (f(x_1),h)\}. 
\end{align*}
Applying Green's theorem to $v^{tot}(\cdot,y)$ and $\hat{v}^{tot}(\cdot,x)$ in $\Omega_{{\rm per},H}\backslash\overline{B_{\epsilon}(x)}$ yields
\be\no
0&=&\left[\int\limits_{\g_{-\pi,H}}+\int\limits_{\g_{\pi,H}} 
+ \int\limits_{\G_{{\rm per},H}}+\int\limits_{\partial B_{\epsilon}(x)}
+\int\limits_{\G_{{\rm per}}}\right]
\left[\frac{\partial v^{tot}(z,y)}{\partial\nu(z)}\hat{v}^{tot}(z,x)-v^{tot}(z,y)\frac{\partial\hat{v}^{tot}(z,x)}{\partial\nu(z)}\right]ds(z)\\ \no
&=:&I_{1}+I_{2}+I_{3}+I_{4}+I_{5},\\ \label{p2-eq17}
\en
where the unit normal vector $\nu$ points outward from $\Omega_{{\rm per},H}\ba\ov{B_{\epsilon}(x)}$.
From the quasiperiodic property of $v^{tot}$ and $\hat{v}^{tot}$ it follows that $I_{1}+I_{2}=0$.

Now, substitute the Rayleigh expansions of $v^{tot}(z,y)$ and $\hat{v}^{tot}(z,x)$ into $I_{3}$ to get  
\begin{align*}
I_{3}&=\int_{\Gamma_{{\rm per},H}}\left(\sum_{n\in \mathbb{Z}}i\beta^{+}_{n} v_{n}^{tot}(y)e^{i\alpha_{n}z_1+i\beta^{+}_{n}z_2}\sum_{n\in\mathbb{Z}}\hat{v}^{tot}_{n}(x)e^{i\hat{\alpha}_{n}z_1+i\hat{\beta}^{+}_{n}z_2}\right. \\
&\quad \quad \quad \quad \quad\left.-\sum_{n\in\mathbb{Z}}v_{n}^{tot}(y)e^{i\alpha_{n}z_1+i\beta^{+}_{n}z_2}\sum_{n\in\mathbb{Z}}i\hat{\beta}^{+}_{n}\hat{v}^{tot}_{n}(x)e^{i\hat{\alpha}_{n}z_1+i\hat{\beta}^{+}_{n}z_2}\right)ds(z)\\
&=2\pi\left(\sum_{n\in\mathbb{Z}}i\beta^{+}_{n} v^{tot}_{n}(y)e^{i\beta^{+}_{n}H}\hat{v}^{tot}_{-n}(x)e^{i\hat{\beta}^{+}_{-n}H}- v_{n}^{tot}(y) e^{i\beta^{+}_{n}H} i \hat{\beta}^{+}_{-n} \hat{v}^{tot}_{-n}(x) e^{i \hat{\beta}^{+}_{-n}H }\right) = 0,
\end{align*}
where we have used the fact that $\beta^{+}_{n}=\hat{\beta}^{+}_{-n}$ for any $n\in\mathbb{Z}$ and  $v_{n}^{tot}(y)$ and $\hat{v}_{n}^{tot}(x)$ denote the Rayleigh coefficients of $v^{tot}(z,y)$ and $\hat{v}^{tot}(z,x)$, respectively.
   
To evaluate $I_{4}$, we use \eqref{p2-eq6} and the definition of $v^{tot}$ and $\hat{v}^{tot}$, in conjunction with the expansion for the Neumann functions given in \cite[(3.98)]{CK2019} and the facts 
that $({H}_{0}^{(1)}(t))'=-{H}_{1}^{(1)}(t)$ and $H_{j}^{(1)}(t)=J_{j}(t)+iY_{j}(t)$, $j=0,1,\ldots$, 
to derive that $\lim_{\epsilon\to 0+}I_{4}=-v^{tot}(x,y)$. 

To evaluate $I_{5}$, take $H'<\min\{f_-,y_2-\epsilon\}$ and define 
$\g^{-}_{a,H'}:=\{(x_1,x_2):x_1=a,x_2\in(H',f(x_1))\}$ for $a\in\mathbb{R}$. 
Applying Green's theorem to $v^{tot}(z,y)$, $\hat{v}^{tot}(z,x)$ in 
$U_{{\rm per},H'}\ba \ov{(D_{{\rm per}}^{+}\cup B_{\epsilon}(y))}$ yields
\begin{align}\notag 
I_{5}&=\left(\int\limits_{\partial B_{\epsilon}(y)}+\int\limits_{\g^{-}_{-\pi,H'}}
+\int\limits_{\g^{-}_{\pi,H'}}+\int\limits_{\G_{{\rm per},H'}}\right)
\left(\frac{\partial v^{tot}(z,y)}{\partial\nu(z)}\hat{v}^{t}(z,x)-v^{tot}(z,y)
\frac{\partial\hat{v}^{t}(z,x)}{\partial\nu(z)}\right)ds(z)\\
&=:I_{5,a}+I_{5,b}+I_{5,c}+I_{5,d},\label{p2-eq23}
\end{align}
where the unit normal vector $\nu$ points outward from $U_{{\rm per},H'}\ba\ov{(D_{{\rm per}}^{+}\cup B_{\epsilon}(y))}$. By arguing similarly as in the evaluation of $I_4$ it can be obtained that 
$\lim_{\epsilon\to 0^+}I_{5,a}=\hat{v}^{{tot}}(y,x)$.
The quasiperiodic property of $v^{tot}(z,y)$ and $\hat{v}^{t}(z,x)$ implies that $I_{5,b}+I_{5,c}=0$.
Let $\hat{\beta}^{-}_{n}$ be defined as $\beta^{-}_{n}$ with $\al_n$ replaced by $\hat{\al}_n$ 
(cf. (\ref{betaj-})), so that $\beta^{-}_{n}=\hat{\beta}^{-}_{-n}$. Let $v^{tot}_{n}(y)$ and $\hat{v}_{n}^{t}(x)$ denote the Rayleigh coefficients of the Rayleigh expansion in the 
lower-half space of $v^{tot}(z,y)$ and $\hat{v}^{t}(z,x)$, respectively. Then 
\ben
I_{5,d}&=&2\pi\left[\sum_{n\in\mathbb{Z}}i\beta^{-}_{n}v^{tot}_{n}(y)
e^{-i\beta^{-}_{n} H'}\hat{v}^{t}_{-n}(x)e^{-i\hat{\beta}^{-}_{-n}H'}
-\sum_{n\in\mathbb{Z}}v^{tot}_{n}(y)e^{-i\beta^{-}_{n}H'}i\hat{\beta}^{-}_{-n}\hat{v}^{t}_{-n}(x)
e^{-i\hat{\beta}^{-}_{-n}H'}\right]\\
&=&0.
\enn
Thus, taking the limit $\epsilon\to 0+$ in \eqref{p2-eq23} gives $I_{5}=\hat{v}^{tot}(y,x)$.
Now, letting $\epsilon\to 0+$ in \eqref{p2-eq17} yields that
\(-v^{tot}(x,y)+\hat{v}^{tot}(y,x)=0\), which is \eqref{p2-eq18}.

Next, we consider the case where $x\in\ov{D^+_{{\rm per}}},\,y\in\ov{D^-_{{\rm per}}}$ with 
$x_1,y_1\in(-\pi,\pi]$ and at least one of the conditions $x_1=\pi$ and $y_1=\pi$ holding. 
Without loss of generality, we may consider the case where $x\in\ov{D^+_{{\rm per}}}$ with $x_1=\pi$ and 
$y\in\ov{D^-_{{\rm per}}}$ with $y_1=\pi$. Define $\tilde{x}:=(-\pi,x_2)$ and $\tilde{y}:=(-\pi,y_2)$. 
Then, by modifying the domain used for Green's Theorem in \eqref{p2-eq17} to 
$\Omega_{{\rm per},H}\setminus(\ov{B_{\epsilon}(x)\cup B_{\epsilon}(\tilde{x})})$ and in \eqref{p2-eq23} to $U_{{\rm per},H'}\setminus(\ov{D_{{\rm per}}^+\cup B_{\epsilon}(y)\cup B_{\epsilon}(\tilde{y})})$
and arguing similarly as in the proof of the first case, we can derive \eqref{p2-eq18}.
The proof is thus complete.
\end{proof}

\subsection{Proof of Theorem~\ref{p2-thm3}}\label{app:proof-p2thm3}

\begin{proof}
We first prove that 
\be\label{eq12}
U_\alpha(y,z)=V^{s}(y,z)\quad \textrm{for}~y\in D^{+}~\textrm{and}~  
z\in U_{{\rm per},H'}\ba\ov{U_{{\rm per},H}}.
\en
For $z\in U_{{\rm per},H'}\backslash\overline{U_{{\rm per},H}}$ and $y\in D^{+}_{{\rm per}}$ define 
\begin{align*}
&V_{a}(y,z):=\int_{\G_{{\rm per},H}}{\left(\frac{\partial\hat{v}^s(x,y)}{\partial\nu(x)}
\ov{G_{k,\hat{\alpha}}(x,z)}-\hat{v}^{s}(x,y)\frac{\partial\ov{G_{k,\hat{\alpha}}(x,z)}}{\partial\nu(x)}\right)}ds(x),\\
&V_{b}(y,z):=\int_{\G_{{\rm per},H'}}\left(\frac{\partial G_{k,\hat{\alpha}}(x,y)}{\partial \nu(x)}
\ov{G_{k,\hat{\alpha}}(x,z)}-G_{k,\hat{\alpha}}(x,y)\frac{\partial\ov{G_{k,\hat{\alpha}}(x,z)}}{\partial\nu(x)}\right)ds(x).
\end{align*}
By using the Rayleigh expansion of $\hat{v}^{s}$ and the expression \eqref{p2-eq21} of 
$G_{k,\hat{\alpha}}(x,z)$ together with a direct calculation we derive that 
\ben
V_{a}(y,z)&=&\int_{\G_{{\rm per},H}}\left[\sum_{n\in\mathbb{Z}}i\hat{\beta}^{+}_{n}\hat{v}^{s}_{n}(y) e^{i\hat{\alpha}_{n}x_1+i\hat{\beta}^+_{n}H}\sum_{n\in\mathbb{Z}}\frac{-i}{4\pi\ov{\hat{\beta}^+_n}}
e^{-i\hat{\alpha}_{n}(x_1-z_1)-i\ov{\hat{\beta}^{+}_{n}}(H-z_2)}\right.\\
&&-\left.\sum_{n\in\mathbb{Z}}\hat{v}_{n}^s(y) e^{i\hat{\alpha}_{n}x_1+i\hat{\beta}^{+}_{n}H}
\sum_{n\in\mathbb{Z}}(-i\ov{\hat{\beta}^{+}_{n}})\frac{-i}{4\pi\ov{\hat{\beta}^{+}_{n}}}
e^{-i\hat{\alpha}_{n}(x_1-z_1)-i\ov{\hat{\beta}^{+}_{n}}(H-z_2)}\right]ds(x)\\
&=&\sum_{n\in B_{\hat{\alpha}}}\hat{v}^{s}_{n}(y)e^{i\hat{\alpha}_nz_1+i\hat{\beta}^{+}_{n}z_2}
=\sum_{n\in B_{\hat{\alpha}}}\frac{i}{4\pi}\frac{1}{\hat{\beta}^{+}_{n}}u^s(y,-n) e^{i\hat{\alpha}_{n}z_1+i\hat{\beta}^{+}_{n}z_2} \\ 
&=& \sum_{m\in B_{\alpha}}\frac{i}{4\pi\beta^+_m}{u^s(y,m)}e^{-i\alpha_{m}z_1+i\beta^+_{m}z_2},
\enn
where $\hat{v}^{s}_{n}(y)$ is the Rayleigh coefficients of $\hat{v}^{s}(x,y)$, and use has been made 
of Lemma \ref{p2-thm7} to get the third equality. Using the expression \eqref{p2-eq21} of 
$G_{k,\hat{\alpha}}(x,z)$ and a direct calculation we obtain  
\ben
V_{b}(y,z)&=&\int_{\G_{{\rm per},H'}}\left[\sum_{n\in\mathbb{Z}}(-i\hat{\beta}^{+}_{n}) \frac{i}{4\pi\hat{\beta}^{+}_{n}} e^{i\hat{\alpha}_{n}(x_1-y_1)+i\hat{\beta}^{+}_{n}(y_2-H')}
\sum_{n\in\mathbb{Z}}\frac{-i}{4\pi\ov{\hat{\beta}^{+}_{n}}}
e^{-i\hat{\alpha}_{n}(x_1-z_1)-i\ov{\hat{\beta}^{+}_{n}}(z_2-H')}\right.\\
&&\left. -\sum_{n\in\mathbb{Z}}\frac{i}{4\pi\hat{\beta}^{+}_{n}} 
e^{i\hat{\alpha}_{n}(x_1-y_1)+i\hat{\beta}^{+}_{n}(y_2-H')}
\sum_{n\in\mathbb{Z}}i\ov{\hat{\beta}^{+}_{n}}\frac{-i}{4\pi\ov{\hat{\beta}^{+}_{n}}}
e^{-i\hat{\alpha}_{n}(x_1-z_1)-i\overline{\hat{\beta}^{+}_{n}}(z_2-H')}\right]ds(x)\\
&=&-\sum_{n\in B_{\hat{\alpha}}}\frac{i}{4\pi}\frac{1}{\hat{\beta}^{+}_{n}} 
e^{i\hat{\alpha}_{n}(z_1-y_1)+i\hat{\beta}^{+}_{n}(y_2-z_2)}
=-\sum_{m\in B_{\alpha}}\frac{ i}{4\pi\beta^{+}_{m}} 
e^{-i\alpha_{m}(z_1-y_1)+i\beta^{+}_{m}(y_2-z_2)}.
\enn
Thus, we obtain that \eqref{eq12} holds.
  
We now prove that $(V^{s}(y,z),V^{t}(y,z))$ satisfies the problem (TBVP) with boundary data 
$(g_{1}(y),g_{2}(y))=(-F_\alpha(y,z),-\partial F_\alpha(y,z)/\partial\nu(y))$, $y\in\Gamma$. 
By similar arguments as in the proof of \cite[Theorem 3.7]{LiuZZ2018SIAMJIS}, we can apply Lemma \ref{p2-thm8} to obtain that for any $x\in\Gamma_{{\rm per},H}$, the pair of functions
$(\hat{v}^s(x,\cdot)|_{D^+},\hat{v}^t(x,\cdot)|_{D^-})$ (resp. $({\partial\hat{v}^s(x,\cdot)}/{\partial\nu(x)}|_{D^+},{\partial\hat{v}^t(x,\cdot)}/{\partial\nu(x)}|_{D^-})$) satisfies the problem (TBVP) with the boundary data
\begin{align*}
&(g_1(y),g_2(y))=(-G_{k,\hat{\alpha}}(x,y),-\partial G_{k,\hat{\alpha}}(x,y)/\partial\nu(y))\\
&\left(\textrm{resp.}~(g_1(y),g_2(y))=\left(-\frac{\partial G_{k,\hat{\alpha}}(x,y)}{\partial\nu(x)},-\frac{\partial}{\partial\nu(y)}\left(\frac{\partial G_{k,\hat{\alpha}}(x,y)}{\partial\nu(x)}\right)\right)\right)
\end{align*}
for $y\in\Gamma$.
By the linearity of the Helmholtz equation we know that for $z\in U_{{\rm per},H'}\ba\ov{U_{{\rm per},H}}$ 
and $y\in{D^{+}_{{\rm per}}}$, $(V^s(y,z),V^t(y,z))$ satisfies the problem (TBVP) 
with the boundary data $(g_1(y),g_2(y))=(-\tilde{g}(y),-\partial\tilde{g}(y)/\partial\nu(y))$, $y\in\Gamma$, where $\tilde{g}(y)$ is given by    
\begin{align*}
\tilde{g}(y)&:=\int_{\G_{{\rm per},H}}{\left[\frac{\partial G_{k,\hat{\alpha}}(x,y)}{\partial\nu(x)}
\ov{G_{k,\hat{\alpha}}(x,z)}-G_{k,\hat{\alpha}}(x,y)
\frac{\partial\ov{G_{k,\hat{\alpha}}(x,z)}}{\partial\nu(x)}\right]}ds(x)\\
&\qquad -\int_{\Gamma_{{\rm per},H'}}\left[\frac{\partial G_{k, \hat{\alpha}}(x, y)}{\partial \nu(x)}\ov{G_{k,\hat{\alpha}}(x,z)}-G_{k,\hat{\alpha}}(x,y)
\frac{\partial\ov{G_{k,\hat{\alpha}}(x, z)}}{\partial \nu(x)}\right]ds(x)\\
& =G_{k, \hat{\alpha}}(z,y)-\overline{G_{k, \hat{\alpha}}(y,z)}=F_\alpha(y,z),
\end{align*}
where use has been made of Lemma \ref{p2-thm9} to get the second equation.
This completes the proof of the theorem.
\end{proof}

\subsection{Proof of Theorem~\ref{thm:3.8}}\label{app:proof-thm38}

\begin{lemma}\label{lem:3.6}
There exist constants \(C_0, C_1>0\) such that for \(t\ge1\),
\be\label{eq:3.13}
J_0(t)&=&\sqrt{\frac{2}{\pi t}}\cos\!\left(t-\frac{\pi}{4}\right)+\rho_0(t),\qquad
|\rho_0(t)|\le C_0 t^{-3/2},\\ \label{eq:3.14}
J_1(t)&=&\sqrt{\frac{2}{\pi t}}\cos\!\left(t-\frac{3\pi}{4}\right)+\rho_1(t),\qquad
|\rho_1(t)|\le C_1 t^{-3/2}.
\en
\end{lemma}

This lemma can be easily proved from the asymptotic behavior of the Hankel functions 
(see \cite[formula (3.105) on pp. 89]{CK2019}).

\begin{remark}\label{A2}
The estimates in Lemma~\ref{lem:3.6} remain valid for all $t>0$,
after possibly enlarging $C_0$ and $C_1$.
In fact, for $j=0,1$, since $J_j(t)$ is continuous for $t\in\mathbb{R}$ (see \cite[Section 3.5]{CK2019}), $t^{3/2}\rho_j(t)$ admits a continuous extension to $[0,+\infty)$ that vanishes at $t=0$, which yields the required estimates.
\end{remark}

We need the following Kusmin--Landau lemma which gives a nontrivial estimate on the exponential 
sums under some conditions; see Lemma 2.1 in \cite{Patel22}.

\begin{lemma}[Kusmin--Landau]\label{lem:3.7}
Let \(I=(A,B]\subset\R\) be an interval and let \(f\in C^1(I)\) be a real-valued function. Assume that \(f'\) is monotonic and
\[
\dist\!\big(f'(x),\Z\big)\ge \lambda>0
\qquad \text{for all }x\in I.
\]
Then
\[
\left|\sum_{n\in I\cap\Z} e^{2\pi i f(n)}\right|
\le
\frac{2}{\pi\lambda}.
\]
\end{lemma}

Now we give the proof of Theorem \ref{thm:3.8}, in which we will use some of the notations defined in Subsection \ref{sec1}.

\begin{proof}[Proof of \eqref{eq:3.331} in Theorem \ref{thm:3.8}]
Denote $r_n^+(a,b)$ by $r_n^+$ for short.
We begin with establishing some useful estimates on $r_n^+$ and 
$|(r_{n+1}^+)^{-1/2}(r_n^+)^{-1/2}|$.
It follows that
for \(n\ge1\) and \((a,b)\in[-\pi,\pi]\times[-H,H]\),
\begin{equation}\label{eq:3.18}
r_n^+\ge \pi(2n-1).
\end{equation}
Define
$r^+(x):=\sqrt{(2\pi x-a)^2+b^2}$ for $ x\ge 1$. Then
$
(r^+)'(x)=2\pi\frac{2\pi x-a}{\sqrt{(2\pi x-a)^2+b^2}}\in (0,2\pi].
$
Thus, by the mean value theorem we have
\begin{align}\label{eq:3.19}
0<r_{n+1}^+-r_n^+\le 2\pi,
\end{align}
and
\begin{align}\label{eq:3.20}
\abs{(r_{n+1}^+)^{-1/2}-(r_n^+)^{-1/2}}
\le
\frac12 \min(r_n^+,r_{n+1}^+)^{-3/2}\abs{r_{n+1}^+-r_n^+}.
\end{align}
Substituting \eqref{eq:3.18} and \eqref{eq:3.19} into \eqref{eq:3.20} gives that
\begin{align}\label{eq:3.21}
\left|(r_{n+1}^+)^{-1/2}-(r_n^+)^{-1/2}\right|
\le C\, n^{-3/2}.
\end{align}

We now estimate $|R_{\alpha,k}^{(0)}(y,z)|$.
For \(N\in\mathbb{N}^+\) define the finite sum
\begin{equation}\label{eq:3.22}
S_{+,N}=S_{+,N}(a,b):=\sum_{n=1}^{N} e^{-2\pi i n\alpha}J_0 \big(k r_n^+(a,b)\big).
\end{equation}
Applying \eqref{eq:3.13}, along with $\cos(s)=(e^{is}+e^{-is})/2$, to each term in the finite sum in \eqref{eq:3.22}, we obtain that
\begin{equation}\label{eq:3.23}
S_{+,N}=\frac12\sum_{n=1}^{N}\sqrt{\frac{2}{\pi k r_n^+}} 
e^{ i\big(-2\pi n\alpha+\left(kr_n^+-\frac{\pi}{4}\right)\big)}
+\frac12\sum_{n=1}^{N}\sqrt{\frac{2}{\pi k r_n^+}} 
e^{ i\big(-2\pi n\alpha-\left(kr_n^+-\frac{\pi}{4}\right)\big)}+E_{N},
\end{equation}
where
\[
E_{N}=E_N(a,b):=\sum_{n=1}^{N} e^{-2\pi i n\alpha}\rho_0\!\big(k r_n^+\big).
\]
By \eqref{eq:3.18} and Lemma~\ref{lem:3.6} we know 
\[
|\rho_0(k r_n^+)|\le C_0 (k r_n^+)^{-3/2}\le C k^{-3/2} n^{-3/2},
\]
so
\[
\sum_{n\ge1}|\rho_0(k r_n^+)|\le C k^{-3/2}\sum_{n\ge1}n^{-3/2}\le C k^{-3/2}.
\]
Thus
$E_{N}(a,b)
$
converges absolutely and uniformly for \((a,b)\in[-\pi,\pi]\times[-H,H]\) as $N\rightarrow+\infty$, leading to the result
\begin{equation}\label{eq:3.24}
\left|\lim_{N\rightarrow+\infty}E_{N}(a,b)\right|\le C k^{-3/2}.
\end{equation}

For $x\ge1$ define
$\phi_\pm(x):=-\alpha x\pm[{k}/({2\pi})]\sqrt{(2\pi x-a)^2+b^2}\mp1/8$.
A direct calculation gives
\[
\phi_+'(x)=-\alpha+k\frac{2\pi x-a}{\sqrt{(2\pi x-a)^2+b^2}},
\qquad
\phi_-'(x)=-\alpha-k\frac{2\pi x-a}{\sqrt{(2\pi x-a)^2+b^2}}
\]
and
\[
\frac{d}{dx}\left(\frac{2\pi x-a}{\sqrt{(2\pi x-a)^2+b^2}}\right)
=
\frac{2\pi b^2}{(\sqrt{(2\pi x-a)^2+b^2})^3}\ge0,
\]
implying that \(\phi_+'\) is monotonically increasing and \(\phi_-'\) is monotonically decreasing.
Further, for $x\geq 1$, it follows from the estimate
$|1-{(2\pi x-a)}/{\sqrt{(2\pi x-a)^2+b^2}}|\le C_H x^{-2}$
that
\begin{align*}
\left|\phi_+'(x)-k+\alpha\right|\le C_H k x^{-2},\quad \left|\phi_-'(x)+k+\alpha\right|\le C_H k x^{-2}.
\end{align*}
Then, for \(x\ge N_0(k):=\left\lceil\sqrt{{4C_H}/{c_0}}\,k^{(1+\mu)/2}\right\rceil+1\), 
we have
\ben
\dist\!\big(\phi_+'(x),\Z\big)&\ge&\dist\!\big(k-\alpha,\Z\big)-\left|\phi_+'(x)-k+\alpha\right|
\ge\frac12\Delta_\alpha(k),\\
\dist\!\big(\phi_-'(x),\Z\big)&\ge&\dist\!\big(k+\alpha,\Z\big)-\left|\phi_-'(x)+k+\alpha\right|
\ge\frac12\Delta_\alpha(k).
\enn
Thus, applying Lemma~\ref{lem:3.7} with $f(x)=\phi_+(x)$ and $f(x)=\phi_-(x)$, respectively, gives
\begin{equation}\label{eq:3.25}
\sup_{N\ge M\ge N_0(k)}\left|
\sum_{n=M}^{N}e^{i\big(-2\pi n\alpha\pm\left(kr_n^+-\pi/4\right)\big)}\right|
\le C\,\Delta_\alpha(k)^{-1}.
\end{equation}
For $N>N_0(k)$, write
\begin{align*}
&\sum_{n=1}^{N}\sqrt{\frac{2}{\pi k r_n^+}}e^{i\big(-2\pi n\alpha\pm\left(kr_n^+-\pi/4\right)\big)}\\
&=\sum_{1\le n<N_0(k)}\sqrt{\frac{2}{\pi kr_n^+}}
e^{i\big(-2\pi n\alpha\pm\left(kr_n^+-\pi/4\right)\big)}
+\sum_{N_0(k)\le n\le N}\sqrt{\frac{2}{\pi k r_n^+}}
e^{i\big(-2\pi n\alpha\pm\left(kr_n^+-\pi/4\right)\big)}\\
&=:I_1+I_2.
\end{align*}
From \eqref{eq:3.18} it follows that
\be\label{eq:3.26}
|I_1|&\le& C k^{-1/2}\sum_{1\le n<N_0(k)}n^{-1/2}
 \le Ck^{-1/2}\int_0^{N_0(k)-1}x^{-1/2}dx\\ \no
&\le& C k^{-1/2}(N_0(k)-1)^{1/2}\le C_{H,c_0}k^{-(1-\mu)/4}.
\en
Applying Abel's summation formula together with \eqref{eq:3.25}, \eqref{eq:3.21} and \eqref{eq:3.18} yields
\be\label{eq:3.27}
|I_2|&=&\left|\sqrt{\frac{2}{\pi k r_{N}^+}}\sum_{n=N_0(k)}^N
e^{i(-2\pi n\alpha\pm(kr_n^+-{\pi}/{4}))}\right.\\ \no
&&\left. \;\;-\sum_{n=N_0(k)}^{N-1}\left(\sqrt{\frac{2}{\pi k r_{n+1}^+}}
  -\sqrt{\frac{2}{\pi k r_n^+}}\right)\sum_{m=N_0(k)}^{n}
  e^{i(-2\pi m\alpha\pm(kr_m^+-{\pi}/{4}))}\right|\\ \no
&\le& C\Delta_\alpha(k)^{-1}k^{-1/2}\left[(r_{N_0(k)}^+)^{-1/2}
+\sum_{n = N_0(k)}^{N-1}\left|(r_{n+1}^+)^{-1/2}-(r_{n}^+)^{-1/2}\right|\right]\\ \no
&\le& C\Delta_\alpha(k)^{-1}k^{-1/2}\left[(N_0(k))^{-1/2}
+\sum_{n = N_0(k)}^{N-1} n^{-3/2}\right]\\ \no
&\le& C\Delta_\alpha(k)^{-1}k^{-1/2}\left[(N_0(k))^{-1/2}
+\int_{N_0(k)-1}^{N-1} x^{-3/2} dx\right]\\ \no
&\le& C\Delta_\alpha(k)^{-1}k^{-1/2}(N_0(k)-1)^{-1/2}
\le C_{H,c_0}k^{-3(1-\mu)/4}.
\en
Then it easily follows from \eqref{eq:3.26}, \eqref{eq:3.27} and \eqref{eq:3.24} that for any integer $N\geq 1$,
\begin{align}\label{eq:3.28}
\left|S_{+,N}\right|\le C_{H,c_0}\left(k^{-(1-\mu)/4}+k^{-3(1-\mu)/4}+k^{-3/2}\right)
\end{align}
uniformly for \((a,b)\in[-\pi,\pi]\times[-H,H]\).
On the other hand, by the derivation of \eqref{eq:3.27}, it also follows that for any integers $M,N$ with $N_0(k)\leq M<N$,
\begin{align*}
\left|\sum_{n=M}^N\sqrt{\frac{2}{\pi k r_n^+}}
e^{i\big(-2\pi n\alpha\pm\left(kr_n^+-\pi/4\right)\big)}\right|\leq C \Delta_\alpha(k)^{-1}k^{-1/2}(M-1)^{-1/2}.
\end{align*}
This, together with the uniform convergence property of $E_N$, implies that $S_{+,N}$ converges uniformly for \((a,b)\in[-\pi,\pi]\times[-H,H]\) as $N\rightarrow+\infty$.

Furthermore, define the finite sum
\ben
S_{-,N}=S_{-,N}(a,b):=\sum_{n=1}^N e^{2\pi i n\alpha}J_0\left(k r_n^-(a,b)\right).
\enn
Similarly as above, it can be shown that for any integer $N \geq 1$,
\begin{align}\label{eq:3.29}
\left|S_{-,N}\right|\le C_{H,c_0}\left(k^{-(1-\mu)/4}+k^{-3(1-\mu)/4}+k^{-3/2}\right)
\end{align}
uniformly for \((a,b)\in[-\pi,\pi]\times[-H,H]\) and that $S_{-,N}$ converges uniformly for \((a,b)\in[-\pi,\pi]\times[-H,H]\) as $N\rightarrow+\infty$.

Now, taking $N\to+\infty$ in \eqref{eq:3.28} and \eqref{eq:3.29} gives \eqref{eq:3.331}.
The proof is thus complete.
\end{proof}

\begin{proof}[Proof of  \eqref{eq:3.32} and \eqref{eq:3.33} in Theorem \ref{thm:3.8}]
First, we consider the estimate \eqref{eq:3.32}.
For $N\in\mathbb{N}^+$ define the finite sum
\begin{align*}
S_{+,N}^{(1)}=S_{+,N}^{(1)}(a,b)&:=-\sum_{n=1}^{N} e^{-2\pi  i n\alpha}
\,k\frac{2\pi n- a}{r_n^+(a,b)}J_1\!\big(k r_n^+(a,b)\big).
\end{align*}
We also denote $r^+_n(a, b)$ by $r^+_n$.
Then we can apply Lemma \ref{lem:3.6} to obtain that
\be\label{eq:3.34}
S_{+,N}^{(1)}&=&-\frac12\sum_{n=1}^{N}\sqrt{\frac{2k}{\pi}}\,\frac{2\pi n-a}{(r_n^+)^{3/2}} 
e^{i\left(-2\pi n\alpha+(kr_n^+-3\pi/4)\right)}\\ \no
&&-\frac12\sum_{n=1}^{N}\sqrt{\frac{2k}{\pi}}\,\frac{2\pi n-a}{(r_n^+)^{3/2}} 
e^{i\left(-2\pi n\alpha-(kr_n^+-3\pi/4)\right)}+E_{+,N}^{(1)},
\en
where
$E_{+,N}^{(1)}:=-\sum_{n=1}^{N}\exp({-2\pi in\alpha})\,k({2\pi n-a})/{r_n^+}\rho_1(kr_n^+)$.
By \eqref{eq:3.14} and \eqref{eq:3.18} it is found that
\begin{equation}\label{eq:3.35}
\left|\frac{2\pi n-a}{(r_n^+)^{3/2}}\right|\le C n^{-1/2},\qquad
|E_{+,N}^{(1)}|\le C k^{-1/2}.
\end{equation}
Define
$h_1(x):=({2\pi x-a}){[r^+(x)]^{-3/2}}$ for $x\geq1$ with $r^+(x)$ given as in the proof of \eqref{eq:3.331}.
A direct calculation gives
$h_1'(x)=\pi[{2b^2-(2\pi x-a)^2}]{(r^+(x))^{-7/2}}$. 
This, together with \eqref{eq:3.18}, implies that
\begin{equation}\label{eq:3.36}
\left|\frac{2\pi(n+1)-a}{(r_{n+1}^+)^{3/2}}-\frac{2\pi n-a}{(r_n^+)^{3/2}}\right|\le C n^{-3/2}.
\end{equation}
Let $N_0(k)$ be given as in the proof of \eqref{eq:3.331}. Then for $N>N_0(k)$, we split the two sums in \eqref{eq:3.34} into two parts with the ranges $1\le n<N_0(k)$ and 
$N_0(k)\le n\le N$, respectively:
\begin{align*}
\sum_{n=1}^{N}\sqrt{\frac{2k}{\pi}}\,\frac{2\pi n-a}{(r_n^+)^{3/2}} 
e^{i\left(-2\pi n\alpha\pm(kr_n^+-3\pi/4)\right)}
&=\sum_{1\le n<N_0(k)}\sqrt{\frac{2k}{\pi}}\,\frac{2\pi n-a}{(r_n^+)^{3/2}} 
e^{i\left(-2\pi n\alpha\pm(kr_n^+-3\pi/4)\right)}\\
&\quad +\sum_{N_0(k)\le n\le N}\sqrt{\frac{2k}{\pi}}\,\frac{2\pi n-a}{(r_n^+)^{3/2}} 
e^{i\left(-2\pi n\alpha\pm(kr_n^+-3\pi/4)\right)}\\
&=:I_1^{(1)}+I_2^{(1)}.
\end{align*}
By \eqref{eq:3.35} we have
\begin{equation}\label{eq:3.37}
|I_1^{(1)}|\le Ck^{1/2}\sum_{1\le n<N_0(k)}n^{-1/2}\le Ck^{1/2}(N_0(k)-1)^{1/2}
\le C_{H,c_0,}k^{(3+\mu)/4}.
\end{equation}
By Abel's summation formula together with \eqref{eq:3.18}, \eqref{eq:3.25} and \eqref{eq:3.36} we obtain that
\begin{align}\label{eq:3.38}
|I_2^{(1)}|&\le C\Delta_\alpha(k)^{-1}k^{1/2}\left(\left|\frac{2\pi N-a}
{(r_{N}^+)^{3/2}}\right|
+\sum_{n=N_0(k)}^{N-1}\left|\frac{2\pi (n+1)-a}{(r_{n+1}^+)^{3/2}}-\frac{2\pi n-a}{(r_n^+)^{3/2}}\right|\right)\\
&\le C\Delta_\alpha(k)^{-1}k^{1/2}\left(N_0(k)^{-1/2}+\sum_{n=N_0(k)}^{N-1}n^{-3/2}\right)\notag\\
&\le C\,\Delta_\alpha(k)^{-1}k^{1/2}(N_0(k)-1)^{-1/2}\notag\\
&\le C_{H,c_0}k^{(1+3\mu)/4}.\notag
\end{align}
Combining \eqref{eq:3.34}, \eqref{eq:3.35}, \eqref{eq:3.37} and \eqref{eq:3.38} yields that for any integer $N\geq 1$,
\begin{equation}\label{eq:3.39}
|S_{+,N}^{(1)}|\le C_{H,c_0}\left(k^{(3+\mu)/4}+k^{(1+3\mu)/4}+k^{-1/2}\right)
\end{equation}
uniformly for $(a,b)\in[-\pi,\pi]\times[-H,H]$.
Moreover, define the finite sum
\begin{align*}
S_{-,N}^{(1)}=S_{-,N}^{(1)}(a,b)&:=\sum_{n=1}^{N} e^{2\pi  i n\alpha}
\,k\frac{2\pi n+ a}{r_n^-(a,b)}J_1\!\big(k r_n^-(a,b)\big).
\end{align*}
Similarly as above, we have that for any integer $N\geq 1$, $S_{-,N}^{(1)}$ satisfies the estimate \eqref{eq:3.39}
uniformly for $(a,b)\in[-\pi,\pi]\times[-H,H]$.
Furthermore, by similar arguments as in the proof of \eqref{eq:3.331}, it follows that $S_{+,N}^{(1)}$ and $S_{-,N}^{(1)}$ converge uniformly for \((a,b)\in[-\pi,\pi]\times[-H,H]\) as $N\rightarrow+\infty$.
Thus, from these discussions, we obtain that the required
estimate \eqref{eq:3.32} holds.

Second, we turn to the derivation of \eqref{eq:3.33}. It follows from Lemma~\ref{lem:3.6} and \eqref{eq:3.18} that
\begin{align*}
|R_{\alpha,k}^{(2)}(y,z)|
&=\left| \frac{ikb}{2}\sum_{n=1}^{\infty}
\left[
\frac{e^{-2\pi in\alpha}}{r_n^+}J_1(kr_n^+)
+\frac{e^{2\pi in\alpha}}{r_n^-}J_1(kr_n^-)
\right]\right|\\
&\le C k|b|\sum_{n=1}^\infty\left(\frac{\left|J_1(k r^+_n)\right|}{r^+_n} +\frac{\left|J_1(k r^-_n)\right|}{r^-_n}\right)\\
&\le C|b|k^{1/2}
\sum_{n=1}^{\infty}\left[(r_n^+)^{-3/2}+(r_n^-)^{-3/2}\right]\\
&\le C H k^{1/2}\sum_{n=1}^{\infty}n^{-3/2}
\le C_Hk^{1/2},
\end{align*}
which proves \eqref{eq:3.33}.
Therefore, the proof is completed.
\end{proof}

\end{document}